\documentclass{amsart}
\usepackage{amsmath,amscd,amssymb,amsthm}
\usepackage{amsfonts}
\usepackage{mathabx}
\usepackage[all]{xy}
\usepackage{mathtools}
\usepackage{enumerate}

\usepackage{hyperref}

\usepackage{adjustbox}

\usepackage{stmaryrd}

\usepackage[usenames, dvipsnames]{color}

\newcommand{\into}{\hookrightarrow}

\newcommand{\xto}{\xrightarrow}

\newcommand{\uoplus}{\sqcap}

\newcommand{\F}{\mathbb{F}}
\newcommand{\Fp}{\F_p}

\newcommand{\FpF}{\F_p \llbracket F \rrbracket}

\newcommand{\FpG}{\F_p \llbracket G \rrbracket}

\newcommand{\FpGz}{\F_p \llbracket G_0 \rrbracket}

\newcommand{\FpGo}{\F_p \llbracket G_1 \rrbracket}

\newcommand{\FpGtw}{\F_p \llbracket G_2 \rrbracket}

\newcommand{\FpXY}{\F_p \llbracket X,Y \rrbracket}

\newcommand{\FpZ}{\F_p \llbracket Z \rrbracket}

\newcommand{\Fpg}{\F_p(G)}

\newcommand{\Q}{\mathbb{Q}}
\newcommand{\R}{\mathbb{R}}
\newcommand{\Z}{\mathbb{Z}}

\newcommand{\gHom}{\underline{\Hom}}

\newcommand{\Bh}{\mathcal{B}}
\newcommand{\Ch}{\mathcal{C}}

\newcommand{\Assh}{\mathcal{A}ss}
\newcommand{\Comh}{\mathcal{C}om}

\newcommand{\ET}{\mathcal{ET}}

\newcommand{\RFG}{\mathcal{RFG}}

\newcommand{\Kh}{\mathcal{K}}

\newcommand{\Mh}{\mathcal{M}}

\newcommand{\Nh}{\mathcal{N}}

\newcommand{\Ph}{\mathcal{P}}

\newcommand{\Qh}{\mathcal{Q}}

\newcommand{\Rh}{\mathcal{R}}

\newcommand{\Sh}{\mathcal{S}}

\newcommand{\Th}{\mathcal{T}}

\newcommand{\Uh}{\mathcal{U}}

\newcommand{\Xh}{\mathcal{X}}

\newcommand{\Zh}{\mathcal{Z}}

\newcommand{\cont}{\mathrm{cont}}

\newcommand{\Aut}{\operatorname{Aut}}

\newcommand{\Hom}{\operatorname{Hom}}

\newcommand{\Map}{\operatorname{Map}}

\newcommand{\gr}{\operatorname{gr}}

\newcommand{\res}{\mathrm{res}}

\newcommand{\HH}{\operatorname{HH}}

\newcommand{\id}{\mathrm{id}}

\newcommand{\Imm}{\operatorname{Im}}

\newcommand{\tK}{\widetilde{K}}

\newcommand{\oD}{\overline{\Delta}}

\newcommand{\bbb}{\bullet}

\newcommand{\Cb}{\Ch^\bbb}

\newcommand{\Nb}{\Nh^\bbb}

\newcommand{\Hb}{H^\bbb}

\newcommand{\dee}{\partial}

\newcommand{\One}{\mathbf{1}}

\newcommand{\mc}{m^{\Ch}}

\newcommand{\mf}{\mathfrak m} 

\newcommand{\ttt}{\mathfrak t}

\newcommand{\tf}{\widetilde{f}}

\newcommand{\pr}{\mathrm{pr}}

\newcommand{\ot}{\otimes}

\newcommand{\oPhi}{\overline{\Phi}} 

\newcommand{\oT}{\overline{T}} 

\newcommand{\ogamma}{\overline{\gamma}} 

\newcommand{\opartial}{\overline{\partial}} 

\newcommand{\om}{\overline{m}}

\newcommand{\car}{\theta}

\newcommand{\veps}{\varepsilon} 

\newcommand{\wQ}{\widehat{Q}}

\newcommand{\wot}{\widehat{\otimes}}

\newcommand{\wD}{\widetilde{D}}

\newcommand{\wast}{{\widehat *}\,}

\newcommand{\ww}{\operatorname{\omega}}

\newcommand{\cd}{\operatorname{cd}}

\newcommand{\PadicIntegers}[1]{\mathbb Z_{#1}}

\newcommand{\Zp}{\PadicIntegers{p}}
\newcommand{\Ztwo}{\PadicIntegers{2}}

\newcommand{\GoodUnits}{\mathcal U_p}
\newcommand{\GenRank}{d}
\newcommand{\SurfaceGroup}{S}
\newcommand{\DyadicGroup}{D}
\newcommand{\InversionGroup}{\DyadicGroup_-}

\newcommand{\GroupAlg}{A}
\newcommand{\AugIdeal}{I}
\newcommand{\FF}{\mathcal F}
\newcommand{\TensorAlg}{\FF}

\newcommand{\FFF}{\widehat{\FF}}

\newcommand{\SSS}{\mathcal S}

\newcommand{\wSSS}{\widehat{\SSS}}

\newcommand{\QuadraticAlg}{Q}

\newcommand{\CyclicProjection}{\pi}
\newcommand{\CyclicTorsion}{\tau}
\newcommand{\SymplecticRel}{Z}
\newcommand{\SurfaceRel}{\rho}
\newcommand{\GroupTrunc}[2]{\GroupAlg_{#1}^{(#2)}}
\newcommand{\DualTrunc}[2]{\QuadraticAlg_{#1}^{(#2)}}
\newcommand{\Threshold}{b}

\newcommand{\ActionBound}{q}
\newcommand{\AbBound}{\ActionBound_{\ab}}
\newcommand{\SurfaceBound}{2p}
\newcommand{\Sign}{\epsilon}

\newcommand{\SK}{S_K}

\newcommand{\cyc}{\mathrm{cyc}}

\newcommand{\lin}{\mathrm{lin}}

\newcommand{\ab}{\mathrm{ab}}
\newcommand{\Trace}{\operatorname{tr}}
\newcommand{\Norm}{\operatorname{Nm}}

\theoremstyle{plain}

\newtheorem{theorem}{Theorem}[section]

\newtheorem{proposition}[theorem]{Proposition}
\newtheorem{lemma}[theorem]{Lemma}
\newtheorem{cor}[theorem]{Corollary}
\newtheorem{corollary}[theorem]{Corollary}

\newtheorem{conj}[theorem]{Conjecture}
\theoremstyle{definition}
\newtheorem{definition}[theorem]{Definition}
\newtheorem{defn}[theorem]{Definition}
\newtheorem{example}[theorem]{Example}

\newtheorem{notn}[theorem]{Notation}
\theoremstyle{remark}

\newtheorem{remark}[theorem]{Remark}

\begin{document}

\title[The completed group algebra and formality]{On the completed group algebra and formality for pro-$p$ groups}

\author{Ambrus P\'al}
\address{Mathematical Institute, E\"otv\"os Lor\'and University, H-1117 Budapest, Hungary; 
\newline \hspace*{3.2mm} 
Department of Mathematical Sciences, UAEU,  UAE}
\email{ambrus.pal@uaeu.ac.ae}

\author{Gereon Quick}
\address{Department of Mathematical Sciences, NTNU, NO-7491 Trondheim, Norway}
\email{gereon.quick@ntnu.no}
\thanks{Both authors were partially supported by the project \emph{Pure Mathematics in Norway} funded by the Trond Mohn Foundation.}


\begin{abstract} 
We study finite-order formality of continuous mod-$p$ cochains via filtered reconstructions of completed group algebras. 
For arbitrary pro-$p$ groups with quadratic cohomology, we prove that $A_n$-formality yields a cup-comparison through degree $n$, 
using closed augmentation filtrations. 
We show that under Koszulity the converse holds. 
We then determine the exact $A_n$-formality range for every Demushkin group and give recursive formulas for all elementary type pro-$p$ groups, 
including the exceptional cases at $p=2$. 
For pro-$p$ completions of closed orientable surface groups of genus at least two, 
the first obstruction occurs in degree $2p$ and is detected by integral torsion in zeroth Hochschild homology. 
Combined with a local–global principle, 
the classification determines weak $A_n$-formality for number fields not containing $\mu_p$, for odd $p$. 
We also study compatibility with coproducts. 
The augmented $E_2$-structure on continuous cochains determines the pro-$p$ group, 
but, for a nontrivial group, 
these cochains are not augmented $E_2$-equivalent to their cohomology equipped with the structure induced by graded commutativity.  
We therefore study the obstruction for compatibility with coproducts at a finite level.  
We show that no nontrivial pro-$p$ group admits a coproduct-comparison through degree $p$. 
We show that, for every nontrivial elementary type pro-$p$ group, such comparisons exist precisely through degrees $1\le n <p$. 
\end{abstract}

\maketitle

\tableofcontents

\section{Introduction}

We first provide a brief overview of our results. 
Then we describe the content of the paper in more detail. 

\subsection{Summary of results} 

Let $p$ be a prime number. 
The aim of this paper is to analyse the following question:  
How much of a pro-$p$ group can be recovered from its mod-$p$ cohomology ring? 
We study this question through the completed group algebra $\FpG$ and its augmentation filtration. 
The completed group algebra governs continuous representations of $G$, while its coproduct records their tensor products. 
These structures lead to two reconstruction problems: 
recovering the algebra from the cup-product, and recovering it together with its coproduct. 
We determine the precise finite ranges of both reconstructions for elementary type pro-$p$ groups. 
The algebraic range depends on the group, 
whereas, for nontrivial groups, compatibility with coproducts has a uniform sharp bound at the prime $p$.

Our motivation comes in part from Galois cohomology. In their work on Massey products, Hopkins and Wickelgren asked whether Galois cochain algebras are formal \cite{HW}. 
Formality would mean that the cohomology ring retains 
the entire quasi-isomorphism type of the associative cochain algebra. 
In \cite{PQ}, we proved that $\Cb(G,\F_p)$ is
$A_\infty$-formal for every real projective group $G$,  
%
and, in \cite{PQ2}, we showed that a real projective pro-$2$ group is determined, up to isomorphism, by its
graded mod-$2$ cohomology ring.  
These results provide positive instances of both formality
and reconstruction from the cup-product. 
However, there are also nonformality results of Positselski and Merkurjev--Scavia \cite{PoMoscow,MSNF}. 
This makes it natural to ask at which order formality first fails. 
%

%
Transferring the differential graded algebra structure of continuous cochains $\Cb(G,\F_p)$ to cohomology produces a minimal $A_\infty$-structure whose binary multiplication is the cup-product. 
For $n\ge3$, the cochain algebra is $A_n$-formal if the transferred structure can be chosen with $m_3=\cdots=m_n=0$. This requires the simultaneous elimination of higher operations through order $n$. It therefore measures how far the cup-product describes the cochain algebra before additional structure becomes unavoidable.

Our first result gives an algebraic interpretation of this condition. 
Suppose initially that $G$ is finitely generated and its cohomology algebra is quadratic. 
We write $\Hb(G,\F_p)^!$ for its quadratic dual and $I_G$ for the augmentation ideal of $\FpG$. 
We prove that $A_n$-formality yields an isomorphism of augmented filtered algebras
\[
\FpG/I_G^{n+1} \;\cong\;\Hb(G,\F_p)^!/(\Hb(G,\F_p)^!)_{\ge n+1}
\]
inducing the canonical identification in degree one. 
We call such an isomorphism a {\em cup-comparison through degree $n$}. 
If the cohomology algebra is Koszul, the converse holds. 
The same conclusions hold for arbitrary pro-$p$ groups
under the corresponding cohomological hypotheses, 
using closed augmentation powers and the profinite quadratic model   
of Definition \ref{def:cup-comparison}.  
Thus, under Koszulity, $A_n$-formality is equivalent to recovering this filtered truncation from the cup-product. 
The comparison includes how successive filtration quotients fit together. 
This gives a finite-order refinement of the relationship between Koszulity and formality studied by Positselski in \cite{Po}.
%

We then apply this criterion to determine the exact $A_n$-formality range for every Demushkin group, 
including the exceptional cases at $p=2$. 
A particularly striking example is the pro-$p$ completion of the fundamental group 
of a closed orientable surface of genus at least two. 
Its continuous mod-$p$ cochains are $A_n$-formal precisely for $3\le n<2p$, 
i.e., the first obstruction occurs at $2p$. 
The proof detects this obstruction through $p$-torsion in the zeroth Hochschild homology of an associated integral preprojective algebra, using Schedler's work \cite{Schedler}. 
Our full Demushkin classification also accounts for obstructions
arising from power terms in the defining relations,  
and we treat the exceptional cases at $p=2$.   
For odd $p$ and a pro-$p$ Demushkin group with invariant $q>0$, 
the first obstruction occurs at $q$ in rank two and at $\min\{q,2p\}$ in rank at least four.  
For pro-$2$ Demushkin groups with more than two generators, 
the $A_3$-formality result  proven in  \cite[Theorem 1.2]{PQtwo} is optimal. 
%

Our classification of $A_n$-formality extends to elementary type groups by explicit rules for free pro-$p$ products and cyclotomic semidirect products.  
These constructions are central to Efrat's programme for describing finitely generated maximal pro-$p$ Galois groups \cite{Efrat_conjecture}. 
Free products take the minimum of the first obstruction degrees of their factors, while cyclotomic extensions can introduce additional obstructions controlled by the orientation. 
At $p=2$, orientations which are nontrivial modulo four require separate treatment and can obstruct $A_3$-formality even when the base group is formal at every finite order. 
%

Our results on Demushkin groups also have an arithmetic consequence. 
Combining the classification with the local--global principle of our companion paper \cite{PQNF} 
determines weak $A_n$-formality for number fields $K$ when $p$ is odd and $\mu_p\not\subset K$. 
Weak $A_n$-formality requires that, for every finite-dimensional
subspace $V\subset H^1$, a transferred minimal structure can be
chosen with $m_r|_{V^{\otimes r}}=0$ for $3\le r\le n$, 
where the choice may depend on $V$. 
The local Demushkin calculations determine the global weak formality range. 
For example, the continuous cochains of the absolute Galois group of $\Q$ are weakly $A_n$-formal exactly for $3\le n<p$.  
%

Our second reconstruction problem concerns the additional
$E_2$-structure on normalised continuous cochains. 
The brace operations induce a multiplication on the reduced bar
construction, whose degree-zero cohomology recovers the Hopf algebra
of continuous $\F_p$-valued functions on $G$. 
Hence the augmented $E_2$-equivalence class of these cochains
determines $G$ as a topological group. 
For every nontrivial pro-$p$ group, however, these cochains are not
augmented $E_2$-equivalent to their cohomology equipped with its
graded-commutative product and trivial positive braces.
We then analyse how much of the coproduct structure can be recovered at finite order.  
A {\em coproduct-comparison through degree $n$} is a cup-comparison through degree $n$ compatible, 
modulo total tensor degree $n+1$, 
with the group coproduct and the coproduct making the degree-one generators of the quadratic model primitive. 
We show that no nontrivial pro-$p$ group admits such a comparison through degree $p$. 
For every nontrivial elementary type group, this bound is sharp, 
i.e., coproduct comparisons exist exactly through degrees $1\le n<p$.  
Next, we describe our results in more detail. 


\subsection{Comparison of cup-products}\label{sec:cup_intro}
Let $\F_p\llbracket G\rrbracket$ denote the completed group algebra, 
and let $I_G$ denote its augmentation ideal. 
We assume that $\Hb(G,\F_p)$ is quadratic, 
and we write $Q_G \coloneqq \Hb(G,\F_p)^!$ for its quadratic dual, 
with its degree filtration denoted by $(Q_G)_{\ge r}$. 
To simplify the exposition, we assume here that $G$ is finitely generated. 
The algebra $Q_G$ is completely determined by the cup-product in $\Hb(G,\F_p)$. 
We therefore call an isomorphism of augmented filtered algebras
\[
\phi_n\colon \FpG/I_G^{n+1} \xrightarrow{\;\cong\;}Q_G/(Q_G)_{\ge n+1}
\]
whose degree-one map is the canonical identification
$I_G/I_G^2 \xrightarrow{\cong} H^1(G,\F_p)^\vee$, 
defined by 
$(g-1) \mapsto \bigl(\chi\mapsto\chi(g)\bigr)$, 
a \emph{cup-comparison through degree $n$}. 
Thus, a cup-comparison recovers a filtered truncation of $\FpG$
from the cup-product, including how its successive filtration
quotients fit together.  
For the correct replacement of $Q_G$ and definition of cup-comparison when $G$ is not finitely generated, 
we refer to Definition \ref{def:cup-comparison}. 

\begin{theorem}\label{thm:A_n-formal_graded_Koszul_general_intro} 
Let $G$ be a pro-$p$ group such that 
$\Hb(G,\F_p)$ is quadratic and let $n\ge3$. 
If $\Cb(G,\F_p)$ is $A_n$-formal then $G$ has a cup-comparison through degree $n$.  
If $\Hb(G,\F_p)$ is Koszul, 
then the existence of a cup-comparison through degree $n$ for $G$ 
implies that $\Cb(G,\F_p)$ is $A_n$-formal. 
\end{theorem}

%
We prove Theorem \ref{thm:A_n-formal_graded_Koszul_general_intro} 
in two steps. 
First we show in Theorem \ref{thm:A_n-formal_graded_general}  that, 
when $\Hb(G,\F_p)$ is a quadratic algebra, then  
$A_n$-formality of $\Cb(G,\F_p)$ allows the construction of the  
cup-comparison through degree $n$. 
Second, we show in Theorem  \ref{thm:A_n-formal_graded_Koszul_general} 
that under Koszulity the converse holds, too. 
For the reader familiar with Positselski's work in  \cite{Po}, 
we note that Theorem \ref{thm:A_n-formal_graded_Koszul_general_intro}  
may be viewed as a finite-order refinement of \cite[Theorem 6.2]{Po}. 
In particular, 
Theorem \ref{thm:A_n-formal_graded_Koszul_general_intro}
provides an obstruction for the precise level at which $A_n$-formality fails. 
Moreover, Theorem \ref{thm:A_n-formal_graded_Koszul_general_intro}  
provides a filtered reconstruction,  
rather than merely a description of the associated graded algebra.  
The augmentation filtration also governs the Zassenhaus filtration
$G_{(r)}=\{g\in G:g-1\in \overline{I_G^r}\}$ on $G$. 
See also Remark \ref{rem:A_3-formal_graded_significance_intro}. 
%

\subsection{$A_n$-formality for Demushkin groups}\label{sec:Demushkin_intro}
Next, we apply Theorem \ref{thm:A_n-formal_graded_Koszul_general_intro}    
to an important class of pro-$p$ groups. 
We recall that a pro-$p$ group $G$ is a Demushkin group if 
$H^1(G,\F_p)$ is finite, $\dim_{\F_p}H^2(G,\F_p) =1$, 
and the cup-product defines a non-degenerate pairing. 
The only finite Demushkin group is $\Z/2$ and $\Cb(\Z/2,\F_2)$ is known to be formal. 
Infinite Demushkin groups are Poincar\'e groups of dimension two 
and play an important role for example in number theory 
since the maximal pro-$p$ quotients of absolute Galois groups of local fields 
that contain a primitive $p$-th root of unity are Demushkin groups 
or are trivial. 
Let $G$ be an infinite pro-$p$ Demushkin group of rank $d$, 
and let $G^{\ab}$ denote its abelianisation. 
We have either $G^{\ab} \cong \Z_p^{d}$ or 
$G^{\ab} \cong \Z/p^f\Z \times \Z_p^{d-1}$ 
with $f \ge 1$.  
We set $q=0$ in the first case and $q=p^f$ in the second case. 
By the work of Demushkin \cite{Demushkin, Demushkin2}, 
the number $q$ is an invariant of $G$ which, together with the rank $d$, 
determines $G$ completely when $q \ne 2$. 
In this case, $d$ must be even. 
For $q=2$, there are three different types of pro-$p$ Demushkin groups, one with $d$ odd. 
See the works of Labute \cite{Labute} and Serre \cite{SerreDem}. 
For a pro-$p$ group $G$, we define the first obstruction to formality by
\[
 \Threshold(G) \coloneqq \min\{n\ge3:\Cb(G,\F_p) \text{ is not }A_n\text{-formal}\}, 
\]
with $\Threshold(G)=\infty$ if this set is empty. 
Thus, $G$ is $A_n$-formal precisely for $3\le n<\Threshold(G)$. 
The value $\infty$ means formality at every finite order. 
%
Assuming $\Hb(G,\F_p)$ is Koszul, $b(G)$ gives us the first degree 
at which a cup-comparison fails to exist. 
We prove the following result. 

\begin{theorem}\label{thm:Demushkin-complete-intro} 
Let $G$ be an infinite pro-$p$ Demushkin group of rank $d$ with invariant $q$. 
Let $q^* \coloneqq q$ if $q>0$ and $q^* \coloneqq \infty$ if $q=0$. 
Then $\Threshold(G)$ is determined as follows: 
\begin{enumerate}
\item For $q\ne 2$,  $b(G) = q^*$ when $d=2$,  
and $b(G) = \min\{q^*, 2p\}$ when $d \ge 4$. 
\item For $q = 2$,  $b(G) = 4$ when $d \ge 3$, 
and $b(\Z_2\rtimes_{-1}\Z_2) = \infty$ 
and $b(\Z_2\rtimes_{-(1+2^f)}\Z_2) = 2^{f+1}$ 
with $2 \le f  < \infty$, 
where a topological generator of  
$\Z_2$ acts by the indicated scalar. 
\end{enumerate}
\end{theorem}


Theorem \ref{thm:Demushkin-complete-intro} shows 
that, for Demushkin groups with more than two generators, 
the main threshold for $A_n$-formality is $\min \{q^*, 2p\}$ when $p$ is odd, 
and $2p=4$ when $p=2$.  

\begin{example}\label{example:surface_group_intro}
A pro-$p$ Demushkin group with invariant $q=0$ 
and $d = 2g$ generators arises as the pro-$p$ completion 
$\pi(\Sigma_g)(p)$ 
of the  fundamental group of a closed connected orientable surface $\Sigma_g$ of genus $g \ge 1$. 
Theorem \ref{thm:Demushkin-complete-intro} shows that, 
for $g=1$,  $\Cb(\pi(\Sigma_1)(p),\F_p)$ is $A_n$-formal for all $n \ge 3$, 
whereas, for $g \ge 2$,  
$\Cb(\pi(\Sigma_g)(p),\F_p)$ is $A_n$-formal for all $3 \le n < 2p$,
but it is not $A_{2p}$-formal. 
\end{example}


To prove Theorem \ref{thm:Demushkin-complete-intro} 
we first consider the case $q=0$ of Example \ref{example:surface_group_intro} 
in Theorem \ref{thm:surface}. 
The assertion on the positive range follows from a 
direct construction of the comparison isomorphism. 
The obstruction for surface groups is detected 
by torsion in the zeroth Hochschild homology of the 
integral quadratic algebra associated with the surface relation,  
followed by reduction modulo $p$.  
Schedler's work  in \cite[Theorem 1.1.4]{Schedler}, 
where Schedler studies torsion in the zeroth Hochschild homology 
of certain integral preprojective algebras, 
implies  a difference of the dimensions of the zeroth Hochschild homology groups 
of the algebras to be compared. 
Then we transfer the result to $q = p^f \ge 3$ 
where the additional obstruction in degree $q$ arises from the additional 
factor $(1+X_1)^q = 1 + X_1^q$ in $\FpG/I_G^{q+1}$ coming from the group relation. 
%


\subsection{Relation to Massey vanishing and weak formality for number fields}\label{sec:Massey_intro}
Demushkin groups play an important role in number theory. 
We now briefly explain the relation of our results to previous formality results and the Massey vanishing conjecture. 
Then we explain the consequences of Theorem \ref{thm:Demushkin-complete-intro} 
for number fields. 
Let $p$ be a prime, $F$ be a field, and let $G_F$ be its absolute Galois group. 
Let $\Cb(G_F,\F_p)$  denote the differential graded algebra  
of continuous inhomogeneous cochains. 
In \cite{HW}, Hopkins and Wickelgren proved that all defined triple Massey products 
of classes in $H^1(G_F,\F_2)$ for local and global fields vanish, 
and asked whether $\Cb(G_F,\F_2)$ is formal, 
i.e., whether $\Cb(G_F,\F_2)$ and $\Hb(G_F,\F_2)$, up to quasi-isomorphism, 
contain the same information after all. 
While Positselski \cite{PoMoscow, Po} showed 
that $\Cb(G_F,\F_2)$ is not formal in general for  local fields, 
Min\'a\v c and T\^an conjectured in \cite[Conjecture 1.6]{MT2} that 
the computation of Hopkins--Wickelgren generalises and that all fields satisfy $n$-Massey vanishing with respect to $p$, 
i.e., all $n$-fold Massey products of elements in $H^1(G_F,\F_p)$ vanish whenever they are defined. 
In fact, by the work of 
Efrat--Matzri \cite{EM17} and Min\'a\v c--T\^an \cite{MT1}, 
all fields satisfy triple Massey vanishing with respect to all primes. 
For a more recent, independent proof, see \cite{Lam_etal}. 
In \cite{HarpazWittenberg}, Harpaz--Wittenberg showed 
that number fields satisfy $n$-Massey vanishing with respect to all primes. 
More recently, Merkurjev--Scavia proved in \cite{MS2} 
that all fields satisfy fourfold Massey vanishing with respect to $p=2$.  
Other cases of the conjecture have been proven in \cite{MTE}, \cite{PQ}, \cite{PSz}, and \cite{Quadrelli}. 
Maire--Min\'a\v c--Ramakrishna--T\^an 
\cite{MMRT} show that number fields not containing all $p$-th roots of unity 
even satisfy a strong form of $n$-Massey vanishing. 

However, Galois cochain algebras need not be formal at $p=2$. 
Examples of Harpaz and
Wittenberg \cite[Example A.15]{GMT}, 
and later Merkurjev and Scavia in \cite{MS1,MSNF} 
show that fourfold Massey products need not be defined when all neighbouring cup
products vanish.  
This shows that 
$\Cb(G_{\Q}, \F_2)$ is not $A_3$-formal. 
In \cite{PQNF}, we show that $\Cb(G_K, \F_p)$ 
is not $A_3$-formal when $p$ is an odd prime 
and $K$ is a number field with $\mu_p \not\subset K$.  
However, in \cite[Definition 2.5]{PQNF},  we also introduce the following weaker notion 
for which Theorem \ref{thm:Demushkin-complete-intro} has interesting consequences. 
Let $\Cb$ be a connected differential graded algebra with cohomology concentrated in degrees $0$, $1$, and $2$. 
For example, $\Cb(G,\F_p)$ for an infinite pro-$p$ Demushkin group and 
$\Cb(G_K,\F_p)$ of a number field when $p$ is odd satisfy this hypothesis. 
Then we say that $\Cb$ is \emph{weakly $A_n$-formal}  
if, for every finite-dimensional vector subspace $V\subset H^1$, 
there is a transferred minimal structure  on $\Hb(\Cb)$ for which 
$m_3|_{V^{\otimes3}} = \cdots = m_n|_{V^{\otimes n}} = 0$.  
Genuine $A_n$-formality implies weak $A_n$-formality. 
Now let $p$ be an odd prime and $K$ be a number field with 
$\mu_p\not\subset K$.  
For a place $v$ of $K$, we let $K_v$ denote the corresponding local field. 
In \cite[Theorem 5.5]{PQNF}, we show the following 
local-global principle for weak $A_n$-formality for number fields: 
$\Cb(G_K,\F_p)$ is weakly $A_n$-formal 
if and only if $\Cb(G_{K_v},\F_p)$ is $A_n$-formal for every place $v$ of $K$. 

\begin{notn}\label{not:q-places_intro}
Let $\SK$ denote the set of places of $K$. 
For a finite place $v \in S_K$ with $\mu_p \subset K_v$, 
we let $q_v$ denote the maximal power of $p$ for which $\mu_{q_v} \subset K_v$. 
\[
q_v^* \coloneqq 
\begin{cases}
\infty, & v\text{ is archimedean or }\mu_p\not\subset K_v,\\ 
q_v,  & v\text{ is finite},\ v\nmid p,\ \mu_p\subset K_v,\\
\min\{q_v,2p\}, & v\mid p,\ \mu_p\subset K_v.
\end{cases}
\]%
\end{notn}
%
%
We note that, by \cite{Demushkin, Demushkin2, Labute, SerreDem}, see also for example \cite[Section 7.5]{NSW}, 
for a finite place $v \in \SK$ such that $\mu_p\subset K_v$, 
the maximal pro-$p$ quotient $G_{K_v}(p)$ of $G_{K_v}$ is a Demushkin group 
of rank two when $v \not\vert p$ 
and rank $[K_v : \Q_p] + 2 \ge 4$ when $v \vert p$. 
Since the quotient map $G_{K_v} \to G_{K_v}(p)$ induces a quasi-isomorphism 
$\Cb(G_{K_v}(p),\F_p) \to \Cb(G_{K_v},\F_p)$ (see for example \cite[Remark 1.4]{MPQT}),  
$\Cb(G_{K_v},\F_p)$ is $A_n$-formal 
if and only if $\Cb(G_{K_v}(p),\F_p)$ is $A_n$-formal. 
At finite places not containing $\mu_p$, 
local Tate-duality gives $H^2(G_{K_v},\F_p)=0$, 
so $\Cb(G_{K_v},\F_p)$ is formal. 
Archimedean places also contribute no obstruction for odd $p$. 
As a consequence of Theorem \ref{thm:Demushkin-complete-intro}  
and of the local-global principle for weak $A_n$-formality in  \cite[Theorem 5.5]{PQNF} 
we obtain the following result, see also the proof of \cite[Theorem 6.1]{PQNF}. 

\begin{theorem}\label{thm:NF_intro}
Let $n\ge 3$, $p$ be an odd prime and $K$ be a number field with 
$\mu_p\not\subset K$.  
Then $\Cb(G_K,\Fp)$ is weakly $A_n$-formal if and only if 
$n < \min_{v \in \SK}\{q_v^*\}$. 
\end{theorem}

We note that Theorem \ref{thm:NF_intro} vastly extends the weak formality result in \cite[Theorem 1.3]{PQNF}. 

\begin{example}\label{example:Q_intro}
For $K=\Q$ and every odd prime $p$, 
$\Cb(G_{\Q},\Fp)$ is weakly $A_n$-formal if and only if  $3 \le n < p$. 
To compute the minimum $\min_{v \in S_{\Q}}\{q_v^*\}$, 
we observe that $\R$ and $\Q_p$ do not contain $\mu_p$ when $p$ is odd. 
Hence $q^*_{\infty} = q_p^* = \infty$. 
For a rational prime $\ell \ne p$, 
Hensel's lemma gives $\mu_{p^r} \subset \Q_{\ell}$ if and only if $p^r \vert (\ell -1)$. 
Thus, 
$q_{\ell}^* = p^{v_p(\ell -1)}$ when $\ell \equiv 1 \pmod{p}$ 
and 
$q_{\ell}^* = \infty$ when $\ell \not\equiv 1 \pmod{p}$. 
In particular, $q_{\ell}^* \ge p$. 
Conversely, Dirichlet's theorem on arithmetic progressions provides a prime $\ell \equiv 1 + p \pmod{p^2}$. 
For such a prime, $v_p(\ell -1) = 1$, so $q_{\ell}^* =p$. 
Hence $\min_{v\in S_{\Q}}q_v^* = p$, 
and the assertion follows from Theorem \ref{thm:NF_intro}.
\end{example}

%

\subsection{$A_n$-formality for elementary type groups}\label{sec:cup_ETp_intro}

Demushkin groups are also the building blocks for the class of elementary type pro-$p$ groups 
which we now define. 
%
%
\begin{definition}
We let $\ET_p$ denote the smallest class of cyclotomic pairs, closed under isomorphisms, 
that contains the trivial pair  $(1,1)$ consisting of the trivial group and the trivial orientation, 
every pair $(\Z_p,\car)$ for any continuous homomorphism $\car \colon \Z_p \to \Z^{\times}_p$, 
and every Demushkin group with its canonical orientation, 
and that is closed under free pro-$p$ products $G_1*_pG_2$ of two pairs 
and cyclotomic extensions $\Z_p^m \rtimes_{\car_0}G_0$ by $\Z_p^m$ for finite $m \ge 1$. 
A pair $(G,\car)$ in $\ET_p$ is called an {\em elementary type pair}. 
A pro-$p$ group $G$ is {\em of elementary type} if it admits an orientation $\car$ such that $(G,\car) \in \ET_p$. 
\end{definition}
This class of groups plays an important role in algebra and number theory  
where it is related to the class of realisable finitely generated groups 
by Efrat's Elementary Type Conjecture \cite{Efrat_conjecture}.  
For more details we refer to Section \ref{subsec:ET_p}. 
We note that, as in \cite{MPQT}, we allow all Demushkin pairs in $\ET_p$. 
This is broader than the convention using only infinite Demushkin pairs of
$p$-adic type in \cite{Efrat_conjecture}.  
See Section \ref{sec:ET_p} for the precise definitions and their
Galois-theoretic motivation. 
All elementary type groups are finitely generated, and their
cohomology algebras are Koszul by \cite[Theorem A]{MPQT}.
We write 
$\GoodUnits \coloneqq 1+p\Z_p$ when $p$ is odd,  
and $\GoodUnits \coloneqq 1+4\Z_2$ when $p = 2$.  
For an orientation $\theta_0$ with image in $\GoodUnits$, define
$\ActionBound_{\theta_0}=\infty$ if $\theta_0$ is trivial and
$\ActionBound_{\theta_0}=p^s$ if
$\theta_0(G_0)=1+p^s\Z_p$.
Here $s\ge1$ for odd $p$, and $s\ge2$ for $p=2$.


\begin{theorem}\label{thm:et-complete-intro}
Together with Theorem \ref{thm:Demushkin-complete-intro}, 
the following rules determine $\Threshold(G)$ for every elementary
type pro-$p$ group: 
\begin{enumerate}
\item For $C_2$ and for all finitely generated free pro-$p$ groups, 
we have $b(G) = \infty$. 
\item For elementary type groups $G_1,G_2$,
$\Threshold(G_1*_pG_2) = \min\{\Threshold(G_1),\Threshold(G_2)\}$.  
\item Let $(G_0,\theta_0)\in\ET_p$ and
$G=\Z_p^m\rtimes_{\theta_0}G_0$, with $m\ge1$. 
If $\theta_0(G_0)\subseteq\GoodUnits$, then
$\Threshold(G)=\min\{\Threshold(G_0),\ActionBound_{\theta_0}\}$. 
If $p=2$ and $\theta_0(G_0)\not\subseteq1+4\Z_2$, then
$b(G) = 3$ when $ \dim_{\F_2}H^1(G,\F_2) \ge 3$, 
$b(\Z_2 \rtimes_{-1} C_2) = \infty$, 
$b(\Z_2 \rtimes_{-1} \Z_2) = \infty$, 
and 
$b(\Z_2 \rtimes_{u} \Z_2) = 2^{v_2(u+1)+1}$, 
where $u=\theta_0(\gamma) \ne -1$ for a topological generator $\gamma$
 of $\Z_2$ and $v_2$ is the $2$-adic valuation.
\end{enumerate}
\end{theorem}

In particular, at $p=2$, we see that $G = \Z_2^m \rtimes_{\theta_0} G_0$ 
with $(G_0,\theta_0) \in \ET_2$ and $\theta_0(G_0) \not\subseteq1+4\Z_2$ 
is $A_3$-formal if and only if $G$ has exactly two generators. 
In the following example, the nontrivial sign of the orientation obstructs  
$A_3$-formality even when the base group is $A_n$-formal for all $n \ge 3$.  

\begin{example}\label{example:p2-counterexample_intro}
Let $G_0 = \Z_2\rtimes_{-1}\Z_2$ and $\theta_0(x,m)=(-1)^m$. 
Then $(G_0,\theta_0)$ is an elementary type pair, 
and $G_0$ is $A_n$-formal for every $n \ge 3$.  
Let $G = \Z_2\rtimes_{\theta_0}G_0$ and $\theta = \theta_0 \circ \pi$, 
where $\pi \colon G \to G_0$ is the natural projection.  
Then $(G, \theta)$ is an elementary type pair. 
However, $\Cb(G,\F_2)$ is not $A_3$-formal. 
See also Example \ref{example:orientation-hypothesis}. 
\end{example}


\begin{remark}\label{rem:ETp_Massey_intro}
For an elementary type group $G$, 
the number $b(G)$ determined by Theorem \ref{thm:et-complete-intro} 
also implies the following result: 
For $3 \le n < b(G)$ and homogeneous classes $a_1, \ldots, a_n$ in $\Hb(G,\F_p)$ of arbitrary degrees  
with $a_i \cup a_{i+1} = 0$ for $1 \le i < n$,  
the Massey product $\langle a_1, \ldots, a_n \rangle$ 
is defined and contains zero.  
Since $\cd_p(\Z_p) = 1$ and hence $\cd_p(\Z_p \rtimes G) = \cd_p(G) + 1$, 
there is no bound for the mod-$p$ cohomological dimension of elementary type pro-$p$ groups. 
Hence this generalises the known results for degree-one classes 
to classes in arbitrary degrees for $n < b(G)$, see \cite{Quadrelli} and \cite{PQtwo}. 
%
%
\end{remark}


The proof of Theorem \ref{thm:et-complete-intro} 
is based on an induction over the construction of a pair $(G,\theta) \in \ET_p$ 
by taking free pro-$p$ products and suitable semidirect products
from the building blocks, 
$C_2$, $\Z_p^m$, and Demushkin pairs.   
For odd $p$, the formulas for the constructions mainly follow 
from considering the base group as a retract of the extension 
and from the way the cohomology algebras are related. 
See Theorem \ref{thm:extension}. 
The case $p=2$, however, is more subtle and requires an analysis of the central elements of $Q_G$. 
See Theorem \ref{thm:sign-extension}. 
%
%
For $A_3$-formality, in particular, we get the following sufficient criterion,
extending the Demushkin results of \cite{PQodd,PQtwo} to 
the class of elementary type pro-$p$ groups. 

\begin{corollary}\label{cor:elementary_groups_A3_formality_intro}
Let $(G,\theta)\in\ET_p$.
If $p\ge5$, then $G$ is $A_3$-formal.
The same holds for $p=3$ if $\theta(G)\subseteq1+9\Z_3$,
and for $p=2$ if $\theta(G)\subseteq1+4\Z_2$.
\end{corollary}


\begin{remark}
As we mentioned before, 
for a field containing a primitive $p$-th root of unity,
inflation from its maximal pro-$p$ Galois group induces a
quasi-isomorphism on mod-$p$ cochains, see for example 
\cite[Remark 1.4]{MPQT}. 
Hence Corollary \ref{cor:elementary_groups_A3_formality_intro} 
applies to Galois cochain algebras whenever the associated cyclotomic pair 
is of elementary type and satisfies the stated condition. 
For $p=2$ and $p=3$, this means that the field contains 
the fourth and ninth roots of unity, respectively. 
\end{remark}

\begin{remark}\label{rem:A_3-formal_graded_significance_intro}
Let  $(G,\car)$ be an elementary type pair with $\Imm(\theta) \subseteq 1 + 4\Z_2$ if $p=2$. 
By \cite[Theorem B and Theorem 3.10]{MPQT}, 
there is an isomorphism $\gr_{I_G}(\FpG) \cong Q_G$. 
The isomorphism $\phi_n \colon \FpG / I_G^{n+1} \xto{\cong} Q_G/(Q_G)_{\ge n+1}$, 
which exists when $\Cb(G,\F_p)$ is $A_n$-formal,    
provides the additional information about how the
graded pieces fit together.   
We demonstrate in the following concrete example the significance 
of $A_n$-formality and the isomorphism $\phi_n$. 
\end{remark}


\begin{example}
In fact, for the pro-$3$ groups 
$G_3 = \langle x, y \mid x^3[x,y] = 1\rangle_{\mathrm{pro}\text{-}3}$, 
and 
$G_9 = \langle x, y \mid x^9[x,y] = 1\rangle_{\mathrm{pro}\text{-}3}$, 
the graded algebras 
$\gr_{I_3}(\F_3 \llbracket G_3 \rrbracket)$ 
and $\gr_{I_9}(\F_3 \llbracket G_9 \rrbracket)$ 
are isomorphic, 
whereas the augmented filtered algebras 
$\F_3 \llbracket G_3 \rrbracket/I_3^4$ 
and $\F_3 \llbracket G_9 \rrbracket/I_9^4$ 
are not isomorphic. 
By Theorem \ref{thm:A_n-formal_graded_Koszul_general_intro}, 
this also provides a new proof that $\Cb(G_3,\F_3)$ is not $A_3$-formal, 
see also \cite[Theorem 1.2]{PQodd}. 
We note that, by Theorem \ref{thm:Demushkin-complete-intro}, 
$G_9$ is $A_8$-formal but not $A_9$-formal. 
\end{example}



\subsection{Hopf algebras and comparison of coproducts}\label{sec:coproduct_intro}

Our second reconstruction problem asks for compatibility with coproducts. 
Let $G$ be a pro-$p$ group with quadratic $\Hb(G,\F_p)$. 
The completed group algebra  $\FpG$ is equipped with a coproduct $\Delta_G$ 
with $\Delta_G(g)=g\otimes g$ and no nonzero primitive elements. 
To simplify the exposition, we assume now again that $G$ is finitely generated. 
The degree completion $\wQ_G \coloneqq \prod_{j \ge 0} (Q_G)_j$, however, 
has a coproduct for which every element of $H^1(G,\F_p)^\vee$ is primitive. 
These coproducts reflect different structures on cochains.  
The normalised cochain algebra $\Nb(G,\F_p)$ has a natural
$E_2$-structure, 
%
which enriches $\Nb(G,\F_p)$ with coherent homotopies controlling the interchange of factors. 
Here the cup-product is strictly associative and the additional structure is encoded by brace operations, 
where the first brace witnesses graded commutativity up to homotopy, 
while the higher braces encode further compatibility relations. 
For pro-$p$ group cochains, the braces induce a multiplication on the reduced bar construction, 
whose degree-zero cohomology recovers the Hopf algebra of continuous $\mathbf F_p$-valued functions on $G$, 
i.e.,  $H^0(B\Nb(G,\F_p)) \cong \Map_{\cont}(G,\F_p)$  as Hopf algebras.  
Dualising therefore recovers $\FpG$ together with its coproduct, and hence the group $G$ itself. 
In other words, the augmented $E_2$-equivalence class of
$\Nb(G,\F_p)$ determines $G$ as a topological group,  
see Theorem \ref{thm:E2_equivalence_determines_groups}.  
On $\Hb(G,\F_p)$, however, the graded-commutative product with
trivial positive braces instead gives the shuffle product on $H^0(B\Hb(G,\F_p))$, 
whose dual is the primitive coproduct on $\widehat Q_G$.   
Thus, for every nontrivial pro-$p$ group, 
$\Nb(G,\F_p)$ is not augmented $E_2$-equivalent to its cohomology $\Hb(G,\F_p)$ 
equipped with the graded-commutative product and trivial positive braces, 
see Corollary \ref{cor:coproduct_obstruction}. 
We note that, for nontrivial finite $2$-groups, this nonformality also follows
from the obstruction described in \cite[Remark 5.13]{Horel_E2}. 
We give a direct proof of this result that applies uniformly to all nontrivial pro-$p$ groups for all primes $p$. 

Although the two Hopf structures cannot agree in all degrees,
they can agree to finite order. 
We say that $G$ has a {\em coproduct-comparison through degree $n$} 
if $G$ has a cup-comparison through degree $n$ 
which is compatible with the coproducts modulo total tensor degree $n+1$.  
For a precise formulation, 
we refer to Definitions \ref{def:total_augmentation_filtration} and \ref{def:coproduct-comparison}. 
In Theorem \ref{thm:no_comparison_beyond_p}, 
we show that, for every nontrivial pro-$p$ group, 
such a coproduct-comparison cannot exist through degree $n \ge p$. 
Hence the existence of a  coproduct-comparison is a much stronger condition. 
In fact, already $G=\Z_p$ illustrates the distinction between the two
reconstruction problems. 
The cochain algebra $\Cb(G,\F_p)$ is formal, 
so $\Z_p$ has cup-comparisons at every finite order, 
but its coproduct can be compared with the primitive one only through degrees $n<p$.  
Thus, the two comparisons 
measure different information carried by continuous cochains.  
For elementary type groups, 
we show that a coproduct-comparison exists through the maximal possible degree,  
see Theorem \ref{thm:et-hopf-cutoff}.  

\begin{theorem}
\label{thm:et-hopf-cutoff_intro}
Let $G$ be a nontrivial elementary type pro-$p$ group, and let $n\ge1$. 
Then $G$ has a coproduct-comparison through degree $n$
if and only if $n < p$.
\end{theorem}


For odd $p$, the existence of a coproduct-comparison through degree $p-1$  
follows from truncated logarithms and exponentials, 
a comparison for Demushkin groups, and compatibility with the elementary type operations. 
At $p=2$, the only degree where a coproduct-comparison exists is degree one,  
where the assertion follows from the canonical identification. 
We note that, in Theorem \ref{thm:et-complete-intro}, 
the degree through which a cup-comparison 
exists for an elementary type group $G$ depends on $G$. 
In Theorem \ref{thm:et-hopf-cutoff_intro}, however, 
the degree $p-1$ through which a coproduct-comparison 
exists for an elementary type group $G$  is independent of $G$. 
However, the following example demonstrates 
that, in general, a coproduct-comparison does not exist through degree $p-1$. 

\begin{example}\label{example:Quadrelli-family}
Following \cite{Quadrelli2022}, 
we let $p\ge 5$ and let $G$ denote the finitely generated pro-$p$ group 
$G = \left\langle x_1,x_2,x_3,x_4\ \middle|\ [[x_1,x_2],x_2]\,[x_3,x_4]=1 
 \right\rangle_{\mathrm{pro}\text{-}p}$. 
This group belongs to the second family in
\cite[Theorem 1.1]{Quadrelli2022}, with $d=4$ and $n=2$. 
By \cite[Proposition 5.7]{Quadrelli2022}, 
there is a triple Massey product in $\Hb(G,\F_p)$ 
which is defined but does not contain zero. 
Hence $\Cb(G,\F_p)$ is not $A_3$-formal. 
By \cite[Example 5.2]{MPQT2} and \cite[Section 4.2]{Quadrelli2021}, 
$\Hb(G,\F_p)$ is a Koszul algebra. 
By Theorem \ref{thm:A_n-formal_graded_Koszul_general_intro}, 
$G$ does not admit a cup-comparison through degree three. 
Consequently, $G$ admits no coproduct-comparison through
degree $p-1$. 
\end{example}


\subsection{Contents} 
In Section \ref{sec:An_formal}, we recall $A_n$-formality and develop 
the Hochschild cohomological and Koszul methods used in the
proofs, including a criterion for lifting cochains  under Koszulity. 
In Section \ref{sec:group_algebra},  
we introduce  cup-comparisons using 
closed augmentation filtrations and prove their relation to
$A_n$-formality for arbitrary pro-$p$ groups. 
In Section \ref{sec:ET_p}, we recall the definition of the class 
of elementary type groups, and their relation to Efrat's Elementary Type Conjecture. 
In Section \ref{sec:An_formality_Demushkin}, 
we determine the sharp $A_n$-formality ranges for Demushkin groups at all primes. 
In Section \ref{sec:An_formality_ETp},  
we establish the rules for free pro-$p$ products and cyclotomic extensions, 
completing the classification for elementary type groups, including
extensions with nontrivial sign at $p=2$.  
In Section \ref{sec:Hopf_structures},  
we reconstruct the completed group Hopf algebra from the brace structure on normalised  cochains. 
We deduce the reconstruction of the pro-$p$ group 
from the augmented $E_2$-equivalence class of its cochains 
and we prove the corresponding $E_2$-nonformality result. 
In Section \ref{subsec:obstruction_coproduct_Zp_finite}, 
we formulate coproduct-comparisons using the total augmentation  filtration, 
we prove the universal obstruction in degree $p$, 
and we establish the sharp range $n<p$ for nontrivial
elementary type groups.


\subsection{Acknowledgements}
We are very grateful to J\'an Min\'a\v c for his encouragement during the work on this project. 
The authors acknowledge that the initial sketches of some parts of the paper were developed 
via conversations with an AI tool. 
The authors thoroughly reviewed the suggestions of the AI. 
The authors have developed all the ideas, written the entire manuscript and take full responsibility for its content.


\section{$A_n$-formality and Koszul algebras}\label{sec:An_formal}

In this section, we recall $A_n$-formality and Koszul algebras, 
and we prove a criterion for lifting cochains  under Koszulity. 

\subsection{$A_n$-formality of differential graded algebras}\label{subsec:An_formal}

We refer to \cite{Keller} for the theory of $A_\infty$-algebras. 
Let $\F$ be a field. 
We let $(\Cb, \delta, \mc_2)$ be a differential graded algebra over $\F$ with cohomology algebra $(\Hb, m_2)$. 
We also often denote the product in $\Cb$ by $\cdot$ and the product $m_2$ in $\Hb$ by $\cup$. 
We write $\Zh^i \subseteq \Ch^i$ for the cocycles in $\Ch^i$. 
By Kadeishvili's work \cite{Kad82, Kad88}, 
there is a strictly unital minimal $A_\infty$-structure
$(\Hb,m_2,m_3,m_4,\ldots)$ 
with $m_2$ the multiplication induced by $\mc_2$ and $m_n$ of degree $2-n$ 
together with a morphism of $A_{\infty}$-algebras 
$f = (f_1,f_2, f_3, \ldots) \colon (\Hb,m_2,m_3,\ldots) \to (\Cb, \delta, \mc_2,0)$ 
such that $f_1$ is a quasi-isomorphism inducing the identity after taking cohomology. 
We will refer to the $A_\infty$-structure $(\Hb,m_2,m_3,\ldots)$ 
as a {\em minimal transferred $A_\infty$-structure} on $\Hb$. 
We note that any two minimal transferred 
$A_\infty$-structures on $\Hb$ are $A_\infty$-isomorphic through an isomorphism whose linear term is the identity. 
We will therefore also refer to $(\Hb,m_2,m_3,m_4,\ldots)$ as {\em the minimal $A_\infty$-structure} on $\Hb$. 

\begin{definition}\label{def:An}
For $n\ge3$, $\Cb$ is called \emph{$A_n$-formal} if the transferred minimal $A_\infty$-structure on $\Hb$ 
can be chosen such that $m_3=m_4=\cdots=m_n=0$.
\end{definition}


\begin{example}
By \cite[Theorem 1.1]{DQ}, every differential graded $\F_2$-algebra 
whose cohomology algebra is isomorphic to 
$\F_2[a,b,c]/(ab,bc)$, with $|a|=|b|=|c|=1$, is $A_3$-formal. 
\end{example}


\begin{remark}\label{rem:A_infty_identity_for_mn} 
If $m_3=\dots=m_{n-1}=0$, then the $A_\infty$-identity for the homomorphism  
$m_n \colon (\Hb)^{\otimes n} \to \Hb$ of degree $2-n$ is given by 
\begin{align*}
0 = m_2(\One \otimes m_n) + (-1)^{n+1}m_2(m_n \otimes \One) 
+ \sum_{i=0}^{n-1} (-1)^{i+1} m_n\left(\One^{\otimes i} \otimes m_2 \otimes \One^{\otimes (n-1-i)} \right)
\end{align*}
where $\One$ denotes the identity on $\Hb$. 
\end{remark}


We are going to use the following terminology. 

\begin{notn} 
We say that a graded $\F$-vector space $W$ is {\em connected} 
if $W$ is concentrated in non-negative degrees with $W^0=\F$.  
We write $W_+ \coloneqq \oplus_{i \ge 1} W^i$. 
Let $A = \oplus_{i \ge 0} A^i$ be a connected graded algebra. 
Let $M$ be a graded $A$-bimodule. 
For $s\in \Z$, we write $M[s]$ for the graded $A$-bimodule given in degree $n$ by $M[s]^n = M^{n+s}$, 
where $A$ acts on the left by $a\cdot_{M[s]}m = (-1)^{s|a|}am$ and from the right by $m \cdot_{M[s]} a = ma$. 
\end{notn}

Once $m_3=m_4=\cdots=m_{n-1}=0$, 
the obstruction to finding a transferred minimal 
$A_\infty$-structure on $\Hb$ with trivial $m_n$ lies in the graded Hochschild cohomology group $\HH^{n,2-n}(\Hb,\Hb)$. 
We now recall the definition of graded Hochschild cohomology. 
Let $A = \oplus_{i \ge 0} A^i$ be a connected graded algebra. 
Let $M$ be a graded $A$-bimodule. 
%
%
We let $\gHom_{\F}(A_+, M)$ denote the graded $\F$-vector space
with degree $s$ component given by $\F$-linear graded maps $f \colon A_+ \to M[s]$. 
The {\it normalised Hochschild complex} of $A$ with coeﬃcients in $M$,  
denoted by $C^{\bullet,*}(A,M)$, is defined as follows. 
We set 
\begin{align*}
C^{n,s}(A,M) \coloneqq  \gHom^s_{\F}(A_+^{\ot n}, M) 
\end{align*}
with differential $\dee^{n-1} \colon C^{n-1,s}(A,M) \to C^{n,s}(A,M)$ 
defined by 
\begin{align}\label{eq:HH_differential}
\dee^{n-1}(f)(a_1, \ldots, a_{n}) \coloneqq & ~  (-1)^{s|a_1|}a_1f(a_2, \ldots, a_{n})  
 + (-1)^{n} f(a_1, \ldots, a_{n-1})a_{n} \\
& ~~~ + \sum_{i=1}^{n-1} (-1)^i f(a_1, \ldots, a_ia_{i+1}, \ldots, a_{n})  \nonumber 
\end{align}
where $|a_1|$ denotes the degree of the element $a_1$. 
A Hochschild cochain in degree $(n,s)$ with coefficients in $M$ is thus given by a multilinear function 
from $n$-tuples of elements of $A_+$ to $M$ which raises the degree by $s$. 
We note that the differential only changes the first grading denoted by $\bbb$. 
The {\it Hochschild cohomology group} $\HH^{n,s}(A,M)$ is the $n$th cohomology group of the complex 
$(C^{\bbb,s}(A,M), \partial)$. 
The groups $\HH^{\bullet, *}(A,M)$ are equipped with a cohomological grading $\bullet$, 
and an internal grading $*$ induced by the grading of $A$ and $M$.  
%
%

\begin{remark}
Evaluating the identity for $m_n$ in Remark \ref{rem:A_infty_identity_for_mn} 
on homogeneous elements and comparing with \eqref{eq:HH_differential} 
shows that $m_n$ is a Hochschild cocycle and defines an element $[m_n] \in \HH^{n,2-n}(\Hb,\Hb)$.  
\end{remark}

%

\subsection{Koszul algebras} 

From now on we will assume that $\Hb$ is the following type of graded algebra. 

\begin{definition}
Let $V$ denote an $\F$-vector space, 
and let $T(V)$ denote its graded tensor algebra over $\F$.  
For a linear subspace $R \subseteq V \otimes V$, 
let $(R)$ denote the two-sided ideal in $T(V)$ 
generated by $R$. 
We recall from \cite{ppqa} that a graded algebra 
of the form $T(V)/(R)$ is called a {\em quadratic algebra}. 
\end{definition}

%
%
For any quadratic algebra $A$, 
we can define the following chain complex of free graded $A$-bimodules. 

\begin{definition}\label{def:Koszulcomplex}
Let $A=T(V)/(R)$ be a quadratic algebra over $\F$. 
We denote by $K_i^i(A)$ the $\F$-linear subspace defined by $K_0^0(A) = \F$,  
$K_1^1(A) = V$, $K_2^2(A) = R$ and 
\begin{align*}
K_i^i(A) = \bigcap_{0\le j \le i-2} V^{\otimes j} \otimes R \otimes V^{\otimes i-j-2} \subseteq V^{\otimes i} ~ \text{for}~i\ge 3.
\end{align*}
We set $K_i(A)=A\otimes K_i^i(A)\otimes A$. 
We set $d_0 = 0$, and for each $i\ge 1$, we define a homomorphism $d=d_i \colon K_i(A) \to K_{i-1}(A)$ by
\[
d_i (a\otimes x_1 \otimes \cdots \otimes x_i \otimes a') \coloneqq 
(ax_1) \otimes x_2 \otimes \cdots \otimes x_i \otimes a' + (-1)^i a \otimes x_1 \otimes x_2 \otimes \cdots \otimes (x_ia')
\]
where $x_1, \ldots, x_i \in V$ and $a,a' \in A$.  
%
%
Since $R\subset V^{\otimes 2}$ generates the relations in $A$, it is clear that $d^2=0$. 
We refer to the chain complex $(K(A),d)$ as the \emph{Koszul complex of $A$}.  
%
\end{definition}


\begin{definition}\label{def:Koszulity}
A quadratic algebra $A$ is called {\em Koszul}
if its Koszul complex $K(A)$ is
a resolution of $A$ as a graded $A$-bimodule,
i.e., if $H_n(K(A)) = 0$ for $n > 0$
and $H_0(K(A)) = A$.
\end{definition}


\subsection{Koszulity and  $A_n$-formality}

Let $\Cb$ be a connected differential graded algebra 
such that its cohomology $\Hb$ is a quadratic algebra. 

\begin{notn}\label{notn:bar_shifted}
Let $W$ be a graded vector space. 
%
We let 
$\oT(W)
 = \F \oplus \bigoplus_{n \ge 1}(W)^{\otimes n}$,   
denote the tensor coalgebra 
with comultiplication $\Delta \colon \oT(W) \to \oT(W) \otimes \oT(W)$ given by 
\begin{align*}
\Delta(w_1,\ldots,w_n) = \sum_{0 \le i \le n} (w_1,\ldots,w_i) \otimes (w_{i+1}, \ldots, w_n)
\end{align*}
where an empty tensor denotes $1$. 
We let $\pr_n \colon \oT(W) \to W^{\ot n}$ denote the projection to tensor length $n$. 
%
%
We recall that a {\em graded coderivation of degree one} is a map $b_W \colon \oT(W) \to \oT(W)$ 
such that $\Delta \circ b_W = (b_W \otimes \One + \One \otimes b_W) \circ \Delta$. 
All coderivations we consider satisfy $b_W(1) = 0$. 
Now let $V$ be a connected graded vector space. 
We let $sV_+$ be the shifted graded space in which $sv$ 
has degree $|sv| = |v|-1$. 
We let $\iota_r \colon V_+^{\otimes r} \to (sV_+)^{\otimes r}$ 
be the linear map defined by 
$v_1 \ot \cdots \ot v_r \mapsto sv_1 \ot \cdots \ot sv_r$. 
Here, we note that  there is no additional Koszul sign.  
%
%
We write 
\begin{align*}
\mathrm B(V) \coloneqq \oT(sV_+)
 = \F \oplus \bigoplus_{n \ge 1}(sV_+)^{\otimes n} 
\end{align*} 
for the associated bar coalgebra. 
%
%
A graded coderivation $b_{V}$ of degree one on $B(V)$ is determined by its components 
\begin{align*}
b_{V,n} = \pr_1 \circ b_V |_{(sV_+)^{\otimes n}} \colon (sV_+)^{\otimes n} \to sV_+.
\end{align*}
We call $b_{V,n}$ the {\em length one component} of $b_V$. 
Similarly, a family of maps 
\[
b_{V,n} \colon (sV_+)^{\otimes n} \to sV_+
\]
of degree one determines a coderivation $b_V$ of degree one 
whose components are maps $\One^{\otimes r} \ot b_{V,n} \ot \One^{\otimes t}$. 
\end{notn}


\begin{remark}\label{rem:barmaps_and_HH}
As in \cite[\S 3.6]{Keller}, 
for $n\ge 1$, the commutative diagram 
\begin{align}\label{eq:coderivation_square}
\xymatrix{
(sV_+)^{\otimes n} \ar[r]^-{b_n} & sV_+ \\
V_+^{\otimes n} \ar[r]^-{m_n} \ar[u]^-{s^{\ot n}} & V_+ \ar[u]_-{s}
}
\end{align}
defines a bijection between linear maps 
$b_n \colon (sV_+)^{\otimes n} \to sV_+$ of degree one 
and linear maps 
$m_n \colon V_+^{\otimes n}  \to V_+$ 
of degree $2-n$. 
\end{remark}


\begin{remark}\label{rem:coderivations_and_A_infty-structures}
By \cite[\S 3.6]{Keller}, 
\eqref{eq:coderivation_square} defines 
a bijection between strictly unital augmented $A_{\infty}$-structures on $V$ and 
coalgebra differentials on $B(V)$, i.e., 
coderivations $b_V$ satisfying $b_V^2=0$. 
For  a connected differential graded algebra $(\Cb, \delta, \mc_2)$, 
the corresponding graded coderivation $b_{\Cb} \colon B(\Cb) \to B(\Cb)$ 
of degree one is given by 
\begin{align}\label{eq:higher-bar-signs}
b_{\Cb,1} \circ s = s \circ \delta, 
b_{\Cb,2} \circ (s \otimes s)  = s \circ \mc_2, 
b_{\Cb,j}  = 0 ~\text{for} ~ j \ge 3.
\end{align}
A minimal structure $(\Hb,\{m_r\})$ 
determines a graded coderivation $b_{\Hb} \colon B(\Hb) \to B(\Hb)$ 
of degree one such that 
\begin{align}\label{eq:higher-bar-signs_H}
b_{\Hb,1} = 0 
~ \text{and} ~ 
b_{\Hb,2} \circ (s \otimes s) = s \circ m_2. 
\end{align}
%
Moreover, 
the $A_{\infty}$-morphism $f$ corresponds to a degree-zero 
coaugmentation preserving coalgebra map 
$F \colon B(\Hb) \to B(\Cb)$ such that 
$b_{\Cb} \circ F = F \circ b_{\Hb}$. 
We will therefore also refer to a minimal $A_{\infty}$-structure on $\Hb$ 
as a pair $(b_{\Hb}, F)$ consisting of a coderivation satisfying \eqref{eq:higher-bar-signs_H} 
and a coalgebra map $F$ as above. 
If $\Cb$ is $A_n$-formal, 
we can choose a minimal $A_{\infty}$-structure 
such that 
\begin{align}\label{eq:higher-bar-signs_H_An-formal}
b_{\Hb,1} = 0, 
b_{\Hb,2} \circ (s \otimes s)  = s \circ m_2, 
b_{\Hb,j} = 0 ~\text{for} ~  3 \le j \le n.
\end{align}
\end{remark}


\begin{notn}
For $i,j \ge 1$, we let 
$\Delta_{i,j} \colon K^{i+j}_{i+j}(\Hb) \into K^i_i(\Hb) \otimes K^j_j(\Hb)$ 
denote the natural inclusion given by  
splitting a tensor after its $i$-th factor. 
\end{notn}


\begin{lemma}\label{lemma:A_n_cochain_identities}
Let $n \ge 3$, 
and let $\Cb$ be a connected differential graded algebra 
such that its cohomology $\Hb$ is a quadratic algebra 
and such that $\Imm(\delta \colon \Ch^0 \to \Ch^1) = \{0\} \subset \Zh^1$. 
Let $f_1^1$ be the canonical identification $H^1 \xto{=} \Zh^1$. 
Assume that $\Cb$ is $A_n$-formal. 
Then there are $\F$-linear maps $f^r_r \colon K^r_r(\Hb) \to \Ch^1$ 
for $2 \le r \le n$ such that 
\begin{align}\label{eq:higher-twisting}
\delta f^r_r = - \sum_{i=1}^{r-1}\mc_2 \circ (f^i_i \otimes f^{r-i}_{r-i}) \circ \Delta_{i,r-i} ~ 
\text{for} ~ 2 \le r \le n, 
\end{align}
where tensor products of the maps $f^i_i$ are tensor products of linear maps 
without an additional Koszul sign, 
i.e., $(f^i_i \otimes f^{r-i}_{r-i})(u \ot v) = f^i_i(u) \otimes f^{r-i}_{r-i}(v)$. 
\end{lemma}
\begin{proof}
Since $\Cb$ is $A_n$-formal by assumption,  
we can choose a minimal $A_{\infty}$-algebra structure $(\Hb,\{m_r\})$ 
such that $m_3 = \cdots = m_n = 0$ 
together with a quasi-isomorphism of $A_{\infty}$-algebras 
$f = (f_1, f_2, f_3, \ldots) \colon (\Hb,\{m_n\}) \xto{\simeq} (\Cb, \delta, \cdot)$ 
inducing the identity after taking cohomology. 
By Remark \ref{rem:coderivations_and_A_infty-structures}, 
there are corresponding coderivations $b_{\Cb}$ and $b_{\Hb}$ 
as in \eqref{eq:higher-bar-signs} and \eqref{eq:higher-bar-signs_H_An-formal}, respectively. 
Let $F \colon B(\Hb) \to B(\Cb)$ be the 
degree-zero coaugmentation preserving coalgebra map corresponding to $f$ 
with $b_{\Cb} \circ F = F \circ b_{\Hb}$. 
We write $F_r \coloneqq \pr_1F|_{(s\Hb_+)^{\otimes r}}$. 
For $1 \le r \le n$, 
we define $\F$-linear maps $f^r_r \colon K^r_r(\Hb) \to \Ch^1$ 
by 
\begin{align}\label{eq:higher-a-definition}
s(f^r_r(u)) = (-1)^{r-1}F_r(\iota_r(u)) ~ \text{for} ~ u \in K^r_r(\Hb).
\end{align}
By definition of $K^r_r(\Hb)$ for $r \ge 2$, 
we have $(\One^{\ot j} \ot m_2 \ot \One^{\ot r-j-2})(u) = 0$ 
for every $u\in K^r_r(\Hb)$. 
Using \eqref{eq:higher-bar-signs_H_An-formal} and these relations,  
we obtain 
$b_{\Hb}(\iota_r(u)) = 0$ for all $u\in K^r_r(\Hb)$ and $1 \le r \le n$.  
Since $b_{\Cb} \circ F = F \circ b_{\Hb}$, 
this implies $b_{\Cb} ( F(\iota_r(u))) = 0$ for all $u\in K^r_r(\Hb)$ and $1 \le r \le n$. 
%
%
Since the comultiplication on $\oT$ on length two vectors is given 
by cutting a vector into two strings of vectors, 
we have the formula 
$\pr_2 F(\iota_r(u)) = \sum_{i=1}^{r-1} (F_i \ot F_{r-i})(\iota_i \ot \iota_{r-i}) \Delta_{i,r-i}(u)$, 
where the sum is empty for $r=1$, 
and tensor products $\iota_i \ot \iota_{r-i}$ are tensor products of linear maps 
without an additional Koszul sign. 
By definition of $b_{\Cb}$ in \eqref{eq:higher-bar-signs}, 
after projection to tensor length one, 
only $b_{\Cb,1}$ acting on the length-one component and $b_{\Cb,2}$ 
acting on the length-two component of $F(\iota_r(u))$ contribute to $b_{\Cb} \circ F$.  
Thus, $b_{\Cb} (F(\iota_r(u))) = 0$ implies 
\begin{align*}
(-1)^{r-1} s\left(\delta f^r_r + \sum_{i=1}^{r-1} \mc_2 \circ (f^i_i \otimes f^{r-i}_{r-i}) \circ \Delta_{i,r-i} \right) = 0.
\end{align*}
Applying $s^{-1}$  implies \eqref{eq:higher-twisting}. 
%
%
%
\end{proof}


\begin{notn}
We write $\tK_j = \iota_j(K_j^j(\Hb)) \subseteq (s\Hb_+)^{\otimes j}$. 
\end{notn}

\begin{notn}
Let $\gamma \colon (s\Hb_+)^{\otimes j} \to s\Hb_+$ be a homogeneous linear map. 
We let $\ogamma \colon B(\Hb) \to B(\Hb)$ denote the corresponding coderivation 
defined by, using graded tensor products,  
$\ogamma |_{(s\Hb_+)^{\otimes m}} = \sum_{i=0}^{m-j} \One^{\ot i} \ot \gamma \ot \One^{\ot (m-j-i)}$ 
for $m \ge j$ and zero for $m<j$. 
Let $m'_2$ be the map determined by $m'_2 \circ (s \ot s) = s \circ m_2$. 
We let $\om_2$ denote the corresponding coderivation. 
Then we write 
\begin{align*}
\opartial \gamma = \pr_1(\om_2 \circ \ogamma - (-1)^{|\gamma|} \ogamma \circ \om_2)|_{(s\Hb_+)^{\otimes (j+1)}} 
\colon (s\Hb_+)^{\otimes (j+1)} \to s\Hb_+ 
\end{align*} 
for the suspended Hochschild differential on $\gamma$. 
\end{notn}
%

%
\begin{lemma}\label{lemma:relative-primitives}
Assume that $\Hb$ is a Koszul algebra. 
Let $r \ge 3$, and let $\gamma \colon (s\Hb_+)^{\otimes r} \to s\Hb_+$ be an $\F$-linear map of degree one  
such that $\opartial \gamma = 0$ and $\gamma|_{\tK_r} = 0$.    
Then there is an $\F$-linear map $\sigma \colon (s\Hb_+)^{\otimes r-1} \to s\Hb_+$  
of degree zero such that $\opartial \sigma = -\gamma$ and $\sigma|_{\tK_{r-1}} = 0$.    
\end{lemma} 
\begin{proof}
Let $C^{\bullet, 2-r}(\Hb,\Hb)$ be the normalised Hochschild complex, 
and we write $\Kh^{\bullet, 2-r}(\Hb,\Hb)$ for the cochain complex induced by the 
Koszul complex $K(\Hb)$. 
Restriction along the inclusion $K^j_j(\Hb) \into (\Hb_+)^{\ot j}$ induces a map of cochain complexes  
$\res \colon C^{\bullet, 2-r}(\Hb,\Hb) \to \Kh^{\bullet, 2-r}(\Hb,\Hb)$. 
The map $\res$ is degreewise surjective 
since homogeneous linear maps on $K_j^j(\Hb)$ extend to $(\Hb_+)^{\otimes j}$.  
Moreover, since $\Hb$ is Koszul, 
$\res$ is a quasi-isomorphism by \cite[Proposition 4.6]{PQodd} (see also \cite[Proposition 2.6]{BLS}). 
Hence the kernel $J^{\bullet, 2-r}$ of $\res$ is acyclic. 
We write $S_j \coloneqq s ^{\ot j}$ using graded tensors, 
i.e., $S_j(x_1 \ot \cdots \ot x_j) = (-1)^{\sum_{i=1}^j (j-i)|x_i|} sx_1 \ot \cdots \ot sx_j$. 
Now let $\gamma' = s^{-1}\gamma \circ S_r$ be the unsuspended cocycle in $J^{r,2-r}$ corresponding to $\gamma$. 
Then there is a cochain $\sigma' \in J^{r-1,2-r}$ with $\partial \sigma' = -\gamma'$. 
Let $\sigma = s \circ \sigma' \circ S_{r-1}^{-1}$. 
Then $\opartial \sigma = -\gamma$ and $\sigma|_{\tK_{r-1}} = 0$ 
since $\sigma'$ lies in the kernel of the map $\res$. 
\end{proof}


\begin{lemma}\label{lemma:coordinate-change} 
Let $(b, F)$ be a minimal $A_{\infty}$-structure on $\Hb$. 
For $r \ge 3$, let $\gamma \colon (s\Hb_+)^{\otimes r-1} \to s\Hb_+$ be an $\F$-linear map of degree zero. 
Then there is a coalgebra automorphism $\varphi \colon B(\Hb) \to B(\Hb)$ 
with length one components  
$\varphi_{j} = (\pr_1 \circ \varphi)|_{(s\Hb_+)^{\otimes j}}$ given by 
$\varphi_1 = \id_{s\Hb_+}$, 
$\varphi_{r-1} = \gamma$, 
and $\varphi_j = 0$ for $ j \ne 1,r-1$. 
We set $b' \coloneqq \varphi^{-1} \circ b \circ \varphi$ and $F' \coloneqq F \circ \varphi$. 
Then $b'_j = b_j$ for $1 \le j \le r-1$ and $b'_{r} = b_r + \opartial \gamma$.    
Moreover, we have $b_{\Cb} \circ F' = F' \circ b'$ 
and $F'_j = F_j$  for $1 \le j < r-1$ and $F'_{r-1} = F_{r-1} + F_1 \circ \gamma$. 
\end{lemma}
\begin{proof}
This follows from \cite[Lemma 2.2 (ii)]{PolishHHA}, \cite[Lemma 3.1.5]{PolishDuke}. 
See also a more detailed proof in \cite[Lemma 3.6(A)]{RW} for characteristic $\ne 2$. 
\end{proof}


Now we are ready to prove an important technical result 
which we will use in the proof of Theorem \ref{thm:A_n-formal_graded_Koszul_general}. 

\begin{proposition}\label{prop:cochain-lifting}
Let $n \ge 3$, 
and let $(\Cb, \delta)$ be a connected differential graded algebra 
such that its cohomology $\Hb$ is a Koszul algebra 
and such that $\Imm(\delta \colon \Ch^0 \to \Ch^1) = \{0\} \subset \Zh^1$. 
Let $f_1^1$ be the canonical identification $H^1 \xto{=} \Zh^1$. 
Assume that, for $2 \le r \le n$, 
there are $\F$-linear maps $f^r_r \colon K^r_r(\Hb) \to \Ch^1$ 
satisfying  \eqref{eq:higher-twisting}. 
%
Then $\Cb$ is $A_n$-formal. 
\end{proposition}
\begin{proof}
The proof is similar to the method used in \cite[Proof of Lemma 4.9]{ST}.   
We define $\tf_r^r \colon \tK_r \to s\Ch^1$ as $\tf^r_r \coloneqq (-1)^{r-1}s \circ f_r^r \circ \iota_r^{-1}$. 
Let $(b_{\Hb}, F)$ be a minimal $A_{\infty}$-structure on $\Hb$ as in Remark \ref{rem:coderivations_and_A_infty-structures} 
inducing the identity on cohomology.   
Since $B^1(\Cb) = \delta(\Ch^0) = 0$, $F_1 \colon sH^1 \to s\Zh^1$ is the canonical identification, 
and hence $F_1|_{\tK_1} = \tf_1^1$. 
Since $b_{\Hb,2}|_{\tK_2} = 0$, 
$\tf_2^2 - F_2|_{\tK_2}$ takes values in $s\Zh^1$. 
Since $F_1|_{\tK_1} = \tf_1^1$ is the canonical identification, 
we can consider the map 
$F_1^{-1}(\tf_2^2 - F_2|_{\tK_2})$ and extend it to a linear map 
$\mu \colon (s\Hb_+)^{\otimes 2} \to s\Hb_+$ of degree zero. 
Let $\varphi \colon B(\Hb) \to B(\Hb)$ be the 
coalgebra automorphism of Lemma \ref{lemma:coordinate-change} 
corresponding to $\mu$. 
We then have $(F \circ \varphi)_2 = F_2 + F_1 \circ \mu$. 
%
Thus, we have  
$(F \circ \varphi)_2|_{\tK_2} = \tf_2^2$. 
Moreover, the change does not affect $b_{\Hb, 2}$ and $F_1$. 
Thus, after replacing $(b_{\Hb}, F)$ with $(\varphi^{-1} \circ b_{\Hb} \circ \varphi, F \circ \varphi)$, 
we can assume $F_2|_{\tK_2} = \tf_2^2$. 
For $r = 3, \ldots, n$, we assume inductively that 
\begin{align}\label{eq:induction-invariant}
b_{\Hb,j} = 0 ~ \text{for} ~ 3 \le j < r ~ \text{and} ~ F_i|_{\tK_i} = \tf_i^i ~\text{for} ~ 1 \le i < r.
\end{align} 
Let $b_{\Cb}$ be the coalgebra differential satisfying \eqref{eq:higher-bar-signs}. 
We then have $b_{\Cb} \circ F = F \circ b_{\Hb}$, and \eqref{eq:higher-twisting} implies 
\begin{align}\label{eq:obstruction-restriction}
F_1 \circ b_{\Hb,r}|_{\tK_r} = b_{\Cb,1}(F_r|_{\tK_r} - \tf_r^r). 
\end{align}
Moreover, since $F_1$ is injective on cohomology and the $A_{\infty}$-structure on $\Hb$ is minimal, 
we have $b_{\Hb,r}|_{\tK_r} = 0$. 
For $b_{\Hb,r} \colon (s\Hb_+)^{\otimes r} \to s\Hb_+[1]$, 
we have  $\opartial b_{\Hb,r} = 0$ since $b^2_{\Hb} = 0$. 
By Lemma \ref{lemma:relative-primitives}, 
there is a linear map $\sigma \colon (s\Hb_+)^{\otimes r-1} \to s\Hb_+$ of degree zero 
such that $\opartial \sigma = - b_{\Hb,r}$ and $\sigma|_{\tK_{r-1}} = 0$. 
Let $\phi \colon B(\Hb) \to B(\Hb)$ be the 
coalgebra automorphism of Lemma \ref{lemma:coordinate-change}  
corresponding to $\sigma$. 
The change 
$(b_{\Hb}, F) \mapsto (\phi^{-1} \circ b_{\Hb} \circ \phi, F \circ \phi)$ 
leaves operations and $F_i$ for $i < r-1$ unchanged, 
while $F_{r-1}$ changes by $F_1 \circ \sigma$ whose restriction to $\tK_{r-1}$ is zero. 
Thus, \eqref{eq:obstruction-restriction} still holds for $(\phi^{-1} \circ b_{\Hb} \circ \phi, F \circ \phi)$. 
The map $(\phi^{-1} \circ b_{\Hb} \circ \phi)_r$, however, becomes trivial. 
Hence we now replace $(b_{\Hb}, F)$ with $(\phi^{-1} \circ b_{\Hb} \circ \phi, F \circ \phi)$. 
It remains to achieve $F_i|_{\tK_i} = \tf_i^i$ for $1 \le i \le r$. 
%
%
By \eqref{eq:obstruction-restriction}, 
$\tf_r^r - F_r|_{\tK_r}$ takes values in $s\Zh^1$. 
Since $F_1|_{\tK_1} = \tf_1^1$ is the canonical identification, 
we can consider the map 
$F_1^{-1}(\tf_r^r - F_r|_{\tK_r})$ and extend it to a linear map 
$\tau \colon (s\Hb_+)^{\otimes r} \to s\Hb_+$ of degree zero. 
Let $\psi \colon B(\Hb) \to B(\Hb)$ be the 
coalgebra automorphism of Lemma \ref{lemma:coordinate-change} 
corresponding to $\tau$. 
We then have $(F \circ \psi)_r = F_r + F_1 \circ \tau$, 
and the restriction of $(F \circ \psi)_r$ to $\tK_r$ is $\tf_r^r$, 
i.e., we have  
$(F \circ \psi)_r|_{\tK_r} = \tf_r^r$. 
Moreover,  the change does not affect $b_{\Hb, j}$ for $j \le r$ and $F_i$ for $i < r$. 
Thus, after replacing $(b_{\Hb}, F)$ with the resulting minimal structure, 
we get the identities in  \eqref{eq:higher-bar-signs_H_An-formal}.  
\end{proof}

%

\section{The completed group algebra and $A_n$-formality}\label{sec:group_algebra}

We now specialise to differential graded algebras which arise from continuous group cohomology of profinite groups. 
%


\subsection{Continuous group cohomology}

%
Let $p$ be a prime number. 
Let $G$ be a pro-$p$ group, and let $G^n$ denote the $n$-fold direct product of $G$ with itself. 
Let $\Ch^n(G,\F_p)$ denote the $\F_p$-vector space of continuous functions $G^n \to \F_p$ 
with respect to the discrete topology on $\F_p$ and the profinite topology on $G$. 
Following \cite[\S 2.2]{Se} the differential $\delta \colon \Ch^n(G,\F_p) \to \Ch^{n+1}(G,\F_p)$, which is defined by 
\begin{align*}
(\delta \varphi)(g_1, \ldots, g_{n+1}) = & ~  \varphi(g_2, \ldots,g_{n+1})  + (-1)^{n+1} \varphi(g_1,\ldots,g_n) \\
& ~~~ + \sum_{i=1}^n (-1)^i \varphi(g_1, \ldots, g_ig_{i+1}, \ldots, g_{n+1}), 
\end{align*}
turns $\Cb(G,\F_p)$ into a cochain complex whose cohomology $\Hb(G,\F_p)$ is the continuous cohomology of $G$ with coefficients in the trivial $G$-module $\F_p$.  
In particular, $H^1(G,\F_p)$ is the group of continuous group homomorphisms $G \to \F_p$. 
The cohomology $\Hb(G,\F_p)$ is equipped with a cup-product defined as follows. 
For every $\varphi \in \Ch^i(G,\F_p)$ and $\psi \in \Ch^j(G,\F_p)$, 
we define their product $\varphi \cdot \psi \in \Ch^{i+j}(G,\F_p)$ by the formula 
$(\varphi \cdot \psi)(g_1,\ldots,g_{i+j}) = 
\varphi(g_1,\ldots,g_i) \psi(g_{i+1},\ldots,g_{i+j})$ in $\F_p$.   
This induces the cup-product $\cup$ on cohomology which turns $\Hb(G,\F_p)$ into a graded 
$\F_p$-algebra. 

\begin{defn}
%
We say that $G$ is \emph{$A_n$-formal} 
if the differential graded $\F_p$-algebra $\Cb(G,\F_p)$  
is $A_n$-formal with respect to $p$.  
%
%
\end{defn}


\begin{example}
Let $G$ be a profinite group such that $\Hb(G,\F_p)$ is Koszul,  
and assume $H^2(G,\F_p)=0$. 
Then $\Cb(G,\F_p)$ is $A_{\infty}$-formal.   
\end{example}


The cohomology algebra of a free pro-$p$ group satisfies the following stronger property:   
A graded $\F_p$-algebra $A$ is called {\em intrinsically} $A_{\infty}$-formal 
if every differential graded algebra $\Cb$ with $\Hb(\Cb)\cong A$ is $A_{\infty}$-formal. 

\begin{proposition}\label{prop:free_is_formal}
Let $G$ be a free pro-$p$ group. 
Then $\Hb(G,\F_p)$ is intrinsically $A_{\infty}$-formal. 
In particular, $G$ is $A_n$-formal. 
\end{proposition}
\begin{proof}
This result is proven in \cite[Proposition 5.3]{PQodd}. 
\end{proof}


For an example of a finite group we note the following: 

\begin{example}\label{example:finite_Demushkin_is_A3_formal}
Let $C_2 = \Z/2\Z$. 
Then $\Hb(C_2,\F_2)$ is isomorphic to the polynomial algebra $\F_2[x]$ in one generator. 
The latter is a Koszul algebra with no relations and hence $K_n^n(\Hb(C_2,\F_2))$ is trivial for all $n\ge 2$. 
This implies that $\Hb(C_2,\F_2)$ is intrinsically $A_{\infty}$-formal.  
\end{example}


\subsection{The completed group algebra and $A_n$-formality}\label{subsec:consequences}

We now prove a characterisation of $A_n$-formality using the completed group algebra. 
Throughout this section, $p$ denotes an arbitrary prime number. 
We use the following notation. 

\begin{notn}\label{notn:dual}
Let $V$ be an $\F_p$-vector space. 
We equip $V$ with the discrete topology. 
The algebraic dual  $V^\vee = \Hom_{\F_p}(V,\F_p)$ 
has the topology of pointwise convergence on finite subsets of $V$.
In particular, $V^\vee$ is a compact Hausdorff totally-disconnected topological $\F_p$-vector space. 
If $V$ is finite-dimensional, then $V^\vee$ is finite and its topology is discrete. 
\end{notn}


\begin{notn}
Let $G$ be a pro-$p$ group. 
Let $A_G \coloneqq \FpG = \varprojlim_U \F_p [G/U]$ denote the completed group algebra 
where $U$ runs through all open normal subgroups of $G$. 
We equip each $\F_p [G/U]$ with the discrete topology and $\FpG$ 
with the induced inverse limit topology. 
Let $I_G \coloneqq \ker(\FpG \to \F_p)$ be the kernel of the canonical augmentation.  
We write $I^r_G$ for the $r$-th power of the ideal, 
and we let $I_G^{[r]} = \overline{I^r_G}$ denote the closure in $A_G$. 
\end{notn}


\begin{lemma}\label{lemma:canonical_identification}
Let $G$ be a pro-$p$ group. 
Then there is a topological isomorphism
$c_G \colon I_G/I_G^{[2]}\xrightarrow{\;\cong\;}H^1(G,\F_p)^\vee$ 
defined by 
$[(g-1)+I_G^{[2]}] \mapsto \bigl(\chi \mapsto \chi(g)\bigr)$.  
\end{lemma}
\begin{proof}
Let $\chi \colon G \to \F_p$ be a continuous homomorphism to the additive group. 
Then $\chi$ factors through a finite quotient of $G$, 
and evaluating $\chi$ defines a continuous linear map 
$\lambda_\chi \colon A_G\to \F_p$ with 
$\lambda_\chi(g)=\chi(g)$ and $\lambda_\chi(1)=0$. 
The character identity gives
$\lambda_\chi((g-1)(h-1))   =\chi(gh)-\chi(g)-\chi(h)=0$. 
The linear span of the elements $g-1$ is dense in $I_G$. 
By continuity, $\lambda_\chi$ annihilates $I_G^{[2]}$.
Conversely, a continuous linear functional on $I_G/I_G^{[2]}$
defines a continuous character by evaluation on $g-1$ 
since 
$gh-1=(g-1)+(h-1)+(g-1)(h-1)$. 
The two constructions are inverse. 
Duality between discrete and profinite $\F_p$-vector spaces 
therefore gives the asserted topological isomorphism. 
%
%
\end{proof}


\begin{definition}\label{def:canonical_identification}
Let $G$ be a pro-$p$ group. 
We call the isomorphism $c_G$ 
of Lemma \ref{lemma:canonical_identification}  
the {\em canonical identification}.  
\end{definition}
%

\begin{notn}
%
Let $G$ be a  pro-$p$ group. 
We now assume that $\Hb(G, \F_p) = T(V)/(R)$ is a quadratic algebra with $V \coloneqq H^1(G,\F_p)$. 
As in Definition \ref{def:Koszulcomplex}, 
we write $K_0^0(\Hb) \coloneqq \F_p$, 
$K_1^1(\Hb) \coloneqq H^1$, 
and, for $r \ge 2$, 
$K^r_r(\Hb) \coloneqq \bigcap_{i=0}^{r-2} (H^1)^{\otimes i} \otimes R \otimes (H^1)^{\otimes r-i-2} \subseteq (H^1)^{\otimes r}$. 
We write $\Bh_G \coloneqq \prod_{r \ge 0}K^r_r(\Hb)^\vee$, 
where each linear dual is equipped with the profinite topology. 
We consider $\Bh_G$ as an algebra with multiplication 
dual to the natural inclusion $\Delta_{i,j} \colon K_{i+j}^{i+j}(\Hb) \into K_i^i(\Hb) \otimes K_j^j(\Hb)$. 
Then $\Bh_G$ has a natural continuous augmentation $\Bh_G \to \F_p$, 
and we let $J_G$ denote the augmentation ideal. 
We write 
$J_G^{[m]} \coloneqq \overline{J_G^m} \cong \prod_{r\ge m}K_r^r(\Hb)^\vee$. 
See also Lemma \ref{arb-coprod:lemma-dual-bar} below. 
Then 
$\Bh_G/J_G^{[n+1]} \cong \prod_{r=0}^nK_r^r(\Hb)^\vee$. 
Moreover, we have $J_G/J_G^{[2]} = H^1(G,\F_p)^\vee$. 
We write $\mf_n \coloneqq J_G/J_G^{[n+1]} = \prod_{r=1}^{n}K_r^r(\Hb)^\vee$ 
for the augmentation ideal of $\Bh_G/J_G^{[n+1]}$.   
%
%
\end{notn}


\begin{remark}\label{rem:BG_is_QG_when_finite}
Let $G$ be a finitely generated pro-$p$ group such that $\Hb(G,\F_p)$ is quadratic. 
Let $Q_G \coloneqq \Hb(G, \F_p)^! = T(V^\vee)/(R^{\perp})$ denote the quadratic dual of $\Hb(G, \F_p)$ 
where $R^{\perp}$ denotes the annihilator of $R$ under evaluating tensors, see \cite[Chapter 1, \S 2]{ppqa}. 
In this case, we have a natural isomorphism $\Bh_G \cong \widehat Q_G \coloneqq \prod_{r\ge0}(Q_G)_r$   
of profinite filtered algebras.  
\end{remark}


\begin{definition}\label{def:cup-comparison}
%
Let $n \ge 1$ be an integer, and let $G$ be a pro-$p$ group 
such that $\Hb(G, \F_p) = T(V)/(R)$ is a quadratic algebra. 
We say that $G$ {\em has a cup-comparison through degree $n$} 
if there is a continuous isomorphism of augmented filtered $\F_p$-algebras    
\begin{align*}
\FpG / I_G^{[n+1]} \xto{\cong} \Bh_G/J_G^{[n+1]}
\end{align*}
which induces the canonical identification $c_G \colon I_G/I_G^{[2]} \cong (H^1(G,\F_p))^\vee$ in degree one. 
We call such an isomorphism a {\em cup-comparison through degree $n$}. 
\end{definition}


\begin{lemma}\label{lemma:quadratic_comparison}  
Let $n\ge 1$. 
Assume that $\overline{\Phi}_n \colon \FpG / I_G^{[n+1]} \to \Bh_G/J_G^{[n+1]} $ 
is a continuous homomorphism of augmented filtered algebras  
which induces the canonical identification $c_G$ in degree one. 
Then $\overline{\Phi}_n$ is an isomorphism. 
\end{lemma}
\begin{proof} 
Let $E = \Hom_{\F_p,\cont}(A_G,\F_p)$ be the coalgebra of locally constant functions on $G$. 
We write $E_{\le r} \coloneqq (I_G^{[r+1]})^\perp$ 
for the conilpotent filtration.  
We write $V = H^1(G,\F_p)$. 
Iterated reduced coproducts detect the associated graded pieces, 
while their degree-two image is $\ker(\cup)$. 
Hence we get injections 
$E_{\le r}/E_{\le r-1} \into V^{\ot r}$. 
In degree two, the image is precisely $R =\ker \cup$ 
since a tensor of characters represents zero in $H^2$ exactly 
when its corresponding two-cochain is the coboundary of a continuous one-cochain.
Coassociativity then forces the degree-$r$ image to lie in every subspace
$V^{\otimes i}\otimes R\otimes V^{\otimes(r-i-2)}$, 
and hence in $K_r^r(\Hb)$. 
Dualising gives a graded epimorphism
$q^{(n)} \colon \Bh_G/J_G^{[n+1]} \twoheadrightarrow \bigoplus_{r=0}^{n}I_G^{[r]}/I_G^{[r+1]}$, 
where the right-hand side has the natural quotient topology. 
%
The composite $\Bh_G/J_G^{[n+1]} \xto{q^{(n)}} \bigoplus_{r=0}^{n}I_G^{[r]}/I_G^{[r+1]} \xto{\gr (\overline{\Phi}_n)} \Bh_G/J_G^{[n+1]}$ 
is the identity in degree one by assumption. 
Hence it is the identity everywhere by continuity 
and since $\Bh_G/J_G^{[n+1]}$ is topologically generated in degree one. 
This implies that $q^{(n)}$ is injective, 
and hence $q^{(n)}$ is an isomorphism with inverse $\gr (\overline{\Phi}_n)$. 
Since the filtrations have finite length, 
$\overline{\Phi}_n$ is an isomorphism, too. 
\end{proof}


Then $A_n$-formality allows the following result for the group algebra. 


\begin{theorem}\label{thm:A_n-formal_graded_general}
Let $G$ be a pro-$p$ group. 
We assume that $\Hb(G, \F_p)$ is a quadratic algebra.  
%
Let $n\ge 3$. 
If $\Cb(G,\F_p)$ is $A_n$-formal, 
then $G$ has a cup-comparison through degree $n$. 
\end{theorem}
\begin{proof}
For $1 \le r \le n$, we let $f_r \colon K^r_r(\Hb(G,\F_p)) \to \Ch^1(G,\F_p)$ 
be the maps of Lemma \ref{lemma:A_n_cochain_identities} 
satisfying \eqref{eq:higher-twisting}, 
where we can assume that 
$f_1 \colon H^1(G,\F_p) \xto{=} \Zh^1(G,\F_p) = \Hom_{\cont}(G,\F_p)$ 
is the canonical identification 
since coboundaries in $\Ch^1(G,\F_p)$ are trivial. 
For every $1 \le r \le n$, 
we define a map $b_r \colon G \to K^r_r(\Hb(G,\F_p))^\vee$ by setting 
$(b_r(g))(u) \coloneqq (f_r(u))(g)$ for all $u \in K^r_r(\Hb(G,\F_p))$. 
For every fixed $u$, the function $g \mapsto f_r(u)(g)$ is continuous. 
Since the duals are equipped with the topology of pointwise convergence, 
this implies that $b_r$ is continuous. 
Using the definition of $\delta$ and $\cdot$ on $\Cb$, 
evaluating  \eqref{eq:higher-twisting} on $g,h \in G$ 
with $\Delta_{i, r-i}(u) = \sum_{\nu} v_{i,\nu} \otimes w_{i, \nu}$
gives 
\begin{align*}
f_r(u)(gh) = f_r(u)(g) + f_r(u)(h) 
 + \sum_{i=1}^{r-1}\sum_{\nu} f_i(v_{i,\nu})(g) \cdot f_{r-i}(w_{i,\nu})(h). 
\end{align*}
By definition of the $b_r$, this gives 
\begin{align}\label{eq:higher-twisting_evaluated_on_gh}
b_r(gh) = b_r(g) + b_r(h) 
 + \sum_{i=1}^{r-1} b_i(g) b_{r-i}(h) 
\end{align}
where the sum is empty for $r=1$. 
To simplify the notation, we write $B_n \coloneqq \Bh_G/J_G^{[n+1]}$. 
Recall that we write $\mf_n = J_G/J_G^{[n+1]}$. 
Then $\mathfrak m_n^{n+1}=0$. 
We define
$\rho_n\colon G \to 1+\mathfrak m_n$ 
by 
$\rho_n(g) \coloneqq 1+\sum_{r=1}^n b_r(g)$.  
The identities \eqref{eq:higher-twisting_evaluated_on_gh}
show that $\rho_n$ is multiplicative, and continuity follows
from that of the maps $b_r$.  
Every element $1+z$, with $z\in\mathfrak m_n$, is invertible,
with inverse $\sum_{j=0}^n(-z)^j$.  
Thus, $\rho_n(1)^2=\rho_n(1)$ implies $\rho_n(1)=1$,
so $\rho_n$ is a continuous group homomorphism.
For each open two-sided ideal $L$ of $B_n = \Bh_G/J_G^{[n+1]}$ contained in
$\mf_n$, the composite
$G \to 1 + \mf_n  \to 1+(\mf_n/L)$ 
has finite image and therefore factors through a finite quotient of $G$. 
Extending linearly gives compatible continuous augmented algebra maps $A_G\to B_n/L$. 
Taking their inverse limit yields a continuous augmented
algebra homomorphism
$\Phi_n\colon A_G\to B_n$.  
Since $\Phi_n(I_G)\subseteq \mf_n$ and  
$\mf_n^{n+1}=0$, continuity implies 
$\Phi_n(I_G^{[n+1]})=0$. 
Hence $\Phi_n$ induces a continuous augmented filtered homomorphism
\[
\overline{\Phi}_n\colon  A_G/I_G^{[n+1]} \to \Bh_G/J_G^{[n+1]}. 
\]
%
%
For $x \in H^1(G,\F_p)$, since $f_1$ is the canonical identification, 
we get 
\begin{align*}
\gr_1(\overline{\Phi}_n)((g-1)+I_G^{[2]})(x) = (b_1(g))(x) = f_1(x)(g) = x(g).       
\end{align*} 
This shows that 
the map $\gr_1(\overline{\Phi}_n) \colon I_G/I_G^{[2]} \to (H^1(G,\F_p))^\vee$ 
is the canonical isomorphism. 
By Lemma \ref{lemma:quadratic_comparison}, 
this implies that $\overline{\Phi}_n$ is an isomorphism. 
\end{proof}


\begin{theorem}\label{thm:A_n-formal_graded_Koszul_general}
Let $G$ be a pro-$p$ group, and let $n \ge 3$. 
We assume that $\Hb(G, \F_p)$ is Koszul. 
Then $\Cb(G,\F_p)$ is $A_n$-formal 
if and only if 
$G$ has a cup-comparison through degree $n$. 
%
%
\end{theorem}
\begin{proof}
We write $\Hb = \Hb(G, \F_p)$. 
One direction is proven in Theorem \ref{thm:A_n-formal_graded_general}. 
Now we assume that there is  such an isomorphism of augmented filtered $\F_p$-algebras    
$\oPhi_n \colon \FpG / I_G^{[n+1]} \xto{\cong}  \Bh_G/J_G^{[n+1]} $.   
Let $\iota \colon G \to (\FpG / I_G^{[n+1]})^{\times}$ denote the canonical map. 
For $1 \le r \le n$, we let $b_r \colon G \to  (\Bh_G)_r$ denote the unique maps such that 
$\oPhi_n(\iota(g)) = 1 + \sum_{r=1}^n b_r(g)$  for all $g \in G$. 
The maps $b_r$ are continuous since they are the composites of the canonical map from $G$, 
the continuous comparison isomorphism, and the continuous projections onto $K_r^r(\Hb)^\vee$.   
%
%
For $1 \le r \le n$,
we now define a map $f_r \colon K^r_r(\Hb) \to \Ch^1(G,\F_p)$ by setting 
$(f_r(u))(g) \coloneqq (b_r(g))(u)$ for all $u \in K^r_r(\Hb)$ and $g\in G$.  
Since $\oPhi_n$ induces the canonical identification in degree one, 
$f_1$ is the canonical identification $H^1(G,\F_p) \xto{=} \Zh^1(G,\F_p)$. 
Since $\oPhi_n$ is multiplicative, the maps $b_r$ satisfy 
\eqref{eq:higher-twisting_evaluated_on_gh}. 
This implies that the maps $f_r$ satisfy 
\eqref{eq:higher-twisting} for every $2 \le r \le n$, 
and we have $\delta f_1 = 0$. 
Proposition \ref{prop:cochain-lifting} 
then implies that $\Cb(G,\F_p)$ is $A_n$-formal. 
\end{proof}


Our next goal is to study the following threshold for an important class of finitely generated pro-$p$ groups. 

\begin{notn}\label{notn:bound_An-formality}
Let $G$ be a pro-$p$ group. 
We write 
\begin{equation*} 
\Threshold(G) \coloneqq \min\{ n \ge 3 : \Cb(G,\F_p) \text{ is not }A_n\text{-formal}\},  
\end{equation*}
with value $\infty$ if the set is empty. 
Thus, $G$ is $A_n$-formal exactly when $n < \Threshold(G)$. 
We note that the value $\infty$ asserts formality at every finite order. 
It does not assert that we can make compatible choices at all orders.  
\end{notn}


%

%

\section{Pro-$p$ groups of elementary type}\label{sec:ET_p}

Let $p$ be a fixed prime number. 
We now recall the definition of pro-$p$ groups of elementary type 
which are the main examples of pro-$p$ groups we consider. 
Then we will recall Efrat's Elementary Type Conjecture. 
%


\subsection{The class of elementary type groups}\label{subsec:ET_p}

\begin{defn}\label{def:cyclotomic_pair}
We denote the multiplicative group of units of $\Z_p$ by $U_p$. 
A \emph{cyclotomic pair} is a pair $(G,\car)$ consisting of a pro-$p$-group $G$ and a continuous homomorphism
$\car \colon G \to U_p$. 
We also call $(G,\car)$ an \emph{orientated pro-$p$ group} and call $\car$ the {\em orientation}. 
An isomorphism $(G,\car) \to (G',\car')$ is a topological group isomorphism $\alpha \colon G \to G'$ such that $\car'  \circ \alpha = \car$. 
\end{defn}


\begin{remark}
We recall that $U_p$ decomposes as the direct product of a pro-$p$ part $U_p^{(1)}$  and a cyclic group of order $p-1$. 
Hence the image of a continuous homomorphism from a pro-$p$ group to $U_p$ is included in $U_p^{(1)}$; see also \cite[Chapter I, \S 4.5]{Se}. 
Moreover, if $p = 2$, then $U_2 = U_2^{(1)} = 1 + 2\Z_2 = \{1,-1\} \times (1+4 \Z_2)$. 
Thus, every orientation is trivial modulo $2$, but it need not be trivial modulo $4$. 
\end{remark}


\begin{defn}\label{def:Demushkin}
Let $p$ be a prime number and let $G$ be a pro-$p$-group. 
Then $G$ is called a \emph{Demushkin group} if 
$\dim_{\F_p}H^1(G,\F_p) < \infty$, 
$\dim_{\F_p}H^2(G,\F_p) = 1$, and 
the cup-product $H^1(G,\F_p) \times H^1(G,\F_p) \to H^2(G,\F_p)$ is a non-degenerate bilinear form. 
\end{defn}

\begin{remark}\label{rem:canonical_orientation_Demushkin}
The only finite Demushkin group is $\Z/2\Z$. 
It is equipped with the canonical orientation $\Z/2\Z \to \Z_2^{\times}$ which sends the nontrivial element to $-1$. 
Every infinite Demushkin group $G$ is equipped with a canonical orientation as well 
which arises as follows, 
see \cite[\S 3]{Labute}, \cite[III, 9.3]{SerreDem} and \cite[Chapitre I, \S 4.5]{Se}. 
Since $G$ is a Poincar\'e group of dimension two, it has a dualising module $\mathcal{I}_G$. 
In this case, we have $\mathcal{I}_G \cong \Q_p/\Z_p$. 
Since $\Aut(\Q_p/\Z_p) \cong \Z_p^{\times}$, 
the action of $G$ on $\mathcal{I}_G$ defines a character $\theta \colon G \to \Z_p^{\times}$, 
which is called the {\em canonical orientation} of $G$.   
\end{remark}


\begin{defn}\label{def:Demushkin_pair}
We call a pair $(G, \theta)$ consisting of a pro-$p$ Demushkin group with its canonical orientation $\theta$ 
a {\em Demushkin pair}. 
\end{defn}


Recall that a finitely generated pro-$p$ group is \emph{free} on a set $I = \{ x_1,\ldots,x_d\}$ 
if it is the inverse limit of the groups $L(I)/M$, where $L(I)$ is the discrete free group on $I$ 
and $M$ is a normal subgroup of $L(I)$ with index a (finite) power of $p$ (see e.g.\,\cite[\S 3.3]{RZ}). 

\begin{defn}
Let $p$ be a prime number and $G_1$ and $G_2$ be two pro-$p$ groups. 
The \emph{free product} $G_1 *_p G_2$ is the coproduct of $G_1$ and $G_2$ in the category of pro-$p$ groups. 
Explicitly, let $G$ be the discrete free product of $G_1$ and $G_2$ and 
let $\mathcal{N}$ be the family of normal subgroups $N$ of $G$ such that $G/N$ is a finite $p$-group and 
$N \cap G_1$ and $N \cap G_2$ are open subgroups of $G_1$ and $G_2$, respectively. 
Then $G_1 *_p G_2 = \varprojlim_{N \in \mathcal{N}} G/N$. 
The free product of two cyclotomic pairs $(G_1,\car_1)$ and $(G_2,\car_2)$ is the cyclotomic pair $(G_1 *_p G_2, \car_1 *_p \car_2)$ 
where $(\car_1 *_p \car_2)$ is the orientation induced by $\car_1$ and $\car_2$ via the universal property of the coproduct.
\end{defn}


\begin{defn}\label{def:cyclotomic_extension}
Let $(G_0,\car_0)$ be a cyclotomic pair and let $m\ge 1$ be an integer. 
The associated {\em cyclotomic extension} by $\Z_p^m$ is the pair 
$(\Z_p^m \rtimes_{\car_0} G_0, \car_0 \circ \pi)$ 
where $\pi$ is the projection onto $G_0$, 
$\Z_p^m$ is considered as an additive group, 
and the multiplication is given by 
$(z,g_0)(w,h_0) = (z + \car_0(g_0)w, g_0h_0)$. 
Thus, $g_0$ acts on each coordinate of $\Z^m_p$  by multiplication by $\car_0(g_0)$, 
and the new orientation is trivial on $\Z_p^m$. 
The pair $(\Z_p^m \rtimes_{\car_0} G_0, \car_0 \circ \pi)$ is also called a {\em cyclotomic semidirect product}. 
\end{defn}


We can now define the following important class of cyclotomic pairs.  

\begin{defn}\label{def:class_ETp} 
Let $\ET_p$ denote the smallest class of cyclotomic pairs, closed under isomorphisms, 
with the following properties: 
\begin{enumerate}
\item[(a)] the trivial pair  $(1,1)$ consisting of the trivial group and the trivial orientation, as well as 
the pairs $(\Z_p,\car)$ for any continuous homomorphism $\car \colon \Z_p \to \Z^{\times}_p$ are in $\ET_p$,  

\item[(b)] every Demushkin pair is in $\ET_p$,  

\item[(c)] if $(G_1,\car_1), (G_2,\car_2) \in \ET_p$, then also the free product $(G_1 *_p G_2, \car_1 *_p \car_2)$ is in $\ET_p$,  

\item[(d)] if $(G_0,\car_0) \in \ET_p$, then for any positive integer $m$ also the cyclotomic extension 
$(\Z_p^m \rtimes_{\car_0} G_0, \car_0 \circ \pi)$, for finite $m \ge 1$,  is in $\ET_p$.
\end{enumerate}
A pair $(G,\car)$ in $\ET_p$ is called an {\em elementary type pair}. 
A pro-$p$ group $G$ is {\em of elementary type} if it admits an orientation making it a member of $\ET_p$. 
\end{defn}


\begin{remark}\label{rem:Demushkin_in_ETp_definition} 
We note that in Definition \ref{def:class_ETp} 
we allow every Demushkin pair as in \cite[Definition 4.9]{MPQT}, 
whereas \cite[Definition 8.4]{Efrat_conjecture} uses pairs of $p$-adic type as infinite Demushkin building blocks. 
The latter convention is closer to Conjecture \ref{ET_conjecture}, 
while we consider a broader group-theoretic class in Definition \ref{def:class_ETp}. 
See also Remark \ref{rem:Demushkin_realisable}. 
\end{remark}


\begin{remark}\label{rem:Demushkin_is_indecomposable}
As explained in \cite[Lemma 11.10]{Efrat_conjecture}, 
Demushkin groups cannot be decomposed into a free product of nontrivial closed subgroups. 
Moreover, by \cite[Lemma 11.11]{Efrat_conjecture}, Demushkin pairs of rank at least three 
cannot be obtained from a cyclotomic extension.  
\end{remark}


\subsection{Efrat's Elementary Type Conjecture}\label{subsec:RFG_p}

The class $\ET_p$ is closely related to another class of finitely generated pro-$p$ groups 
which is of fundamental interest from a field-theoretic perspective. 

\begin{defn}
Let $F$ be a field 
which contains a primitive $p$-th root of unity. 
We write $G_F$ for its absolute Galois group and let $G_F(p)$ denote the maximal pro-$p$ quotient of $G_F$. 
The action of $G_F$ on the group $\mu_{p^{\infty}}$ of the roots of unity of order a power of $p$ lying in a separable closure of $F$ 
factors through $G_F(p)$ and induces a homomorphism $\car_{F,p} \colon G_F(p) \to \Z^{\times}_p$ 
making $(G_F(p),\car_{F,p})$ a cyclotomic pair. 
The homomorphism $\car_{F,p}$ is called the ($p$-adic) \emph{cyclotomic character}. 
\end{defn}


\begin{defn}\label{def:realisable}
A cyclotomic pair $(G,\car)$ is called \emph{realisable} if there exists a field $F$ as above 
such that $(G,\car)$ is isomorphic to $(G_F(p), \car_{F,p})$. 
\end{defn}


\begin{remark}\label{rem:realisable_pair_roots_of_unity}
Let $F$ be a field which contains a primitive $p$-th root of unity, and let 
$(G_F(p),\car_{F,p})$ be its cyclotomic pair. 
For an integer $f \ge 1$, we then have $\Imm(\car_{F,p}) \subseteq 1 + p^f\Z_p$ 
if $F$ contains all $p^f$-th roots of unity. 
Thus, at $p=2$ and $p=3$, the inclusions $\mu_4 \subset F$ and $\mu_9 \subset F$, respectively, 
imply that $(G_F(p),\car_{F,p})$ satisfies the orientation hypothesis 
of Corollary \ref{cor:elementary_groups_A3_formality_intro}. 
The corollary then applies if $(G_F(p),\car_{F,p})$ is of elementary type.  
\end{remark}


\begin{remark}\label{rem:Demushkin_realisable}
Let $K$ be a finite extension of $\Q_p$ containing a primitive $p$th root of unity. 
Then $G_K(p)$ is a Demushkin group of rank $[K:\Q_p]+2$, and its canonical orientation agrees with the cyclotomic character $\theta_{K,p}$, 
see \cite[Theorem 7.5.11]{NSW}. 
However, there are realisable Demushkin pairs which are not of $p$-adic type. 
%
%
For rank at least three, it is conjectured that every realisable Demushkin pair is of $p$-adic type,
see \cite{EfratDem}, \cite[Example 11.4 and Conjecture 11.6]{Efrat_conjecture}.  
\end{remark}


\begin{defn}\label{example:Demushkin_realisable}
A pair $(G, \car)$ is said to be a {\em cyclotomic pair of $p$-adic type} 
if it is isomorphic to $(G_K(p),\car_{K,p})$ for some  finite extension $K$ of $\Q_p(\mu_p)$. 
\end{defn}


\begin{defn}
Let $\RFG_p$ denote the class of realisable cyclotomic pairs $(G,\car)$ for which $G$ is finitely generated. 
\end{defn}

Efrat made the following conjecture, 
see \cite{Efrat_conjecture}, and \cite{EfratDem}, \cite{Efrat_pro-p}, \cite{Efrat_Hasse}, \cite{LLMS}. 

\begin{conj}[Efrat's Elementary Type Conjecture]\label{ET_conjecture}
The class $\RFG_p$ is the smallest class, closed under isomorphisms, such that 
\begin{enumerate}
\item[(a)] the pair $(1,1)$ consisting of the trivial group and the trivial orientation is in $\RFG_p$, 
as well as the pairs $(\Z_p,\car)$ for any continuous homomorphism $\car \colon \Z_p \to U_p$, 

\item[(b)] every cyclotomic pair $(G_K(p),\car_{K,p})$ of $p$-adic type is in $\RFG_p$, 
and the pair $(\Z/2\Z,\car)$ with $\Imm(\car) = \{\pm 1\}$ is in $\RFG_p$ when $p=2$, 

\item[(c)] if $(G_1,\car_1), (G_2,\car_2) \in \RFG_p$, then also the free product $(G_1 *_p G_2, \car_1 *_p \car_2)$ is in $\RFG_p$,  

\item[(d)] if $(G,\car) \in \RFG_p$, then for any positive integer $m$ also the cyclotomic semidirect product $(\Z_p^m \rtimes G,\car \circ \pi)$ is in $\RFG_p$.
\end{enumerate}
\end{conj}



%

\section{$A_n$-formality for pro-$p$ Demushkin groups}\label{sec:An_formality_Demushkin}
In this section, we use without mentioning the fact that, 
for a pro-$p$ Demushkin group $G$,  
the algebra $\Hb(G,\Fp)$ is Koszul by \cite[Theorem A]{MPQT}.  
We are going to use the following notation. 

\begin{notn}
Let $R$ be a commutative ring, and let $A$ be an $R$-algebra. 
We write 
$[A,A]_{\lin} = \operatorname{span}_R\{uv - vu : u,v \in A\}$, 
and we write 
\[
A_{\cyc} = \HH_0(A) = A/ [A,A]_{\lin}.
\] 
We let 
$\pi \colon A \to A_{\cyc}$ 
denote the quotient map. 
We sometimes refer to elements of $A_{\cyc}$ as 
{\em cyclic rotation classes}. 
We note that $A_{\cyc}$ is in general just a module, not an algebra. 
\end{notn}


\begin{notn}\label{notn:log_complete_Qalgebra}
Let $R$ be a commutative $\Q$-algebra and let $A$ be a 
unital associative $R$-algebra with a decreasing filtration by
$R$-submodules
$A=F^0A\supseteq F^1A\supseteq \cdots$, 
with $F^iA\,F^jA\subseteq F^{i+j}A$ for $i,j \ge 0$.  
We assume that $A$ is complete and separated for this filtration,
i.e., the canonical map $A\to\varprojlim_{N\ge1}A/F^NA$ 
is an isomorphism. 
We define the {\em continuous cyclic quotient} and its
projection by
\[
A_{\cyc}^{\cont}
\coloneqq   A/\overline{[A,A]_{\lin}}, 
~ \text{and} ~ \CyclicProjection_A \colon A \to A_{\cyc}^{\cont},
\]
where the bar denotes closure in the filtration topology. 
For $a\in F^1A$, we define the convergent logarithm by
\[
\log(1+a)=\sum_{j\ge1}\frac{(-1)^{j+1}}j\,a^j.
\]
\end{notn}


\begin{lemma}\label{lem:cyclic_prelim}
For $u,v\in1+F^1A$, we have 
$\CyclicProjection_A(\log(uv)) = \CyclicProjection_A(\log u)+\CyclicProjection_A(\log v)$. 
In particular, the cyclic logarithm vanishes on every finite product
of multiplicative commutators in $1+F^1A$. 
\end{lemma}
\begin{proof}
This follows from the formal Baker--Campbell--Hausdorff theorem, see
\cite[page 23, formula (1), and its proof]{Eichler}.  
For completeness, we provide a short proof of the lemma. 
We write $u(t) = 1 + t(u-1)$ and $v(t) = 1 + t(v-1)$. 
Differentiation with respect to $t$ and cyclic rotation gives 
\[
 \frac{d}{dt}\CyclicProjection(\log u(t))
 =\sum_{j\ge1}(-1)^{j+1}\CyclicProjection((u(t)-1)^{j-1}u'(t))
 =\CyclicProjection(u(t)^{-1}u'(t)).
\]
The product rule then gives 
\[
 \CyclicProjection((uv)^{-1}(uv)')
 =\CyclicProjection(v^{-1}u^{-1}u'v+v^{-1}v')
 =\CyclicProjection(u^{-1}u')+\CyclicProjection(v^{-1}v').
\]
The logarithms have zero constant terms, so equality of derivatives
over $\Q$ implies additivity coefficient by coefficient.  
We then obtain the asserted formula by evaluating at $t=1$ 
using the fact that the series converge in the filtration topology. 
\end{proof}



\begin{notn}\label{notn:free_algebra}
For a commutative ring $R$ and finitely many variables $X_1,\ldots,X_d$, 
we write $\FF_R \coloneqq R\langle X_1,\ldots,X_d \rangle$
for the free associative algebra. 
We consider $\FF_R = \oplus_{j \ge 0} (\FF_R)_j$ as a graded ring with 
grading defined by word length, 
i.e., 
$(\TensorAlg_R)_j  = \operatorname{span}_R\{X_{i_1}\cdots X_{i_j}:1\le i_\nu\le d\}$.  
The empty word is $1$, so $(\TensorAlg_R)_0 = R\cdot1$. 
Each $X_i$ has degree one, and concatenation adds degrees 
so that 
$(\TensorAlg_R)_i(\TensorAlg_R)_j\subseteq(\TensorAlg_R)_{i+j}$.  
We also refer to word length by \emph{weight} and 
say that a homogeneous element has weight $j$ if it is a linear combination of words of length $j$.
We also write 
$(\FF_R)_{\ge r} \coloneqq \bigoplus_{j\ge r}(\FF_R)_j$ 
and 
$\FF_{R,\le n} \coloneqq \FF_R/(\FF_R)_{\ge n+1}$.  
We write $\FFF_R = \prod_{j\ge0}(\TensorAlg_R)_j = R\langle\langle X_1,\ldots,X_d \rangle\rangle$ 
for the completion consisting of noncommutative formal power series,
filtered by $\prod_{j\ge r}(\FF_R)_j$.  
%
%
We write 
%
again $(\FF_R)_{\cyc} \coloneqq \FF_R/ [\FF_R,\FF_R]_{\lin}$, 
and let 
$\pi_R \colon \FF_R \to (\FF_R)_{\cyc}$ 
denote the quotient map. 
A basis of $(\FF_R)_{\cyc}$ is given by  the set of cyclic rotation classes of words, including the empty word.  
For $j \ge 1$, we have 
\begin{equation}\label{eq:letter-commutators}
[\FF_R,\FF_R]_{\mathrm{lin}} \cap (\FF_R)_j
 = [(\FF_R)_1,(\FF_R)_{j-1}]_{\mathrm{lin}}.  
\end{equation}
We extend $\pi_R$ weight by weight to completions and truncations.  
When $R= \F_p$, we omit the subscript $R$ from the notation. 
\end{notn}


%
\begin{notn}
Let $p$ be a prime number, and let $G$ be a finitely generated pro-$p$ group. 
For $x,y \in G$, we write $[x,y] \coloneqq x^{-1}y^{-1}xy$ for the commutator. 
We write 
$\GroupAlg_G = \FpG$ and 
$\AugIdeal_G=\ker(\GroupAlg_G \to \Fp)$. 
We set $\GroupTrunc{G}{n} \coloneqq \GroupAlg_G/\AugIdeal_G^{n+1}$, 
where we recall that the augmentation powers are closed in this case.  
When $\Hb(G,\F_p)$ is a quadratic algebra, 
we write 
$\QuadraticAlg_G \coloneqq  \Hb(G,\F_p)^!$, 
and 
$\DualTrunc{G}{n} \coloneqq \QuadraticAlg_G/(\QuadraticAlg_G)_{\ge n+1}$. 
We recall that 
there is a natural isomorphism 
$\Bh_G \cong \widehat Q_G \coloneqq \prod_{r\ge0}(Q_G)_r$   
of profinite filtered algebras.  
For every $n \ge 1$, we get an isomorphism 
$\Bh_G/J_G^{[n+1]} \cong \QuadraticAlg_G/(\QuadraticAlg_G)_{\ge n+1}$.    
\end{notn}


\begin{notn}\label{notn:Magnus_hom}
Let $F$ be a finitely generated free pro-$p$ group, with minimal generating set $\{x_1,\cdots, x_d\}$. 
We recall that the {\em Magnus isomorphism} is the continuous algebra isomorphism
$\mu \colon \GroupAlg_F = \FpF 
\xrightarrow{\;\cong\;} \FFF, 
 x_i \mapsto 1+X_i$.    
%
Its inverse sends $X_i$ to $x_i-1$. 
We also refer to the $X_i$ as the {\em Magnus coordinates} associated to the chosen free generators, 
see also  \cite[Section 5.1]{MPQT}.  
The ideal $\AugIdeal_F^r$ corresponds
to series whose terms have weight at least $r$. 
Thus passage to $\GroupTrunc{F}{n}$ means discarding words of length greater than $n$. 
\end{notn}


\begin{remark}\label{rem:Magnus_and_commutators}
We have $\mu(x_i^{-1})=(1+X_i)^{-1} = 1-X_i+X_i^2-X_i^3+\cdots$, 
and 
$\mu([x_i,x_j])-1 = X_iX_j - X_jX_i + \text{terms of weight at least }3$ 
in $\FFF$.  
%
%
Let $G=F/N$ be a presentation of $G$ where $N$ is the closed normal subgroup
generated by $y_1,\ldots,y_s$. 
Then we get 
$\GroupAlg_G \cong  \FFF/\overline{(\mu(y_1)-1,\ldots,\mu(y_s)-1)}$,  
where the bar on the ideal denotes closure in the degree topology.  
The variables are therefore subject to the relator expansions after passing to $G$. 
\end{remark}

%

\subsection{Surface groups and Demushkin groups with $q\ne 2$}
\label{sec:surface}

In this section, we use the following notation. 

\begin{notn}
For $g\ge 1$, we write 
\[
S_g \coloneqq \langle x_1,y_1,\ldots,x_g,y_g \mid[x_1,y_1]\cdots[x_g,y_g] = 1\rangle_{\mathrm{pro}\text{-}p}.  
\]
We choose variables $X_1,Y_1,\ldots,X_g,Y_g$, 
and we write $\SSS_R = R\langle X_1,Y_1,\ldots,X_g,Y_g\rangle$.  
%
We define
$\SurfaceRel \coloneqq \prod_{i=1}^g(1+X_i)^{-1}(1+Y_i)^{-1}(1+X_i)(1+Y_i)$, 
and set 
$w \coloneqq  \SurfaceRel-1$, 
and
$\SymplecticRel \coloneqq \sum_i[X_i,Y_i]$.  
%
Thus $w_2 = \SymplecticRel$. 
By \cite[Section 5.2]{MPQT}, 
$\Hb(S_g, \F_p)$ is Koszul with 
quadratic dual $\QuadraticAlg_{\Fp} = \SSS_{\Fp}/(\SymplecticRel)$. 
Thus, we have 
$\GroupTrunc{\SurfaceGroup_g}{n} \cong \SSS_{\le n}/(w)$, 
and 
$\DualTrunc{\SurfaceGroup_g}{n}\cong \SSS_{\le n}/(\SymplecticRel)$.  
We set $\CyclicTorsion=\frac1p\pi_{\Z}(\SymplecticRel^p)$. 
For  $R = \Z_{(p)}$, we set 
$L \coloneqq \sum_{j=1}^{p-1}\frac{(-1)^{j+1}}j\,w^j$ in $\wSSS_{\Z_{(p)}}$.  
\end{notn}


\begin{lemma}\label{lem:cyclic} 
The integral cyclic class $\CyclicTorsion$ is well defined. 
For $R=\Z_{(p)}$, we have   
\begin{equation}\label{eq:cyclic-log-bound}
 \pi_R(L)_j=0\ (j<2p), ~ \text{and} ~
 \pi_R(L)_{2p}=(-1)^p\CyclicTorsion.
\end{equation}
In particular, 
\begin{equation}\label{eq:cyclic-low}
\pi_{\mathbb Z}(w_2)=\pi_{\mathbb Z}(w_3)=0, ~ \text{and} ~
 \pi_{\mathbb Z}(w_4)=\tfrac12\pi_{\mathbb Z}(\SymplecticRel^2).
\end{equation}
\end{lemma}
\begin{proof}
The cyclic class of a $p$th power is additive in characteristic $p$ 
since  mixed products group into cyclic orbits of length $p$.  
Applying this to $\SymplecticRel=\sum_i(X_iY_i-Y_iX_i)$ gives
$\pi_{\Fp}(\SymplecticRel^p)=0$,  
since $(X_iY_i)^p$ and $(Y_iX_i)^p$ are cyclic rotations and $(-1)^p=-1$ in $\Fp$.   
%
The integral cyclic-word module $(\SSS_{\Z})_{\cyc}$ is free, so
$\pi_{\Z}(\SymplecticRel^p)$ is divisible by $p$ there.
Since $w$ starts in weight two,
we have 
$\log(1+w)\equiv L+\frac{(-1)^{p+1}}p\,\SymplecticRel^p$ 
modulo weight at least $2p+1$. 
Now we project this to cyclic words and use 
that $\pi_{\Q}(\log\SurfaceRel)=0$ by Lemma \ref{lem:cyclic_prelim}. 
The result descends to $\Z_{(p)}$ by the injection of its free cyclic-word
module into the rational one, 
proving \eqref{eq:cyclic-log-bound}.  
Finally, comparison through weight four in
$\log(1+w)=w-\frac12w^2+\cdots$ gives
\eqref{eq:cyclic-low}. 
\end{proof}


\begin{theorem}\label{thm:surface} 
For $g=1$, $\Threshold(\SurfaceGroup_g)=\infty$. For $g\ge2$, $\Threshold(\SurfaceGroup_g)=\SurfaceBound$.  
\end{theorem}
\begin{proof}
For $g=1$, we have $S_1 = \Zp^2$. 
Its completed group algebra is $\FpXY$, 
and its quadratic dual is $\F_p[X,Y]$.   
Their truncations agree at every order. 
The assertion then follows from Theorem \ref{thm:A_n-formal_graded_Koszul_general}.   
Now we assume $g \ge 2$, 
and let $3\le n < 2p$.  
We prove $A_n$-formality using again the criterion 
of Theorem \ref{thm:A_n-formal_graded_Koszul_general}. 
That is, we would like to show that there is an isomorphism 
$\GroupTrunc{\SurfaceGroup_g}{n} \cong \DualTrunc{\SurfaceGroup_g}{n}$ 
inducing the canonical identification. 
Since 
$\GroupTrunc{\SurfaceGroup_g}{n} \cong \SSS_{\le n}/(w)$ 
and 
$\DualTrunc{\SurfaceGroup_g}{n} \cong \SSS_{\le n}/(\SymplecticRel)$, 
it suffices to show 
$\SSS_{\le n}/(w) \cong \SSS_{\le n}/(\SymplecticRel)$. 
To do so, 
we show  
$\SSS_{\le n}/(w) \cong \SSS_{\le n}/(L)$ 
and 
$\SSS_{\le n}/(L) \cong \SSS_{\le n}/(\SymplecticRel)$. 
By Lemma \ref{lem:cyclic}, 
$\pi(L) = 0$ in $(\SSS_{\le n})_{\cyc}$. 
Moreover, $L$ has initial term $\SymplecticRel$, 
and $L = w\,u(w)$ with $u(0) = 1$. 
Hence the ideals agree $(L) = (w)$.  
This shows   
$\SSS_{\le n}/(w) \cong \SSS_{\le n}/(L)$. 
It remains to show $\SSS_{\le n}/(L) \cong \SSS_{\le n}/(\SymplecticRel)$, 
i.e., that there is an automorphism of $\SSS_{\le n}$ 
sending $L$ to $Z$. 
Suppose successive coordinate changes have produced
$L^{(j-1)} = \SymplecticRel + c_j + \text{higher weights}$, 
with $j\ge3$.  
Substitutions preserve the commutator span, 
so identity \eqref{eq:letter-commutators} implies 
$c_j = \sum_i([X_i,A_i]+[Y_i,B_i])$ 
with $\deg A_i=\deg B_i=j-1$.   
The substitution $X_i\mapsto X_i+B_i$, $Y_i\mapsto Y_i-A_i$
is a filtered automorphism with identity linear part and changes
the weight-$j$ part of $\SymplecticRel$ by $-c_j$.  
All additional terms have weight greater than $j$.  
Induction through $j=n$ gives an automorphism sending $L$ to
$\SymplecticRel$. 
Thus, 
Theorem \ref{thm:A_n-formal_graded_Koszul_general} applies. 
For $p=2$, this is precisely the cubic comparison, since $L=w$.
This proves $A_n$-formality for $3 \le n < 2p$. 

Now we show the obstruction at $n=2p$  
by applying a result of Schedler on $\HH_0$ in \cite{Schedler}. 
 To do so, we set $n=2p$ and recall the following terminology. 
We recall that a quiver is a directed graph, and a loop is an arrow whose starting and ending vertices coincide. 
We consider the quiver $\Gamma_g$ with one vertex and $g$ loops $a_1,\ldots,a_g$. 
Its doubled quiver adds a distinct reverse arrow $a_i^*$ for each $a_i$. 
Since there is only one vertex, every sequence of arrows is a path. 
Under the correspondence $a_i \leftrightarrow X_i$ 
and $a^*_i \leftrightarrow Y_i$, 
the associated integral path algebra is precisely  
$\SSS_{\Z} = \Z \langle X_1,Y_1,\ldots,X_g,Y_g \rangle$. 
The preprojective relation is 
$\sum_i (a_ia_i^* - a_i^*a_i) = \sum_i [X_i,Y_i] = Z$. 
Thus, the associated preprojective algebra is 
$\QuadraticAlg_{\Z} = \SSS_{\Z}/(Z)$. 
With the conventions of \cite{Schedler}, 
the quiver $\Gamma_g$, with $g \ge 2$, 
is neither Dynkin nor extended Dynkin. 
Thus, Schedler's theorem \cite[Theorem 1.1.4]{Schedler} applies, 
and hence the image $t$ of $\CyclicTorsion= \frac1p\pi_{\Z}(\SymplecticRel^p)$ 
in $\HH_0(\QuadraticAlg_{\Z})$ is 
nonzero of order $p$, 
and $\HH_0(\QuadraticAlg_{\Z})$ has no element of exact order $p^2$. 
%
%
If $t$ vanished in $\HH_0(\QuadraticAlg_{\Z})/p\HH_0(\QuadraticAlg_{\Z})$, 
we could write $t=pu$ with $p^2u=0$ but $pu\ne0$, a contradiction.  
Furthermore, 
\[
\HH_0(\QuadraticAlg_{\Z})/p\HH_0(\QuadraticAlg_{\Z}) 
 \cong \frac{\QuadraticAlg_{\Z}}
{[\QuadraticAlg_{\Z},\QuadraticAlg_{\Z}]_{\lin}  + p\QuadraticAlg_{\Z}}
\cong \HH_0(\QuadraticAlg_{\Fp}) 
\]
since  every element and every commutator
over $\Fp$ lifts integrally.  
%
%
Thus, the reduction $\bar\CyclicTorsion$ has nonzero image in
$\HH_0(\QuadraticAlg_{\Fp})_{2p}$.
%
%
Now we write $E = \SSS_{\Fp,\le2p}$, 
and $M=E/[E,E]_{\lin}$. 
%
%
%
We are going to show that  
$\GroupTrunc{\SurfaceGroup_g}{n} \cong \SSS_{\F_p,\le n}/(w) = E/(w)$ 
and 
$\DualTrunc{\SurfaceGroup_g}{n} \cong \SSS_{\F_p,\le n}/(\SymplecticRel) = E/(\SymplecticRel)$
are not isomorphic 
by showing that  
$\HH_0(E/(w))$ and $\HH_0(E/(\SymplecticRel))$ are not isomorphic. 
By Theorem \ref{thm:A_n-formal_graded_general}, 
this will imply that $S_g$ is not $A_{2p}$-formal.  
To prove the claim, 
we define the vector subspaces 
$J_w=\pi_{\Fp}((w))$ 
and $J_\SymplecticRel = \pi_{\Fp}((\SymplecticRel))$ in $M$.  
Then $\HH_0(E/(w)) = M/J_w$ and $\HH_0(E/(\SymplecticRel)) = M/J_\SymplecticRel$.  
We equip $M=\bigoplus_{j=0}^{2p}M_j$ with the decreasing weight filtration
$F^jM=\bigoplus_{r=j}^{2p}M_r$ and consider $J_w$ with the intersection filtration 
$F^iJ_w \coloneqq J_w \cap F^iM$.  
Taking the first homogeneous component embeds
$\gr J_w$ into $M$. 
For $c\in(J_\SymplecticRel)_j$, cyclic rotation
lets us write 
$c=\pi_{\Fp}(\SymplecticRel h)$ with $h$ homogeneous of degree $j-2$.  
The element $\pi_{\Fp}(wh)\in J_w$ has first component $c$, proving 
$J_\SymplecticRel\subseteq\gr J_w$.  
%
%
By Lemma \ref{lem:cyclic}, 
after reduction modulo $p$ and passage to the cyclic quotient $M$, 
we have $\pi_{\Fp}(L)=(-1)^p\bar\CyclicTorsion$ in $M$. 
Since $L\in(w)$ and $\bar\CyclicTorsion$ has pure top weight, 
we have  $\bar\CyclicTorsion\in(\gr J_w)_{2p}$.  
Its nonzero class in $\HH_0(\QuadraticAlg_{\Fp})_{2p}$ means that
$\bar\CyclicTorsion\notin(J_\SymplecticRel)_{2p}$. 
The inclusion is strict, so
\[
 \dim_{\Fp} J_w=\dim_{\Fp} \gr J_w > \dim_{\Fp} J_\SymplecticRel.
\]
This shows that $\HH_0(E/(w))$ and $\HH_0(E/(\SymplecticRel))$ have different dimensions, 
and hence $E/(w)$ and $E/(\SymplecticRel)$ are not isomorphic. 
\end{proof}


\begin{remark}[Discrete surface cochains]\label{rem:surface_cochain}
Let $\Sigma_g$ be a closed orientable surface of genus $g$, 
and let $\pi_1(\Sigma_g)$ denote its fundamental group. 
Since $g\ge1$,  $\Sigma_g$ is a classifying space
for $\pi_1(\Sigma_g)$.   
Restriction along the pro-$p$ completion 
$\pi_1(\Sigma_g) \to S_g$ 
induces a homomorphism $\phi \colon \Hb(S_g,\F_p) \xto{\cong} \Hb(\pi_1(\Sigma_g),\F_p)$  
where the latter denotes ordinary group cohomology. 
By the universal property of completion, 
$\phi$ is an isomorphism on $H^1$. 
Moreover, 
$\phi$ is an isomorphism on $H^2$ 
since both groups have one-dimensional $H^2$ and a nonzero 
cup-product of degree-one classes. 
Since both groups have zero cohomology above
degree two, 
restriction defines  a differential graded algebra quasi-isomorphism. 
In particular, higher-genus surface cochains are not  
formal as associative differential graded algebras in characteristic $p$.  
\end{remark}


\begin{remark}\label{rem:Etgu}
We note that the assertion of Theorem \ref{thm:surface}  
for surface groups contrasts with the formality assertion in
\cite[Lemma 4]{Etgu}. 
In the stabilisation $\widehat C$ constructed in the proof of
\cite[Lemma 4, p.~1087]{Etgu},  
the multiplication table gives
$\epsilon_1\xi_l=\xi_l$ and
$\epsilon_2\psi_1=\xi_1+\xi_2$, 
while $\epsilon_1\epsilon_2=0$ according to the 
specified multiplication table. 
Consequently,
$(\epsilon_1\epsilon_2)\psi_1=0$, 
and 
$\epsilon_1(\epsilon_2\psi_1)=\xi_1+\xi_2 \ne 0$.   
Thus the multiplication specified there is not associative, and
$\widehat C$ does not define the claimed differential graded algebra. 
This defect already occurs in characteristic $2$. 
By Theorem \ref{thm:surface} and Remark \ref{rem:surface_cochain},
for a closed orientable surface of genus $g\ge2$, cochains over
$\F_p$ are $A_n$-formal for $3\le n<2p$, 
but are not $A_{2p}$-formal. 
Hence both the characteristic-$2$ formality assertion
and its proposed extension to odd positive characteristic fail
for genus $g \ge 2$. 
%
\end{remark}

Now let $G$ be a finitely generated pro-$p$ Demushkin group of rank $2g$. 
Let $G^{\ab}$ denote its abelianisation. 
We have either $G^{\ab} \cong \Z_p^{2g}$ or 
$G^{\ab} \cong \Z/p^f\Z \times \Z_p^{2g-1}$ 
with $f \ge 1$.  
We set $q=0$ in the first case and $q=p^f$ in the second case. 
The number $q$ is an invariant of $G$. 
If $q \ne 2$, then, 
by \cite{Demushkin,Demushkin2}, see also \cite{SerreDem} and \cite{Labute},  
$G$ admits the presentation 
$G = \langle x_1,y_1,\ldots,x_g,y_g \mid x_1^q[x_1,y_1]\cdots[x_g,y_g]=1\rangle_{\mathrm{pro}\text{-}p}$. 
%


\begin{theorem}\label{thm:alternating} 
Let $G$ be a pro-$p$ Demushkin group of rank $2g$ with $q\ne 2$. 
If $g=1$, then $b(G) = q$ when $q \ge 3$ and $b(G) = \infty$ when $q=0$. 
If $g\ge 2$, then $b(G) = \min\{2p,q\}$ when $q \ge 3$ and $b(G) = 2p$ when $q=0$. 
\end{theorem}
\begin{proof}
The case $q=0$ is proven in Theorem  \ref{thm:surface}. 
Now we assume that $q \ge 3$. 
By \cite[Section 5.2]{MPQT}, 
the cohomology algebra and its quadratic dual agree 
with those of $S_g$. 
For $q=p^f>0$, $(1+X_1)^q=1+X_1^q$, so the relator differs
from the surface relator only in weights at least $q$.  
Thus, by the identity on generators, 
we have  $\GroupTrunc{G}{n}\cong \GroupTrunc{\SurfaceGroup_g}{n}$ 
for $n<q$. 
The positive range of the assertion now follows from Theorem  \ref{thm:surface}.    
For $n=q$, we write $P = \F_p[t_1,\ldots,t_{2g}]$ and
$\mf = (t_1,\ldots,t_{2g})$. 
The maximal commutative quotients of the two algebras then are 
$(\GroupTrunc{G}{q})_{\ab} = P/(\mf^{q+1},t_1^q)$ 
and 
$(\DualTrunc{G}{q})_{\ab} = P/\mf^{q+1}$. 
Abelianising the group relator leaves $x_1^q=1$ 
while all quadratic commutator relations vanish. 
These quotients differ in dimension by one, 
so $G$ is not $A_q$-formal by Theorem \ref{thm:A_n-formal_graded_general}. 
For $g=1$, this proves that the bound is sharp. 
For $g\ge2$ and $q\le2p$, 
this also provides the first obstruction. 
If $q>2p$, 
we have the isomorphism 
$\GroupTrunc{G}{2p}\cong \GroupTrunc{\SurfaceGroup_g}{2p}$, 
and the obstruction of Theorem \ref{thm:surface} applies.  
%
%
\end{proof}


\begin{remark} 
In particular, Theorem \ref{thm:alternating} 
also provides another proof that $G_3$ is not $A_3$-formal, see also \cite[Theorem 6.12]{PQodd}. 
\end{remark}


\subsection{Pro-$2$ Demushkin groups of rank at least three}
\label{sec:dyadic}

Throughout this section we let $p=2$. 
We now treat the remaining case of pro-$2$ Demushkin groups with invariant $q=2$.  
First, we consider groups of rank at least three. 


\begin{lemma}\label{lem:functional} 
Let $B = \F_2 \langle x,y,z\rangle/(r_0)$ with $r_0=x^2+yz+zy$.  
There is a linear map 
$\lambda \colon \HH_0(B)_4 \to \F_2$ 
with 
$\lambda (\pi_B(a^2)) = 0$ for $a \in B_2$ 
and 
$\lambda (\pi_B(yzyz+yyzz)) = 1$.   
\end{lemma}
\begin{proof}
First, we define a linear map $\lambda \colon \HH_0(\F_2 \langle x,y,z\rangle)_4 \to \F_2$ by 
sending the three cyclic rotation classes 
$yyzz$, $xxyz$, and $xxzy$ 
to one and all other classes to zero. 
%
The cyclic image of the degree-four part of the ideal $(r_0)$
is spanned by $\CyclicProjection(r_0h)$ for words $h$ of length two 
since cyclic rotation turns $\CyclicProjection(a r_0 b)$ into $\CyclicProjection(r_0ba)$. 
There are nine elements we need to check:
\[
 \begin{array}{c|ccccccccc}
 h&xx&xy&xz&yx&yy&yz&zx&zy&zz\\ \hline
 \lambda(\CyclicProjection(r_0h))&1+1&0&0&0&0&1+1&0&1+1&0 .
 \end{array}
\]
They are all zero in $\F_2$. 
For example,
$r_0yz=xxyz+yzyz+zyyz$, and the first and last words have
value one, while the middle word has value zero.
Thus, $\lambda$ descends to a linear map $\HH_0(B)_4 \to \F_2$. 
In characteristic two, we have 
$\CyclicProjection((a+c)^2)=\CyclicProjection(a^2)+\CyclicProjection(c^2)$ 
since the cross term $ac+ca$ is a commutator. 
To prove the remaining assertions, 
it is therefore enough to check squares of words of length two. 
Every such square is invariant under rotation by two letters, whereas 
none of the three classes $yyzz$, $xxyz$, and $xxzy$  
has this property. 
Its value under $\lambda$ is zero. 
Finally, $yzyz$ has value zero and $yyzz$ has value one.
\end{proof}


Now let $G$ be a finitely generated pro-$2$ Demushkin group with $q=2$ of rank $d \ge 3$.  
By \cite{SerreDem} and \cite{Labute}, 
$G$ has the presentation 
$G = \langle x_1,\ldots,x_d \mid r=1\rangle_{\mathrm{pro}\text{-}2}$ 
where $r$ is one of
\begin{align*}
 r & = x_1^2x_2^{2^f}[x_2,x_3][x_4,x_5]\cdots[x_{d-1},x_d],
        ~ d\ge3\text{ odd},\\
 r & = x_1^{2+2^f}[x_1,x_2][x_3,x_4]\cdots[x_{d-1},x_d],
        ~ d\ge4\text{ even},\\
 r & = x_1^2[x_1,x_2]x_3^{2^f}[x_3,x_4]\cdots[x_{d-1},x_d],
        ~ d\ge4\text{ even}
\end{align*}
with the convention $2^\infty \coloneqq 0$. 
In the first two cases $f\in\{2,3,\ldots,\infty\}$, and in the
third $f\in\{2,3,\ldots\}$.
With Magnus coordinates $x_i=1+X_i$, 
we consider $\FF_{\F_2} = \F_2 \langle X_1,\ldots,X_d\rangle$.  
We write $z=r-1$, 
and let $z_i$ denote its part in degree $i$. 
Let $\SurfaceRel$ be the product of the displayed commutators with
the power factors omitted, let $w=\SurfaceRel-1$, and let
$\SymplecticRel=w_2$. 
%
%
Expanding in $\FFF_{\F_2}$ 
and comparing homogeneous components through weight four 
gives the following identities 
$z_2=X_1^2+\SymplecticRel$, 
$z_3=w_3$, 
and
$z_4=w_4+X_1^2\SymplecticRel+\varepsilon X_j^4$ 
in $\F_2 \langle X_1,\ldots,X_d\rangle$, 
%
where $\varepsilon=1$ if $f=2$ and is zero otherwise, 
and the index $j$ is $2$, $1$, or $3$ in the three cases, respectively.  
The quadratic dual in these coordinates is
\[
 \QuadraticAlg_G = \F_2 \langle X_1,\ldots,X_d\rangle/
                    (X_1^2+\SymplecticRel).
\]
We let again $B = \F_2 \langle x,y,z\rangle/(r_0)$ with $r_0=x^2+yz+zy$
 as  in Lemma \ref{lem:functional}.  
 
\begin{lemma}\label{lem:eta_map}
There is a graded quotient map $\eta \colon \QuadraticAlg_G \to B$. 
%
\end{lemma}
\begin{proof}
In the odd-rank case, we define $\eta$ by 
sending $X_1,X_2,X_3$ to $x,y,z$, 
respectively, and all other variables to zero. 
In the even-rank cases, we send $X_1,X_3,X_4$ to $x,y,z$,
send $X_2$ to zero, and send all other variables to zero. 
In each case $\eta(\SymplecticRel)=yz+zy$, 
so the quadratic relation maps to $r_0$. 
\end{proof}

\begin{theorem}\label{thm:nonalternating}
Every Demushkin pro-$2$ group $G$ with $q=2$ and rank
$d\ge3$ is not $A_4$-formal. 
\end{theorem}
\begin{proof}
Suppose that $G$ were $A_4$-formal. 
By Theorem \ref{thm:A_n-formal_graded_Koszul_general}, 
there would be an isomorphism 
$\GroupTrunc{G}{4} \xto{\cong}  \DualTrunc{G}{4}$ 
inducing the canonical identification in degree one. 
Composition with the map $\eta$ of Lemma \ref{lem:eta_map} 
would give an augmented filtered map
$\phi \colon \GroupTrunc{G}{4} \longrightarrow B/B_{\ge5}$  
with the linear terms $v_i = (\phi(X_i))_1 = \eta(X_i)$ in $B_1$.   
In $B/B_{\ge 5}$, 
we write 
$\phi(X_i) = v_i + a_i +  c_i +  d_i$, 
where $a_i\in B_2$, $c_i\in B_3$, and $d_i \in B_4$. 
%
%
We now compute the  
image of $z$ in degree four $(B/[B,B]_{\lin})_4$. 
Let $\pi_B \colon B \to B/[B,B]_{\lin}$ be the cyclic projection. 
By construction, we have $\pi_B(uv) = \pi_B(vu)$. 
For $\phi(X_1) = x + a_1 + c_1 + d_1$, 
we have 
$(x + a_1 + c_1 + d_1)^2 = x^2 + (xa _1 + a_1 x) + (a_1^2 + x c_1 + c_1x)$ modulo $B_{\ge 5}$. 
In characteristic two, 
we have $x c_1 + c_1x = x c_1 - c_1x = [x,c_1]$. 
Thus, $\pi_B(a_1^2 + x c_1 + c_1x) = \pi_B(a_1^2)$. 
For $z_2=X_1^2 + \SymplecticRel$, 
we recall that $\SymplecticRel$ is a sum of associative commutators. 
Hence its image under $\pi_B$ vanishes. 
Thus, $\pi_B(\phi(z_2)) = \pi_B(a_1^2)$. 
By Lemma \ref{lem:cyclic}, 
$w_3$ is a linear combination of commutators in the free algebra $\FF_{\F_2}$.  
The map of algebras $\phi$ preserves this property, 
so $z_3 = w_3$ contributes zero cyclic class in degree four.  
For $z_4$, only the linear terms $v_i$ matter for degree reasons. 
Let $w$ and $Z=w_2$ also denote the integral Magnus expansions of the same commutator word, 
whose reductions give the above polynomials over $\F_2$.  
Now we consider the homomorphism of free algebras 
$\sigma_{\Z} \colon \Z \langle X_1, \ldots, X_d\rangle \to \Z \langle x,y,z \rangle$ 
defined in analogy to $\eta$ by sending   
$X_1,X_2,X_3$ to $x,y,z$, 
respectively, and all other variables to zero  in the odd rank case, 
and by sending $X_1,X_3,X_4$ to $x,y,z$,
and $X_2$ and all other variables to zero  
in the even-rank cases. 
In each case, only one commutator pair remains nonzero, 
and we have $\sigma_{\Z}(\SymplecticRel) = yz - zy$. 
By Lemma \ref{lem:cyclic}, 
we have $2 \pi_{\Z}(\sigma_{\Z}(w_4)) = \pi_{\Z}((yz-zy)^2)$. 
Expanding the square gives 
$(yz-zy)^2 = yzyz - yzzy - zyyz + zyzy$. 
In the cyclic quotient, rotations give 
$\pi_{\Z}(zyzy) = \pi_{\Z}(yzyz)$, 
and 
$\pi_{\Z}(yzzy) = \pi_{\Z}(zyyz) = \pi_{\Z}(yyzz)$. 
Thus,  $\pi_{\Z}((yz-zy)^2) = 2 \pi_{\Z}(yzyz - yyzz)$. 
Since the integral cyclic-word module is torsion-free, 
we can cancel the factor two 
and get $\pi_{\Z}(\sigma_{\Z}(w_4)) = \pi_{\Z}(yzyz - yyzz)$. 
Now we reduce this identity modulo two and pass to the quotient algebra $B$. 
Then we get 
\[
\pi_B(\eta(w_4)) = \pi_B(yzyz+yyzz). 
\]
Now we consider the other term in $z_4$, 
i.e., $X_1^2\SymplecticRel$. 
Since $\eta(X_1) = x$ and $\eta(\SymplecticRel) = yz+zy$, 
we get 
$\eta(X_1^2\SymplecticRel) = x^2(yz+zy)$. 
Since the defining relation of $B$ is 
$x^2+yz+zy = 0$, 
we have $x^2= yz+zy$ in $B$, 
and hence 
$\eta(X_1^2\SymplecticRel) = x^4$ in $B$.  
Summarising, we have shown that   
the image of $z$ in $(B/[B,B]_{\lin})_4$ is 
\begin{equation}\label{eq:nonalt-obstruction}
\pi_B(a_1^2)+\pi_B(yzyz+yyzz)  +  \pi_B(x^4)+\varepsilon\pi_B(v_j^4). 
\end{equation} 
Now we apply the linear map $\lambda$ of Lemma \ref{lem:functional}. 
There we showed that 
$\lambda(\pi_B(a^2))= 0$ for every $a\in B_2$ 
and 
$\lambda(\pi_B(yzyz+yyzz))=1$. 
Thus, the image of \eqref{eq:nonalt-obstruction} under $\lambda$ is one. 
In particular, the image is nonzero.  
But $z$ is zero in $\GroupTrunc{G}{4}$, so its image must have value
zero.  
This contradiction proves the assertion. 
\end{proof}


\begin{theorem}
\label{thm:dem-high-rank}
Let $G$ be a Demushkin pro-$2$ group with
$\dim_{\Fp} H^1(G,\Fp) \ge 3$. 
Then $\Threshold(G)=4$, 
i.e., $G$ is $A_3$-formal and fails $A_n$-formality for every $n\ge4$.
\end{theorem}
\begin{proof}
Every Demushkin pro-$2$ group is $A_3$-formal by
\cite[Theorem~1.2]{PQtwo}. 
If $q=2$, Theorem \ref{thm:nonalternating} provides an obstruction for $n=4$. 
If $q=0$ or $q\ge4$, the rank is even and at least four, 
so Theorem \ref{thm:alternating} applies. 
\end{proof}



\subsection{Pro-$2$ Demushkin groups of rank two}
\label{sec:ranktwo}

Throughout this section we let $p=2$. 
Now we consider pro-$2$ Demushkin groups with rank two. 
There are two types of infinite groups to check. 

\begin{proposition}\label{prop:inversion}
The groups $C_2$ and 
$\InversionGroup = \langle x,y \mid yxy^{-1}=x^{-1}\rangle_{\mathrm{pro}\text{-}2} =\Ztwo\rtimes_{-1}\Ztwo$ 
are $A_n$-formal for every finite $n\ge3$.  
\end{proposition}
\begin{proof}
By Example \ref{example:finite_Demushkin_is_A3_formal}, 
$C_2$ is $A_{\infty}$-formal and hence $A_n$-formal for every finite $n\ge3$. 
By \cite[Proposition 5.8]{MPQT}, 
we have 
$\Hb(\InversionGroup,\F_2) = \F_2[\alpha,t]/(t^2,\alpha^2+\alpha t)$. 
By taking the annihilator of the quadratic relations, 
we obtain the quadratic dual 
$\QuadraticAlg_{\InversionGroup}  = \F_2 \langle U,V\rangle/(U^2+UV+VU)$.  
Since the group relation is equivalent to $xyx=y$, 
the Magnus presentation of the completed group algebra is 
\[
\GroupAlg_{\InversionGroup} \cong 
\F_2 \langle\!\langle X,Y\rangle\!\rangle/\overline{(\mathcal R)}, 
~\text{with}~ \mathcal R = X^2 + XY + YX + XYX.
\]
Indeed, in characteristic two,
$(1+X)(1+Y)(1+X)+(1+Y) = \Rh$.  
%
%
The algebra $\GroupAlg_{\InversionGroup}$ is complete for its augmentation filtration. 
The algebra $\QuadraticAlg_{\InversionGroup}$ is graded, 
and its degree completion is 
$\widehat{\QuadraticAlg}_{\InversionGroup}  = \prod_{j\ge0}(\QuadraticAlg_{\InversionGroup} )_j$, 
with filtration 
$F^n\widehat{\QuadraticAlg}_{\InversionGroup}  = \prod_{j\ge n}(\QuadraticAlg_{\InversionGroup} )_j$.  
We will construct mutually inverse augmented filtered maps
\[
\Phi \colon \widehat{\QuadraticAlg}_{\InversionGroup} \to \GroupAlg_{\InversionGroup}, 
~ \text{and} ~ 
\Psi \colon \GroupAlg_{\InversionGroup} \to \widehat{\QuadraticAlg}_{\InversionGroup}.
\]
We define $\Phi$ by 
$\Phi(U) \coloneqq X(1+Y)$ 
and 
$\Phi(V) \coloneqq Y$. 
%
%
Direct multiplication in $\GroupAlg_{\InversionGroup}$ gives
\[
\Phi(U)^2 + \Phi(U)\Phi(V) + \Phi(V)\Phi(U) 
= (X^2 + XY + YX + XYX)(1+Y) = \Rh(1+Y) = 0.
\]
Thus the defining quadratic relation is preserved. Both images
lie in $\AugIdeal_{\InversionGroup}$, 
so the map on $\QuadraticAlg_{\InversionGroup}$ extends  
continuously to a filtered map on its completion.  
%

Now we construct $\Psi$. 
The element $1+V$ is a unit with 
inverse $\sum_{m\ge0}(-V)^m$. 
We set 
$\xi \coloneqq U(1+V)^{-1}$ 
and define $\Psi$ by 
$\Psi(X) \coloneqq \xi$ 
and 
$\Psi(Y) \coloneqq V$. 
Both images have positive filtration degree. 
We write $\Rh(\xi,V)$ for the formula of the defining relation in $\GroupAlg_{\InversionGroup}$ 
with $X$ and $Y$ replaced by $\xi$ and $V$, respectively. 
To check that $\Psi$ descends to $\GroupAlg_{\InversionGroup}$ 
we use $\xi(1+V)=U$ to obtain
\begin{align*}
\Rh(\xi,V)
   &=\xi^2+\xi V+V\xi+\xi V\xi\\
   &=U+(1+V)U(1+V)^{-1}+U^2(1+V)^{-1}\\
   &=(U^2+UV+VU)(1+V)^{-1}=0.
\end{align*}
%
The two compositions are explicitly the identity on topological
generators:
\begin{align*}
 (\Psi\circ\Phi)(U)&=U(1+V)^{-1}(1+V)=U,
 & \text{and}~ (\Psi\circ\Phi)(V)&=V,\\
 (\Phi\circ\Psi)(X)& = X(1+Y)(1+Y)^{-1}=X,
 & \text{and}~ (\Phi\circ\Psi)(Y)& = Y.
\end{align*}
Hence $\Phi$ and $\Psi$ are inverse isomorphisms of complete
augmented filtered algebras. The degree-one identification is
canonical since 
$\Phi(U) = X+XY \equiv X \pmod{\AugIdeal_{\InversionGroup}^2}$ 
and $\Phi(V) = Y$. 
Thus, $\Phi$ and $\Psi$  induce inverse filtered isomorphisms
$\DualTrunc{\InversionGroup}{n} \cong \GroupTrunc{\InversionGroup}{n}$ at every finite order, 
which induce the canonical identification in degree one. 
$A_n$-formality for every $n \ge 3$ now follows from  
Theorem \ref{thm:A_n-formal_graded_Koszul_general}. 
\end{proof}



%
Now we consider the final case of a rank-two Demushkin group. 
We let 
\[
\DyadicGroup_f = \langle x,y \mid x^{2+2^f}[x,y]=1 \rangle_{\mathrm{pro}\text{-}2},
~ \text{with} ~  2\le f<\infty.
\]
Equivalently, $yxy^{-1} = x^{u_f}$ with  $u_f=-(1+2^f)^{-1}$.  
Replacing the second generator by its inverse,
and denoting that inverse again by $y$, 
gives  the presentation 
\begin{equation}\label{eq:df-action} 
\DyadicGroup_f = \langle x,y\mid yxy^{-1}=x^{-1-2^f} \rangle_{\mathrm{pro}\text{-}2}.
\end{equation} 
The quadratic dual is
$\QuadraticAlg=\QuadraticAlg_{\DyadicGroup_f} = \F_2\langle U,V\rangle/(UV+VU+U^2)$ 
independent of $f$. 
We need again the completion 
$\widehat{\QuadraticAlg} = \prod_{j\ge0}\QuadraticAlg_j$ 
and decreasing degree filtration 
$F^r=\prod_{j\ge r}\QuadraticAlg_j$. 
%

\begin{lemma}\label{lem:df-norm}
There is a degree-preserving anti-involution $x\mapsto x^\dagger$
of $\widehat{\QuadraticAlg}$ fixing $U$ and $V$. 
The elements 
$\Trace(x) \coloneqq x+x^\dagger$, called trace of $x$,  
and $\Norm(x) \coloneqq xx^\dagger$, called norm of $x$,  
are central, and they satisfy
\begin{align}
 x^2+\Trace(x)x+\Norm(x)&=0,
       \label{eq:df-quadratic-identity}\\
 \Norm(xy)&=\Norm(x)\Norm(y).
       \label{eq:df-norm-multiplicative}
\end{align}
The trace is a continuous $\F_2$-linear map. 
The norm is continuous, but not additive, and it preserves congruences modulo $F^r$ 
and is invariant under conjugation by units. 
\end{lemma} 
\begin{proof}
The relation $VU=UV+U^2$ identifies $\QuadraticAlg$ with the
differential polynomial ring $\F_2[U][V;\delta]$, 
where the derivation $\delta \colon \F_2[U] \to \F_2[U]$ 
is given by $\delta(f) = U^2\frac{df}{dU}$.  
Thus $U^iV^j$ form a basis. 
In characteristic two, 
$U^2$ and $V^2$ are central 
since $\delta(U^2) = 0$, and $\delta^2 = 0$ on $\F_2[U]$. 
We now define the $\F_2$-linear map $(-)^\dagger \colon \QuadraticAlg \to \QuadraticAlg$ 
by requiring that it fixes $1$, $U^\dagger = U$ and $V^\dagger = V$, 
and it reverses multiplication $(ab)^\dagger = b^\dagger a^\dagger$. 
Thus, $(-)^\dagger$ reverses words, 
i.e., $(a_1 \cdots a_m)^\dagger = a_m \cdots a_1$ for $a_i \in \{U,V\}$. 
In particular, it sends $UV$ to $VU$, 
and it respects the defining relation: 
$(UV+VU+U^2)^\dagger = VU + UV + U^2 = UV +VU + U^2$. 
It also preserves degrees, so it extends continuously to 
an anti-involution of $\widehat{\QuadraticAlg}$. 
Now, every $x \in \widehat{\QuadraticAlg}$ 
has a unique expression 
$x = c_0 + c_1U + c_2V + c_3UV$  
with $c_i\in \F_2\llbracket U^2,V^2\rrbracket$.  
Using $VU = UV + U^2$, we then get 
$\Trace(x) \coloneqq x + x^\dagger = c_3U^2$. 
Direct multiplication, using $(UV)^2 = U^2V^2 + U^2UV$, 
gives the identity 
$\Norm(x) = c_0^2 + c_1^2U^2 + c_2^2V^2 + c_3^2U^2V^2 + (c_1c_2+c_0c_3)U^2$. 
%
This is central, and $x^\dagger = x + \Trace(x)$ 
implies \eqref{eq:df-quadratic-identity}.  
Centrality also gives
$(xy)(xy)^\dagger=xyy^\dagger x^\dagger  
= \Norm(y)xx^\dagger$, 
proving \eqref{eq:df-norm-multiplicative} and, for units,
conjugation invariance. 
If $y\in F^r$, then
\[
\Norm(x+y) - \Norm(x) 
= xy^\dagger + yx^\dagger + yy^\dagger \in F^r. 
\]
This proves compatibility with the finite truncations.
\end{proof}


\begin{theorem}\label{thm:df-sharp} 
For $2\le f<\infty$, we have $\Threshold(\DyadicGroup_f)=2^{f+1}$. 
\end{theorem}
\begin{proof}
%
First, we will use Theorem \ref{thm:A_n-formal_graded_general} to show that 
$\Threshold(\DyadicGroup_f) \le 2^{f+1}$. 
Then we use Theorem \ref{thm:A_n-formal_graded_Koszul_general} 
to show $A_n$-formality for all $3 \le n < 2^{f+1}$. 
Assume there is an isomorphism 
$\GroupTrunc{\DyadicGroup_f}{2^{f+1}} \xto{\cong} \QuadraticAlg^{(2^{f+1})}$ 
which induces the canonical identification.  
We lift the images of $x,y$ to units $A,B\in\widehat{\QuadraticAlg}$. 
Their linear terms satisfy $A = 1+ U + F^2$ and 
$B = 1 + V + F^2$. 
The group relation in \eqref{eq:df-action} 
implies 
\[
BAB^{-1}\equiv A^{-1-2^f}\pmod{F^{2^{f+1}+1}}.
\]
We write  $C \coloneqq AB- BA$ and $E = A + A^{-1-2^{f}}$. 
From the group relation,
we get 
$C \equiv EB$ and $[A^2,B]\equiv E^2B$ modulo $F^{2^{f+1}+1}$. 
On the other hand, \eqref{eq:df-quadratic-identity} gives
$[A^2,B] = \Trace(A)C$, 
since the trace and norm are central. 
Thus
\begin{equation}\label{eq:df-cancellation}
(E + \Trace(A))C \equiv 0 \pmod{F^{2^{f+1}+1}}.
\end{equation}
The leading term of $C$ is $[U,V]=U^2$. 
Multiplication by $U^2$ is injective on the graded algebra, 
since the $U^iV^j$ form a basis. 
If $E+\Trace(A)$ had a first nonzero term of degree less than $2^{f+1}-1$, 
its product with $C$ would therefore have a nonzero first term of degree less
than $2^{f+1}+1$, 
contradicting \eqref{eq:df-cancellation}.  
We conclude that
$E + \Trace(A)\in F^{2^{f+1}-1}$. 
Multiplying by $A$ and using
\eqref{eq:df-quadratic-identity} once more then gives
$A^{-2^{f}}+\Norm(A)\in F^{2^{f+1}-1}$. 
Since $A = 1 + U + F^2$ and $2^{f}$ is a power of two, 
it follows that
\begin{equation}\label{eq:df-norm-leading}
 \Norm(A) = 1 + U^{2^{f}} + F^{2^{f}+1}, 
\end{equation}
where we use $2^{f+1}-1\ge 2^{f}+1$, 
so that the degree-$2^{f}$ term is not affected by terms in $F^{2^{f+1}-1}$.    
Taking norms in the group relation, using
Lemma \ref{lem:df-norm}, also gives
\begin{equation}\label{eq:df-norm-A}
\Norm(A)^{2^{f}+2} \equiv 1 \pmod{F^{2^{f+1}+1}}.
\end{equation}
However, $1+2^{f-1}$ is odd because $f\ge2$. 
Centrality and
\eqref{eq:df-norm-leading} therefore imply
\[
\Norm(A)^{2^{f}+2} = \bigl(\Norm(A)^2\bigr)^{1+2^{f-1}}  \equiv1+U^{2^{f+1}}\pmod{F^{2^{f+1}+1}},
\]
contradicting \eqref{eq:df-norm-A}.   
Thus, $\DyadicGroup_f$ is not $A_{2^{f+1}}$-formal.  
%

Now we show that we can construct 
an isomorphism 
$\GroupTrunc{\DyadicGroup_f}{2^{f+1}-1} \xto{\cong} \QuadraticAlg^{(2^{f+1}-1)}$ 
which induces the canonical identification.  
To do so, we construct units $A,B\in\widehat{\QuadraticAlg}$ 
with linear terms $A = 1+ U + F^2$ and $B = 1 + V + F^2$, 
and such that  the group relation in \eqref{eq:df-action} holds, 
i.e., such that 
\begin{equation}\label{eq:df-positive-target}
BAB^{-1}\equiv A^{-1-2^f}\pmod{F^{2^{f+1}}}.
\end{equation}
If we can find such $A$ and $B$, 
then we can define a continuous
group homomorphism and an augmented filtered algebra map
\[
\Phi_{2^{f+1}} \colon  \GroupAlg_{\DyadicGroup_f}/\AugIdeal_{\DyadicGroup_f}^{2^{f+1}}
       \longrightarrow\QuadraticAlg/\QuadraticAlg_{\ge 2^{f+1}}
\]
by sending $x$ to $A$ and $y$ to $B$. 
The linear terms of $A,B$ are $1+U,1+V$, so its degree-one
map is canonical. 
By Lemma \ref{lemma:quadratic_comparison}, 
$\Phi_{2^{f+1}}$ is an isomorphism, 
and Theorem \ref{thm:A_n-formal_graded_Koszul_general}  
implies  $A_{2^{f+1}-1}$-formality.

To construct $A$ and $B$ with the above properties, 
we start with 
$B_0=1+V$ and $A_0=1+UB_0^{-1}$. 
As in Proposition \ref{prop:inversion}, the quadratic relation
gives $B_0A_0B_0^{-1}=A_0^{-1}$ exactly. 
Moreover, 
\[
z \coloneqq A_0+A_0^{-1} = \frac{U^2}{1+V^2}
\]
is central. 
Hence $A_0^{-2}=zA_0^{-1}+1$. 
Repeatedly squaring this identity proves
\begin{equation}\label{eq:df-power-identity}
 A_0^{-2^f}=z^{2^f-1}A_0^{-1}
                 +\sum_{j=1}^{f}z^{2^f-2^j}. 
\end{equation} 
We define the central unit 
$R(z) \coloneqq \sum_{j=1}^{f}z^{2^{f-1}-2^{j-1}}$ in $\widehat{\QuadraticAlg}$. 
Its constant term is one. 
Since $1+2^{f-1}$ is odd, there is a 
unique $c\in1+z \F_2\llbracket z\rrbracket$ satisfying
$c^{1+2^{f-1}} = R(z)$.  
Existence and uniqueness can be checked coefficient by
coefficient: the next coefficient of $c$ appears with
coefficient $1+2^{f-1} = 1$ in $\F_2$, 
while all other contributions
use previously determined coefficients. 
Consequently
\begin{equation}\label{eq:df-central-correction}
c^{2^f+2} = R(z)^2 = \sum_{j=1}^{f}z^{2^f-2^j},
~ \text{and} ~  c=1+F^2.
\end{equation}
We set $A_1 \coloneqq cA_0$ and, for units $A,B$, we write
$E(A,B) \coloneqq BAB^{-1}+A^{-1-2^f}$. 
Equations \eqref{eq:df-power-identity} and
\eqref{eq:df-central-correction} give
\begin{align}
 E(A_1,B_0)   & = c^{-2^f-1}A_0^{-1}\bigl( c^{2^f+2} + A_0^{-2^f}\bigr)\notag \\
  & = c^{-2^f-1}z^{2^f-1}A_0^{-2}  \equiv U^{2^{f+1}-2}\pmod{F^{2^{f+1}}}.    \label{eq:df-first-error}
\end{align}
For the last congruence, we use 
$c = 1+F^2$, 
$A_0^{-2}=1+F^2$,
and $z^{2^f-1} = U^{2^{f+1}-2}+F^{2^{f+1}}$.
We write 
$K \coloneqq U^{2^{f+1}-4}V$, 
$L \coloneqq U^{2^{f+1}-3}V$, 
and we set 
$B_1 \coloneqq (1+K)B_0$.  
We note that 
$A_0^{-1}\equiv1+U+UV+U^2$ modulo $F^3$.   
Since $U^{2^{f+1}-4}$ is central, direct commutation gives
$[K,cA_0^{-1}] \equiv U^{2^{f+1}-2}+U^{2^{f+1}-2}V$ 
modulo $F^{2^{f+1}}$.  
Conjugation by $1+K$ changes the first term of
$E(A_1,B_0)$ by this commutator. 
All terms involving a further factor of $K$ have degree at least $2^{f+2} - 5 \ge 2^{f+1}$. 
Thus \eqref{eq:df-first-error} becomes
\begin{equation}\label{eq:df-second-error}
 E(A_1,B_1)\equiv U^{2^{f+1}-2}V\pmod{F^{2^{f+1}}}.
\end{equation}
Finally, we set 
$A \coloneqq A_1+L$ and $B \coloneqq B_1+L$.  
%
Now we check that $A$ and $B$ satisfy \eqref{eq:df-positive-target}, 
i.e., $E(A,B) \equiv 0$ modulo $F^{2^{f+1}}$.  
%
%
We write $A=1+X$ and $B=1+Y$. 
The formal expression $E(1+X,1+Y)$ has no terms
of degree zero or one, and its quadratic term is
$X^2+XY+YX$. 
Since $L$ has degree $2^{f+1}-2$, terms of degree at least
three in this expression cannot change modulo $F^{2^{f+1}}$ 
when $L$ is added to both $X$ and $Y$. 
Using the linear terms $U,V$ in the quadratic part, the change is 
$[U,L]+[V,L]+[U,L] = [V,L]$.
The identities $[V,U] = U^2$ and $[V,XY] = [V,X]Y + X[V,Y]$ 
give 
\[
[V,U^m] = \sum_{i=0}^{m-1}U^i [V,U]U^{m-1-i} = \sum_{i=0}^{m-1}U^{m+1} 
= \overline{m} U^{m+1}  
\] 
where $\overline{m}$ denotes the image of $m$ in $\F_2$. 
Hence, since $L=U^{2^{f+1}-3}V$ and since $2^{f+1}-3$ is odd, 
we get 
\[
[V,L] = [V, U^{2^{f+1}-3}]V + U^{2^{f+1}-3}[V,V] = U^{2^{f+1}-2}V.
\] 
This cancels \eqref{eq:df-second-error}, establishing \eqref{eq:df-positive-target}.
\end{proof}


\section{$A_n$-formality for elementary type pro-$p$ groups}\label{sec:An_formality_ETp} 

%
In this section, we prove the recursive formula of Theorem \ref{thm:et-complete-intro}. 
We use without mentioning the fact that 
$\Hb(G,\Fp)$  is Koszul when $G$ is elementary type by \cite[Theorem A]{MPQT}.  
We will now compute $b(G)$ for all elementary type pro-$p$ groups. 
In the previous sections, we computed $b(G)$ for Demushkin building blocks. 
By the construction of the class $\ET_p$, 
it remains to consider free groups,  
the effect of taking free products,  
and the effect of taking semidirect products.  
%

\subsection{Retractions and free products}

We let $p$ be an arbitrary prime number. 

\begin{defn}
Let $G_0$ and $G$ be pro-$p$ groups. 
Assume there are continuous homomorphisms
$G_0 \xrightarrow{i} G\xrightarrow{r} G_0$ 
with $r \circ i = \id_{G_0}$. 
Then we say that $G_0$ is a {\em retract} of $G$. 
\end{defn}


\begin{lemma}\label{lem:retract}
Let $G_0$ and $G$ be elementary type pro-$p$ groups 
such that  $G_0$ is a retract of $G$. 
If $G$ is $A_n$-formal, then $G_0$ is $A_n$-formal. 
Thus, $\Threshold(G) \le \Threshold(G_0)$.
\end{lemma}
\begin{proof}
Since $G$ is $A_n$-formal, 
there is an isomorphism  
$\Phi_G \colon \GroupTrunc{G}{n}\to\DualTrunc{G}{n}$ 
inducing the canonical identification 
by Theorem \ref{thm:A_n-formal_graded_Koszul_general}. 
Inflation $r^\bullet \colon \Hb(G_0,\Fp) \to \Hb(G,\Fp)$ induces, 
by quadratic duality, a graded algebra map
$\rho \colon \QuadraticAlg_G\to\QuadraticAlg_{G_0}$.  
We consider
\[
 \Psi \colon \GroupTrunc{G_0}{n}\xrightarrow{\GroupAlg(i)}\GroupTrunc{G}{n}
 \xrightarrow{\Phi_G}\DualTrunc{G}{n}
 \xrightarrow{\rho}\DualTrunc{G_0}{n}.
\]
This is an augmented filtered algebra map. 
Its degree-one map is the canonical identification 
since, for $x\in G_0$ and $\lambda\in H^1(G_0,\Fp)$,  
\[
\bigl(\rho\Phi_G \GroupAlg(i)(x-1)\bigr)(\lambda)  = (r^\bullet \lambda)(i(x)) = \lambda(ri(x)) = \lambda(x),
\]
where the first expression denotes the degree-one class.
Lemma \ref{lemma:quadratic_comparison}  implies  that $\Psi$ is an isomorphism. 
Theorem \ref{thm:A_n-formal_graded_Koszul_general} implies that $G_0$ is $A_n$-formal.   
\end{proof}


For the proof of the next result, 
we use the following notation. 
For connected graded $\Fp$-algebras $\Hb_1$ and $\Hb_2$, 
we let $\Hb_1 \sqcap \Hb_2$ 
denote the connected graded $\F_p$-algebra 
with $(\Hb_1 \sqcap \Hb_2)^i \coloneqq H_1^i \oplus H_2^i$ for $i > 0$, 
and componentwise multiplication where products of positive-degree classes from different factors vanish. 
For quadratic algebras $Q_1=T(V_1)/(R_1)$ and $Q_2=T(V_2)/(R_2)$, 
we write $Q_1 *_{\Fp} Q_2 = T(V_1 \oplus V_2)/(R_1\oplus R_2)$ 
for the free product of unital associative algebras. 


\begin{proposition}\label{prop:free}
For elementary type pro-$p$ groups $G_1,G_2$, we have 
\[ 
 \Threshold(G_1*_pG_2)=\min\{\Threshold(G_1),\Threshold(G_2)\}.
\]
\end{proposition}
\begin{proof}
We write $G = G_1*_pG_2$. 
By \cite[Theorem 4.1.4]{NSW}, 
the inclusions $G_i \to G$ induce an isomorphism of graded $\F_p$-algebras 
$\Hb(G,\F_p) \xto{\cong}  \Hb(G_1,\Fp) \sqcap \Hb(G_2,\Fp)$.  
Taking annihilators of the quadratic relation spaces implies 
$\QuadraticAlg_G = \QuadraticAlg_{G_1} *_{\Fp} \QuadraticAlg_{G_2}$. 
See also \cite[Sections 3 and 5]{MPQT}.
Now suppose both $G_1$ and $G_2$ are $A_n$-formal.  
By Theorem \ref{thm:A_n-formal_graded_Koszul_general}, 
there are isomorphisms 
$\Phi_i \colon  \GroupTrunc{G_i}{n}\longrightarrow\DualTrunc{G_i}{n}$
inducing the canonical identifications for $i=1,2$. 
Let $j_i \colon \DualTrunc{G_i}{n} \into \DualTrunc{G}{n}$ 
denote the inclusion, 
and let $\mathfrak a$ denote the augmentation ideal of
$\DualTrunc{G}{n}$.
Then we get continuous group homomorphisms 
$G_i \to 1 + \mathfrak a$, 
$g \mapsto 1 + j_i\Phi_i(g-1)$. 
Since $1 + \mathfrak a$ is a finite $p$-group, 
these homomorphisms extend to the free pro-$p$ product 
$G = G_1 *_p G_2$ 
and define a continuous homomorphism $G \to1+\mathfrak a$.
Extending to completed group algebras and then truncating
gives
$\GroupTrunc{G}{n}\longrightarrow\DualTrunc{G}{n}$ 
inducing the canonical identification in degree one. 
Lemma \ref{lemma:quadratic_comparison}   and
Theorem \ref{thm:A_n-formal_graded_Koszul_general} 
then prove that $G$ is $A_n$-formal.    
Conversely, each factor is a retract of $G$, so
Lemma \ref{lem:retract} gives necessity. 
This proves the equality  of thresholds.
\end{proof}


\subsection{Cyclotomic extensions with good image} 

We let $p$ be an arbitrary prime number. 
We will use the following notation. 

\begin{notn}\label{nton:good_units}
We write $\Uh_p \coloneqq 1+p\Zp$ when $p$ is odd 
and $\Uh_2 \coloneqq 1+4\Zp$ for $p=2$. 
Let $(G, \car)$ be a cyclotomic pair such that $\car(G) \subseteq \Uh_p$. 
Then we set $\ActionBound_\theta \coloneqq p^s$ 
if $\car(G) = 1 + p^s\Z_p$ and 
$\ActionBound_\theta \coloneqq \infty$ if $\car = 1$.  
\end{notn}


\begin{theorem}\label{thm:extension} 
Let $(G_0,\car_0) \in \ET_p$, with $\car_0(G_0) \subseteq\GoodUnits$, and
let $G = \Zp^m \rtimes_{\car_0} G_0$, $m\ge1$. 
Then
\[
\Threshold(G) = \min\{\Threshold(G_0),\ActionBound_{\car_0}\}.
\]
\end{theorem}
\begin{proof}
We write $q \coloneqq \ActionBound_{\car_0}$. 
By \cite[Proposition 5.8 and equation (5.9)]{MPQT},
\begin{align}
\Hb(G,\Fp)
&\cong
\Hb(G_0,\Fp)\otimes_{\Fp}
\Lambda_{\Fp}(\alpha_1,\ldots,\alpha_m), \nonumber \\
\QuadraticAlg_G
&\cong
\QuadraticAlg_{G_0}\otimes_{\Fp}\Fp[U_1,\ldots,U_m].
\label{eq:extension-cohomology_dual}
\end{align}
Here the first tensor product is graded, the variables $U_i$
are central, and $\alpha_i(v,g) = v_i\bmod p$.
First let $3\le n<\min\{\Threshold(G_0),q\}$. 
By Theorem \ref{thm:A_n-formal_graded_Koszul_general},
we can choose a cup-comparison
$\Phi_n^0\colon \GroupTrunc{G_0}{n} \xrightarrow{\cong} \DualTrunc{G_0}{n}$.  
Using \eqref{eq:extension-cohomology_dual}, 
we consider  $\DualTrunc{G_0}{n}$ as a subalgebra of $\DualTrunc{G}{n}$. 
We  let $\mathfrak a_n$ be the augmentation ideal of $\DualTrunc{G}{n}$.  
We define the map 
\[
\rho\colon G \to 1+\mathfrak a_n, 
~
\rho(v,g) \coloneqq \prod_{i=1}^m(1+U_i)^{v_i}\Phi_n^0(g),
\]
where we let $\Phi_n^0(g)$ denote the image of the class of $g$ in $\GroupTrunc{G_0}{n}$. 
The powers with exponents in $\Zp$ are defined in the finite
$p$-group $1+\mathfrak a_n$.
If $q<\infty$, then $q$ is a power of $p$ and $n<q$, so
$(1+U_i)^q=1+U_i^q=1$, 
and 
$(1+U_i)^{\car_0(g)}=1+U_i$. 
Since the $U_i$ are central, this shows that $\rho$ 
respects the semidirect-product multiplication. 
If $q=\infty$, the action is trivial and semidirect-product multiplication is respected as well.  
Thus $\rho$ is a continuous group homomorphism. 
Since $\mathfrak a_n^{n+1}=0$,  $\rho$ extends to an augmented filtered algebra map 
\[
\Phi_n\colon
\GroupTrunc{G}{n}\longrightarrow\DualTrunc{G}{n}. 
\]
%
Its degree-one map is canonical by the choice of $\Phi_n^0$
and the description of the classes $\alpha_i$. 
Lemma \ref{lemma:quadratic_comparison} shows that $\Phi_n$ 
is an isomorphism, and 
Theorem \ref{thm:A_n-formal_graded_Koszul_general}
therefore proves
$\Threshold(G) \ge \min\{\Threshold(G_0),q\}$.
%

Now we show that the bound is sharp. 
To do so, we observe that the projection $G\to G_0$
and its canonical section make $G_0$ a retract of $G$. 
%
%
Hence Lemma \ref{lem:retract} gives
$\Threshold(G)\le\Threshold(G_0)$. 
It remains to prove $\Threshold(G)\le q$ when $q<\infty$.
We write $u \coloneqq (1-q)^{-1}$ and
$\wD_q = \Zp\rtimes_u\Zp$, where a generator of the acting 
factor acts by multiplication by $u$. 
This is the rank-two Demushkin group with presentation
$\wD_q=\langle x,y\mid x^q[x,y]=1\rangle_{\mathrm{pro}\text{-}p}$  
since $[x,y]=x^{u^{-1}-1}=x^{-q}$. 
Thus, $\Threshold(\wD_q)=q$ by Theorem \ref{thm:alternating}.  
The logarithm identifies $\car_0(G_0)=1+q\Zp$ with $q\Zp$,
and $\log(u)/q$ is a unit. 
Hence 
$\chi \colon G_0 \to \Zp$,  
$\chi(g) \coloneqq \log\car_0(g)/\log u$,  
is a continuous epimorphism satisfying
$\car_0(g)=u^{\chi(g)}$. 
We choose $\gamma\in G_0$ with $\chi(\gamma)=1$. 
Writing $e_1$ for the first standard basis vector of $\Zp^m$,
we define
$ i\colon \wD_q\to G$ 
by 
$i(t,a)=(te_1,\gamma^a)$, 
and 
$r \colon G \to \wD_q$ 
by 
$r(v,g)=(v_1,\chi(g))$. 
The identity $\car_0(g)=u^{\chi(g)}$ shows that these are
continuous homomorphisms, and $r\circ i = \id_{\wD_q}$. 
Thus $\wD_q$ is a retract of $G$, and Lemma \ref{lem:retract}
gives  $\Threshold(G)\le\Threshold(\wD_q)=q$. 
%
\end{proof}


\begin{remark}\label{rem:abelian}
For a given elementary type pair $(G,\theta) \in \ET_p$ with $\theta(G)\subseteq\GoodUnits$, 
we can find $b(G)$, i.e., the $A_n$-formality threshold, as follows. 
Let $\AbBound(G)$ be the smallest order of a nonzero cyclic
summand in the finite torsion subgroup of $G^{\ab}$, with value
$\infty$ when that subgroup is zero. 
If $G$ arises from an  elementary type construction 
containing a Demushkin block of rank at least four, 
we have $\Threshold(G) = \min\{\AbBound(G),2p\}$.  
Otherwise, we have $ \Threshold(G) = \AbBound(G)$. 
We briefly explain this claim. 
Since $\theta(G)\subseteq\GoodUnits$, 
all intermediate orientations have image in $\GoodUnits$, 
since the final orientation restricts to those on the embedded factors and bases.  
A Demushkin pair contributes its torsion summand of order $q$ when $q>0$, 
and none when $q=0$. 
Free-product abelianisations are direct sums. 
At a cyclotomic extension, we have 
\[
(\Zp^m\rtimes_\chi K)^{\ab}\cong
\begin{cases}
K^{\ab} \oplus (\Zp/\ActionBound_\chi \Zp)^m,& \chi \ne 1,\\
K^{\ab} \oplus \Zp^m,& \chi = 1.
\end{cases}
\]
Hence $\AbBound(G)$ is the minimum of the finite  Demushkin invariants 
and the bound forced by the orientation. 
Applying Theorem \ref{thm:alternating},
Proposition \ref{prop:free}, and Theorem \ref{thm:extension} inductively 
along the elementary type construction of $G$, 
the only additional bound is $\SurfaceBound$ whenever a Demushkin pair has rank at least four. 
\end{remark}


\subsection{Extensions with nontrivial sign in characteristic two}
\label{sec:sign}

Throughout this section $p=2$. 
We now study the only extension case not covered by Theorem \ref{thm:extension}. 
\begin{definition}\label{def:sign_character}
Let $(G,\theta)\in\ET_2$, and assume
$\theta(G)\not\subseteq1+4\Ztwo$. 
The \emph{sign character} is
$\Sign \colon G \to \F_2$ 
defined by 
$\Sign(g) \coloneqq \frac{\theta(g)-1}{2} \pmod 2$.  
%
This is a nonzero continuous homomorphism, hence it defines a class in $H^1(G,\F_2)$. 
If $V=H^1(G,\F_2)^\vee$, we also write 
$\Sign(v)=v(\Sign)$ for $v\in V$. 
\end{definition}


\begin{lemma}
\label{lem:sign-normal-forms}
Let $(G,\theta) \in \ET_2$ have nonzero sign character, 
and let  $H = \Ztwo\rtimes_\theta G$. 
Let $X$ be the degree-one
generator of the $\Z_p$-coordinate. 
%
There is a presentation
\begin{equation}\label{eq:sign-dual}
\QuadraticAlg_H = \QuadraticAlg_G\langle X\rangle /\bigl([X,v]+\Sign(v)X^2:\ v\in (\QuadraticAlg_G)_1\bigr).   
\end{equation}
Moreover,
\begin{equation}\label{eq:sign-normal-forms}
 \QuadraticAlg_H=\bigoplus_{j\ge0}X^j\QuadraticAlg_G
\end{equation}
as graded vector spaces. 
There is an ordinary derivation $\partial$ of $\QuadraticAlg_G$
of degree $-1$, determined by $\partial(v)=\Sign(v)$, and
$\partial^2=0$. 
In presentation \eqref{eq:sign-dual},  
$X^2$ is central and nonzero, 
and
 %
\begin{equation}\label{eq:sign-derivation}
[X,q] = X^2\partial(q)~ \text{for} ~ q \in \QuadraticAlg_G.  
\end{equation}
\end{lemma}
\begin{proof}
We write  $V=H^1(G,\F_2)^\vee$. By
\cite[Proposition 5.8]{MPQT}, we have
$\Hb(H,\F_2) \cong \Hb(G,\F_2)[\alpha]/(\alpha^2+\Sign\alpha)$, 
with $|\alpha|=1$, 
where $\alpha$ commutes with the base classes.
Taking the annihilator of the quadratic relation space gives
\eqref{eq:sign-dual}.
Let $h_C(t)$ denote the Hilbert series of a graded algebra $C$  with integer coefficients. 
The cohomology formula gives
$h_{\Hb(H,\F_2)}(t) = (1+t)h_{\Hb(G,\F_2)}(t)$. 
Both cohomology algebras are Koszul by \cite[Theorem A]{MPQT}. 
Hence the Koszul identity $h_C(t)h_{C^!}(-t)=1$ yields 
\[
h_{\QuadraticAlg_H}(t) = \frac{1}{h_{\Hb(H,\F_2)}(-t)}
=
\frac{h_{\QuadraticAlg_G}(t)}{1-t}.
\]
The relations $vX=Xv+\Sign(v)X^2$ allow every word to be written as a
sum of terms $X^jq$ with $q\in\QuadraticAlg_G$.  
Thus multiplication induces a surjective graded linear map
\[
\F_2[X]\otimes_{\F_2}\QuadraticAlg_G \to \QuadraticAlg_H.
\]
The Hilbert-series identity shows that this map is an
isomorphism in every degree. 
This proves \eqref{eq:sign-normal-forms}. 
In particular, $X^2 \ne 0$.
We write $\QuadraticAlg_G=T(V)/(R)$.
Graded commutativity of cohomology implies that $R$ is
contained in the span of squares and commutators.
The ordinary derivation of $T(V)$ determined by
$\partial(v)=\Sign(v)$ kills these quadratic tensors,
so it descends to $\QuadraticAlg_G$.
In characteristic two, $\partial^2$ is again a derivation.
It vanishes on $V$, and hence $\partial^2=0$.
Finally, for $v\in V$, the defining relations give
$[X^2,v] = X[X,v]+[X,v]X = \Sign(v)(X^3+X^3)=0$. 
Thus, $X^2$ is central. 
Since both the commutator with $X$ and the map $q\mapsto X^2\partial(q)$ 
satisfy the ordinary  Leibniz rule and agree on $V$, 
we obtain $[X,q]=X^2\partial(q)$ 
for every $q\in\QuadraticAlg_G$.  
This proves the final assertion  \eqref{eq:sign-derivation}.
\end{proof}


\begin{lemma}
\label{lem:sign-central-obstruction}
Let $(G,\theta) \in \ET_2$ have nonzero sign character, 
and let  $H = \Ztwo\rtimes_\theta G$. 
If $H$ is $A_3$-formal, 
then there is a central  element
$a\in Z(\QuadraticAlg_G)\cap(\QuadraticAlg_G)_1$  
such that  $\Sign(a)=1$. 
\end{lemma}
\begin{proof}
We choose minimal generators $g_1,\ldots,g_d$ of $G$ with
$\Sign(g_1)=1$ and $\Sign(g_i)=0$ for $i>1$. 
Such generators can be obtained by choosing an adapted basis
of $G/\Phi(G)$ and lifting it. 
Let $v_i$ be their images under the canonical degree-one identification with
$V=(\QuadraticAlg_G)_1$. 
If $a_0$ generates the fibre, put $x=a_0-1$ and $t_i=g_i-1$.
In $\GroupAlg_H/\AugIdeal_H^4$, the action gives
\begin{equation}\label{eq:sign-cubic-relations}
 x^2+xt_1+t_1x+xt_1x=0, 
 ~ \text{and} ~ 
 [x,t_i]=0 ~ \text{for} ~ i>1.
\end{equation}
Indeed, $1+\theta(g_1)$ is divisible by four, 
so $a_0g_1a_0-g_1 = (a_0^{1+\theta(g_1)}-1)g_1\in \AugIdeal_H^4$. 
For $i>1$, $\theta(g_i)-1$ is divisible by four, and hence
$a_0g_i-g_ia_0\in \AugIdeal_H^4$. 
These statements use $(1+x)^{4\lambda}-1\in(x^4)$ for $\lambda\in\Ztwo$.
By Theorem \ref{thm:A_n-formal_graded_Koszul_general}, 
$A_3$-formality gives
a comparison with canonical linear part. 
We write the images as
$x \mapsto X+A+\text{degree three}$, 
$t_i \mapsto v_i+B_i+\text{degree three}$,  
with 
$A,B_i\in(\QuadraticAlg_H)_2$.  
Terms of degree three in these images do not affect the
relations in degree three. 
By Lemma \ref{lem:sign-normal-forms}, we can write uniquely
$ A=cX^2+Xa+a_2$ 
and $B_i=c_iX^2+Xb_i+b_{i,2}$, 
where $c,c_i\in \F_2$, $a,b_i\in V$, and
$a_2,b_{i,2}\in(\QuadraticAlg_G)_2$.  
The cubic parts of \eqref{eq:sign-cubic-relations} are
\begin{align}
 [X,A]+[X,B_1]+[A,v_1]+Xv_1X&=0,
       \label{eq:sign-cubic-negative}\\
 [X,B_i]+[A,v_i]&=0 ~ \text{for} ~  i > 1. \nonumber 
\end{align}
The coefficient of $X$ in the normal forms of these equations
is $[a,v_i]$. 
For example,
we have  $[Xa,v_i]=X[a,v_i]+\Sign(v_i)X^2a$, 
whereas $[X,A]$ and $[X,B_i]$ start in fibre degree two.  
Thus $[a,v_i]=0$ for all $i$, proving that $a$ is central.  
The coefficient of $X^2$ in
\eqref{eq:sign-cubic-negative} is
\begin{equation}\label{eq:sign-coefficient}
 \partial(a_2)+\partial(b_{1,2})+a+v_1=0.
\end{equation}
Here we use \eqref{eq:sign-derivation} and
$Xv_1X=X^2v_1+X^3$. 
Applying $\partial$ to \eqref{eq:sign-coefficient} gives
$\Sign(a)+1=0$, 
since $\partial^2=0$ and $\partial(v_1)=1$.  
This proves the assertion.
\end{proof}


\begin{lemma}
\label{lem:sign-centre-et}
Let $(G,\theta)\in\ET_2$, and  assume $\Sign\ne0$ and $G$ is noncyclic.  
Then every central element
$a\in(\QuadraticAlg_G)_1$ satisfies $\Sign(a)=0$.  
\end{lemma}
\begin{proof}
We discard trivial free-product factors in a finite elementary type construction 
and consider its last operation, 
or its initial block if no operation occurs. 
If $G=G_1*_2G_2$ with both factors nontrivial, then
$\QuadraticAlg_G = \QuadraticAlg_{G_1}*_{\F_2}\QuadraticAlg_{G_2}$. 
We write $a=a_1+a_2$ with $a_i\in(\QuadraticAlg_{G_i})_1$.  
For a nonzero $w\in(\QuadraticAlg_{G_1})_1$, the mixed
components of $[a,w]$ are $a_2w$ and $wa_2$. 
They lie in the two distinct tensor summands of degree two and cannot 
cancel with relations internal to either factor.  
Centrality forces $a_2=0$. 
Reversing the roles of the factors forces $a_1=0$.  
If the last operation is a nontrivial cyclotomic extension,
view one fibre coordinate as the final extension coordinate
$X$, with all other coordinates included in the base.
We write $a=v+\lambda X$ in degree one. 
The induced sign character vanishes on $X$, 
so
$[a,X]=\Sign(v)X^2=\Sign(a)X^2$.   
By Lemma \ref{lem:sign-normal-forms}, $X^2\ne0$.
Thus centrality implies $\Sign(a)=0$.
It remains to consider an infinite Demushkin block.
Its canonical orientation has nonzero sign, so $q=2$.
Write $\QuadraticAlg_G=T(V)/(r)$.
The quadratic relation $r$ has a nonzero square component,
so its image in $\operatorname{Sym}^2(V)$ is nonzero.
If $a\in V$ is central, then
$[a,v]\in\F_2r$ for every $v\in V$.
Since commutators have zero image in
$\operatorname{Sym}^2(V)$, this forces $[a,v]=0$
already in $T(V)$.
As $\dim V\ge2$, choosing $v$ linearly independent of
a nonzero $a$ gives a contradiction.
Thus the degree-one centre is zero.
The other initial blocks with nonzero sign are $\Ztwo$ and
$C_2$, both cyclic and excluded by the hypothesis. 
These possibilities exhaust the construction.
\end{proof}


Now we can show the remaining bounds. 

\begin{theorem}\label{thm:sign-extension}
Let $(G_0,\car_0)\in\ET_2$ have nonzero sign character and let 
$G = \Ztwo^m\rtimes_{\car_0} G_0$ with $m \ge 1$.   
Then we have the following cases: 
If $m+\GenRank(G_0)\ge3$, then $\Threshold(G)=3$.  
If $m=1$ and $G_0 \cong C_2$, then $ \Threshold(G)= \infty$. 
If $m=1$ and $G_0 \cong \Ztwo$, let $u = \car_0(\gamma)$ for a topological generator $\gamma$. 
Then $ \Threshold(G) = \infty$ if $u = -1$, 
and  $\Threshold(G) = 2^{v_2(u+1)+1}$ if $u \ne -1$.   
In particular, $G$ is $A_3$-formal if and only if it has two generators.  
\end{theorem}
\begin{proof}
By \cite[Proposition 5.8]{MPQT},  
we have 
$H^1(G,\F_2) \cong H^1(G_0,\F_2)\oplus \bigoplus_{i=1}^{m}\F_2\alpha_i$ 
with $\alpha_i \in H^1(G,\F_2)$ given by $\alpha_i(v,g) = v_i$ mod $2$. 
Hence we get 
$\GenRank(G) = m+\GenRank(G_0)$.
Suppose first that $\GenRank(G)\ge3$.  
We write 
$K \coloneqq \Ztwo^{m-1}\rtimes_{\car_0}G_0$,  
with the orientation $\car$ induced by $\car_0$.  
Then $K$ is an elementary type group with
$\GenRank(K)=\GenRank(G)-1\ge2$ and nonzero sign.
Since $G=\Ztwo\rtimes_\car K$, 
Lemmas \ref{lem:sign-central-obstruction}
and \ref{lem:sign-centre-et} imply that $G$ is not $A_3$-formal. 
Hence $\Threshold(G)=3$.
Otherwise $m=1$ and $\GenRank(G_0)=1$, so
$G_0\cong C_2$ or $G_0\cong\Ztwo$. 
In the first case, the action is inversion and
$G = \Ztwo\rtimes_{-1}C_2\cong C_2*_2C_2$. 
In the semidirect-product presentation, the involutions
$y$ and $xy$ give the two free-product generators. 
Propositions \ref{prop:inversion} and \ref{prop:free}
therefore give $\Threshold(G)=\infty$.
Now let $G_0\cong\Ztwo$ and
$u=\car_0(\gamma)\in-1+4\Ztwo$.
If $u=-1$, Proposition~\ref{prop:inversion} applies. 
Otherwise, we write $f=v_2(u+1)\ge2$ and
$\lambda \coloneqq  \log(1+2^f)/ \log(-u) \in \Ztwo^\times$. 
Both logarithms have valuation $f$, so $\lambda$ is odd.
Replacing $\gamma$ by $\gamma^\lambda$ changes the action to
$u^\lambda=-(1+2^f)$. 
Thus, $G\cong\DyadicGroup_f$ by \eqref{eq:df-action},
and Theorem \ref{thm:df-sharp} gives $\Threshold(G)=2^{f+1}$. 
The final assertion follows since $f\ge2$.
\end{proof}


\begin{example}\label{example:orientation-hypothesis}
We now demonstrate with two concrete examples 
that the orientation plays a crucial role. 
In particular, Theorem \ref{thm:sign-extension} requires an elementary type
\emph{pair}, not just a group equipped with any orientation. 
We define the pro-$2$ groups $G$ and $H$ which both 
are of the form $\Z_2^2\rtimes \Z_2$, albeit with different actions. 
Let $G_0 \coloneqq  \mathbb Z_2\rtimes_{-1}\mathbb Z_2$ 
with $\theta_0(x,m) \coloneqq (-1)^m$. 
The image of $\theta_0$ is $\{1,-1\}$. 
Thus, $\Imm(\theta_0) \subseteq 1 + 2 \Z_2$. 
However, 
since $-1 \equiv 3$ modulo $4$, $\Imm(\theta_0)$ is not contained in $1 + 4 \Z_2$. 
We define $G \coloneqq \Z_2 \rtimes_{\theta_0} G_0 \cong \Z^2_2 \rtimes_{-1}\mathbb Z_2$. 
Multiplication on $G$ is given by 
$(x,z,m)(x',z',m') = (x+(-1)^m x',\,z+(-1)^m z',\,m+m' )$, 
with orientation $\car$ defined by 
$\theta(x,z,m) = (-1)^m$. 
Then $(G, \theta)$ is in $\ET_2$. 
By Theorem \ref{thm:sign-extension}, 
$G$ is not $A_3$-formal. 
%

Now we consider 
$H_0 = \Z_2^2$ with orientation $\chi_0(z,m) = (-1)^m$. 
We define 
$H \coloneqq \Ztwo \rtimes_{\chi_0} H_0 \cong (\Ztwo\rtimes_{-1}\Ztwo) \times \Ztwo$ 
with multiplication law
$(x,z,m)(x',z',m') = (x+(-1)^m x',\,z + z',\,m+m' )$.   
We see that $G$ and $H$ are not isomorphic, 
since their abelianisations are different as 
$G^{\ab} = C^2_2 \times \Z_2$
and
$H^{\ab} = C_2 \times \Z_2^2$. 
Moreover, 
$H$ is $A_n$-formal for every finite $n \ge 3$.   
To see this directly, we note that 
the cohomology of $H$ is the tensor product of the cohomology of $\InversionGroup$
with an exterior algebra on one generator, 
and hence it is Koszul.  
We then get 
$A_H \cong A_{\InversionGroup} \wot_{\F_2} \F_2 \llbracket Z \rrbracket$ 
and 
$Q_H \cong Q_{\InversionGroup} \ot_{\F_2} \F_2 [Z]$. 
The isomorphism of the proof of Proposition \ref{prop:inversion} 
then yields an isomorphism on  every finite total-degree truncation. 
Theorem \ref{thm:A_n-formal_graded_Koszul_general} 
then yields $A_n$-formality for every $n \ge 3$. 
Since $H$ has three generators, this seems to contradict Theorem \ref{thm:sign-extension}. 
However, the pair $(\Z_2^2, \chi_0)$ is not in $\ET_2$. 
For, let $Q_{H_0} = \F_2 [X,Y]$, 
where $X$ corresponds to the second coordinate of $H_0$. 
Then $X$ is central and the sign character $\Sign$ 
satisfies $\Sign(X) =1$, 
contradicting Lemma \ref{lem:sign-centre-et} 
if the pair were elementary type. 
\end{example}

%

\section{The completed group algebra as a Hopf algebra}\label{sec:Hopf_structures}

In this section, 
we show how the completed group Hopf algebra can be 
reconstructed from  the augmented $E_2$-equivalence class of its cochains. 
Then we prove the corresponding $E_2$-nonformality result. 

\subsection{Restrictions on Hopf algebra structures}\label{subsec:Hopf_structures}

Let $p$ be a prime number and let $G$ be a pro-$p$ group. 
To keep formulas as simple as possible, we use in this section the following subcomplex of $\Cb(G,\F_p)$. 
\begin{notn}
We write $\Nb(G,\F_p)$ for the subalgebra of $\Cb(G,\F_p)$ of normalised inhomogeneous cochains, 
i.e., 
we have $\Nh^0(G,\F_p) = \F_p$ and 
$\Nh^r(G,\F_p) = \{\varphi \in \Ch^r(G,\F_p) : \varphi(g_1, \ldots, g_r) = 0 ~ \text{whenever some} ~ g_i = 1\}$.  
The differential $\delta$ and product $\cdot$ on $\Nb(G,\F_p)$ are inherited from $\Cb(G,\F_p)$. 
\end{notn}


\begin{lemma}\label{lemma:N_into_C_qiso}
The inclusion $\Nb(G,\F_p) \into \Cb(G,\F_p)$ is a quasi-isomorphism of differential graded algebras. 
In particular, for $n \ge 3$, $\Nb(G,\F_p)$ is $A_n$-formal if and only if $\Cb(G,\F_p)$ is $A_n$-formal. 
\end{lemma}
\begin{proof}
By \cite[Lemma 8.3.7 and Theorem 8.3.8]{Weibel}, 
for every open normal subgroup $U$ of $G$, 
%
the projection onto normalised chains on $G/U$ is a quasi-isomorphism.  
Dualising over $\F_p$ therefore gives a quasi-isomorphism
$\Nb(G/U,\F_p) \into \Cb(G/U,\F_p)$. 
Every continuous cochain on $G$ factors through a finite quotient. 
Since filtered colimits of vector spaces are exact, 
passage to the filtered colimit over the open normal subgroups $U$ of $G$ 
shows that
$i \colon \Nb(G,\F_p) \into \Cb(G,\F_p)$ 
is a quasi-isomorphism. 
The inclusion preserves the differential, cup-product, unit, and augmentation,
and hence is a quasi-isomorphism of  augmented differential graded algebras. 
The assertion about $A_n$-formality now follows 
since quasi-isomorphic differential graded algebras have isomorphic minimal $A_{\infty}$-models. 
\end{proof}


\begin{notn}\label{notn:reduced_bar_complex}
To simplify the notation in this section, 
we avoid suspensions and 
write the bar complex $B\Nb$ as 
$B\Nb = \oplus_{r \ge 0} (\Nb_+)^{\ot r}$ 
with the bar grading defined by 
$\deg_B(x_1 \ot \cdots \ot x_r) \coloneqq |x_1| + \cdots + |x_r| -r$. 
The summand for $r=0$ is $\F_p$ with distinguished element $1$. 
In particular, we have 
\[
(B\Nb)^0 = \oplus_{r\ge  0}(\Nh^1)^{\otimes r}.
\] 
The length-zero unit is denoted $1_B$. 
The map $sx_1 \ot \cdots \ot sx_r \mapsto (-1)^{\sum |x_i|}x_1 \ot \cdots \ot x_r$ 
defines an isomorphism of differential graded coalgebras $\oT(s\Nb_+) \xto{\cong} B\Nb$ 
from the construction of Notation \ref{notn:bar_shifted} to $B\Nb$ as defined here. 
We note that, for $x,y \in \Nh^1$, 
$x \ot y$ 
has bar degree zero, 
while $x \cdot y \in \Nh^2$ 
has bar degree one. 
We denote the coproduct on $B\Nb$ by $\Delta_B$ with 
\begin{align*} 
 \Delta_B(x_1 \ot \cdots \ot x_r) 
 = \sum_{i=0}^r  (x_1 \ot \cdots \ot x_i) \otimes (x_{i+1} \ot \cdots \ot x_r).
\end{align*}
The bar differential $b_B$ on $B\Nb$ is determined by 
$b_1(x) = - \delta x$ and $b_2 (x \ot y) = (-1)^{|x|} x \cdot y$.   
In particular, if all
$x_i$ have degree one, then
\begin{equation}\label{hopf:bar-differential-zero}
\begin{aligned}
b_B (x_1 \ot \cdots \ot x_r) 
= & -\sum_{i=1}^r x_1 \ot \cdots \ot (\delta x_i) \ot \cdots \ot x_r\\
    & -\sum_{i=1}^{r-1} x_1 \ot \cdots \ot (x_i \cdot x_{i+1}) \ot \cdots \ot x_r.  
\end{aligned}
\end{equation}
We note that we use the Koszul sign rule using the bar degree $|x_i|-1$ to insert maps into tensors. 
\end{notn}


\begin{notn}\label{notn:pointwise-product}
For continuous maps $\varphi, \psi \colon G \to \F_p$, 
we write $\varphi \odot \psi \colon G \to \F_p$ for the continuous map 
defined by the pointwise product, i.e., 
$(\varphi \odot \psi)(g) \coloneqq \varphi(g)\psi(g)$.  
\end{notn}


The reduced bar construction of an augmented differential graded algebra
is naturally a differential graded coalgebra. 
To recover the Hopf structure on the completed group algebra, we also need a multiplication
on the bar construction. 
For group cochains this multiplication is provided by the brace operations, 
which are part of an $E_2$-algebra structure which we now briefly recall, 
see for example \cite{hopf-BF} for any details. 
%
%
Let $\Sigma_r$ denote the $r$-th permutation group. 
A symmetric sequence of cochain complexes $\Mh$ is a sequence   
of cochain complexes $\Mh(r)$, for $r \ge 0$, 
such that each $\Mh(r)$ is equipped with a $\Sigma_r$-action. 
A morphism $f \colon \Mh \to \Nh$ of symmetric sequences is a collection of   
$\Sigma_r$-equivariant maps of cochain complexes $f(r) \colon \Mh(r) \to \Nh(r)$. 
An {\em operad} $\Ph$ is a symmetric sequence 
equipped with composition maps of cochain complexes  
\begin{align*}
\Ph(r) \ot \Ph(s_1) \ot \cdots \ot \Ph(s_r) \to \Ph (s_1 + \cdots + s_r), 
p \ot q_1 \ot \cdots \ot q_r \mapsto p(q_1, \ldots, q_r) 
\end{align*}
defined for $r \ge 1$, $s_1, \ldots, s_r \ge 0$, 
and a unit map $\veps \colon \F_p \to \Ph(1)$ 
satisfying natural associativity, equivariance, and unit conditions.  
%
%
For $p \in \Ph(r)$, $q\in \Ph(s)$, and $1 \le i \le r$, 
we also write $p \circ_i q \in \Ph(r+s-1)$ 
for $p(1,\ldots,1,q,1,\ldots,1)$ 
where $1 = \veps(1_{\F_p})$, and $q$ is in the $i$-th spot. 
A morphism of operads $\Ph \to \Qh$ is a morphism of symmetric sequences  
which commutes with the composition and unit maps. 
An {\em algebra} over an 
operad $\Ph$ is a cochain complex $A$ with operations
$\Ph(r)\otimes A^{\otimes r} \to A$  
%
compatible with the differentials, permutations of inputs, operadic
composition, and units. 
We regard an operad in homological degrees as a cochain operad by placing degree $d$ in degree $-d$.  

\begin{example}\label{example:Ass}
The {\em associative operad} $\Assh$ is given by $\Assh(r) = \F_p[\Sigma_r]$ with the regular $\Sigma_r$-action, 
where $\Assh(r)$ is concentrated in degree zero with zero differential. 
Compositions are given by substitution of permutation words, 
see \cite[\S 0.10--0.11]{hopf-BF}. 
Algebras over $\Assh$ are unital associative differential graded $\F_p$-algebras. 
\end{example}


\begin{example}\label{example:Com}
The {\em commutative operad} $\Comh$ is given by $\Comh (r) = \F_p\mu_r$ with trivial $\Sigma_r$-action, 
where $\mu_r$ denotes a chosen basis element of the one-dimensional $\F_p$-vector space.  
Here $\Comh(r)$ is again concentrated in degree zero with zero differential. 
Algebras over $\Comh$ are unital graded-commutative differential graded $\F_p$-algebras. 
On a unital graded-commutative differential graded $\F_p$-algebra $A$, 
$\mu_r$ acts as the degree zero map $\mu_r^A \colon A^{\ot r} \to A$ 
which sends $a_1 \ot \cdots \ot a_r$ to $a_1 \cdots a_r$. 
In particular, $\mu_2$ represents multiplication, 
$\mu_1$ acts as the identity, 
and $\mu_0$ acts as the unit map $\F_p \to A$.  
Moreover, we have $\mu_r(\mu_{s_1}, \ldots, \mu_{s_r}) = \mu_{s_1+\cdots+s_r}$. 
There is a canonical operad morphism $\Assh \to \Comh$ 
which sends $\sum_{\sigma \in \Sigma_r} a_{\sigma} \sigma$ to 
$\left(\sum_{\sigma \in \Sigma_r} a_{\sigma} \right) \mu_r$.  
\end{example}


Since we assume that all operads $\Ph$ satisfy $\Ph(0) = \F_p$ and $\Ph(1) = \F_p$, 
there is a canonical map $\Ph \to \Comh$ of operads. 
An operad $\Ph$ is called an {\em $E_{\infty}$-operad} if the map $\Ph \to \Comh$  
is a quasi-isomorphism and each $\Ph(r)^j$ is a projective $\F_p[\Sigma_r]$-module.   
%
That is, for an $E_{\infty}$-operad $\Ph$, 
we have $H^j(\Ph(r)) = 0$ for $j \ne 0$ and $H^0(\Ph(r)) = \F_p$ 
with trivial $\Sigma_r$-action on $H^0$. 
We may also think of $\Ph$ as a homotopy-theoretic replacement of $\Comh$, 
or as an algebraic structure that encodes multiplication 
which is associative and commutative up to all higher homotopies. 
By relaxing the requirement that all higher homotopies exist, 
one obtains a hierarchy of $E_n$-operads for all $n\ge 1$, 
where an  {\em $E_2$-operad} encodes multiplication 
which is associative up to all higher homotopies and homotopy-commutative. 
More precisely, an $E_2$-operad is a differential graded model 
of the chain operad of little two-dimensional cubes. 
We now recall a concrete model $\Sh_2$ for $E_2$-operads due to 
McClure--Smith \cite{MCS}, see also \cite{hopf-BF}.   
%
Then we consider the examples which are relevant for our discussion. 
%

\begin{notn}\label{notn:S2}
We write $\Sh_2$ for the suboperad of the surjection operad of McClure--Smith \cite{MCS} 
of complexity filtration two. 
For $r= 0$, $\Sh_2(0) = \F_p$ is concentrated in degree zero. 
For $r \ge 1$ and $d \ge 0$, 
$\Sh_2(r)^{-d}$ has an $\F_p$-basis consisting of 
surjections $u \colon \{1, \ldots, r+d\} \twoheadrightarrow \{1, \ldots, r\}$ 
whose words $(u(1),\ldots,u(r+d))$ 
have no adjacent equal entries and no subsequence $(a,b,a,b)$ with $a\ne b$. 
The symmetric group $\Sigma_r$ acts by relabelling, 
i.e., $\sigma\cdot(u(1),\ldots,u(r+d)) \coloneqq (\sigma(u(1)),\ldots,\sigma(u(r+d)))$.  
The differential is a signed sum of deletions, 
and compositions are signed sums of substitutions. 
For the full formulas and the complexity filtration, 
we refer to \cite[\S 1.2 and 1.6]{hopf-BF} where $\Sh_2 = F_2\Xh$, 
and here we adopt the sign conventions of \cite{hopf-BF}. 
By \cite[Theorem 3.5]{MCS}, $\Sh_2$ is an $E_2$-operad. 
\end{notn}


\begin{definition}\label{def:operad-insert-braces}
An {\em $\Sh_2$-algebra} is a cochain complex $A$ with compatible
operadic action maps $\Sh_2(r) \ot A^{\ot r} \to A$ defined as follows, see also \cite[\S 1--2]{GV95}.  
Concretely, $A$ has a unital associative differential graded product represented by $(1,2)$, 
and, for $q \ge 1$, multilinear brace operations
$A \ot A^{\ot q} \to A$ defined as follows. 
For $q \ge 1$, 
let $\beta_q = (1,2,1,3,1, \ldots, q+1,1) \in \Sh_2(q+1)^{-q}$. 
The corresponding brace operation is given by 
\begin{align*}
a \ot b_1 \ot \cdots \ot b_q \mapsto a \{b_1,\ldots, b_q \} \coloneqq 
\beta_q(a, b_1, \ldots, b_q)
\end{align*}
with $|a\{b_1,\ldots,b_q\}| = |a| + \sum_{j=1}^{q} |b_j|-q$. 
The identity $\delta \beta_1 = (2,1) - (1,2)$ 
says that the first brace provides a homotopy for graded commutativity.  
%
We note that, together with $(1,2)$ and the nullary unit, the $\beta_q$ generate $\mathcal S_2$, 
see \cite[\S 1.6.6]{hopf-BF}.
They satisfy the brace identities and the compatibility relations
with the product, differential and unit encoded by this operad. 
An {\em augmented $\Sh_2$-algebra} is an $\Sh_2$-algebra $A$ equipped 
with an $\Sh_2$-algebra morphism $A \to \F_p$, 
where $\F_p$ carries the structure induced by $\Sh_2 \to \Comh$.  
\end{definition}


\begin{example}\label{example:S2-algebra_N}
For a finite group, the normalised continuous cochains
carry the natural $\Sh_2$-action obtained from the action on
normalised simplicial cochains \cite[\S2]{hopf-BF}. 
We transport this action from the internal-Hom cochain convention
of \cite[\S 0.2 and \S 0.4]{hopf-BF} to our convention by the natural  
isomorphism
$T \colon N^{\bullet}_{\mathrm{BF}} \to \Nb$, 
$T(f) = (-1)^{m(m+1)/2}f$ 
for $f \in N^m_{\mathrm{BF}}$. 
This identifies their differential and product with our differential
$\delta$ and cup-product, respectively. 
%
For a pro-$p$ group $G$, 
the normalised cochain algebra $\Nb(G,\F_p)$ 
then inherits a natural $\Sh_2$-action obtained
from the colimit  
$\Nb(G,\F_p) = \varinjlim_{U\trianglelefteq_o G}\Nb(G/U,\F_p)$,  
%
where $U$ ranges over the open normal subgroups, and naturality makes
the operations compatible with inflation. 
The product is the cup-product and the braces are the usual cochain braces. 
In particular, for $\varphi, \psi \in \Nh^1(G,\F_p)$,
$(\varphi\{\psi\})(x) = \varphi(x) \psi(x)$, 
i.e., 
$\varphi\{\psi\} \in \Nh^1(G,\F_p)$ is the pointwise product $\varphi \odot \psi$. 
We note that $\Nb(G,\F_p)$ is an augmented $\Sh_2$-algebra, 
where the augmentation is induced by the base point. 
\end{example}


\begin{example}\label{example:S2-algebra_H}
There is an operad morphism $\pi \colon \Sh_2 \to \Comh$ 
which sends every degree-zero permutation word to $\mu_r$ and every
negative-degree operation to zero. 
Restriction along $\pi$ provides the graded-commutative algebra $\Hb(G,\F_p)$, with zero differential, 
with the structure of an $\Sh_2$-algebra. 
The product is the cup-product, and all braces with at least one inserted argument vanish. 
\end{example}

%

\begin{definition}\label{def:S2-equivalence}
An {\em augmented $E_2$-equivalence} is defined to be a  
finite zigzag of quasi-isomorphisms of augmented $\Sh_2$-algebras, 
where every map preserves the unit, augmentation, product, and brace
operations. 
\end{definition}


\begin{notn}\label{notn:brace_and_star}
Following \cite[Section 3.2, Lemmas 8 and 9]{GV95}, 
see also \cite[Theorems 1.3 and 1.4]{Young13}, 
the brace operations on normalised cochains of Example \ref{example:S2-algebra_N} 
induce a natural associative unital multiplication $\star$ on $B\Nb$ 
making it a differential graded Hopf algebra.  
%
More precisely, let $B_{\mathrm Y}\Nb$ and $\star_{\mathrm Y}$ denote
the bar construction and its multiplication in \cite[\S1]{Young13},
applied to the cochain algebra with the conventions fixed in
Example \ref{example:S2-algebra_N}. 
We transport this multiplication along the differential graded
coalgebra isomorphism
$L\colon B_{\mathrm Y}\Nb \to B\Nb$, 
$a_1\otimes\cdots\otimes a_r \mapsto (-1)^r a_1\otimes\cdots\otimes a_r$, 
where both bar constructions are written in tensor notation.  
Thus, $\star = L \circ\star_{\mathrm Y}\circ (L^{-1}\otimes L^{-1})$. 
For continuous cochains, we obtain this construction by passage to
the filtered colimit over finite quotients of $G$.   
Let $\varepsilon_B \colon (B\Nb)^0 \to \F_p$ and 
$\pr_1 \colon (B\Nb)^0 \to \Nh^1$ 
denote the canonical projections. 
%
With the bar differential from Notation \ref{notn:reduced_bar_complex}, 
the multiplication $\star$ 
satisfies $1_B \star x = x\star 1_B = x$ and, for all $ x,y\in (B\Nb)^0$, 
$\pr_1(x\star y) = \varepsilon_B (x) \pr_1(y)  + \varepsilon_B (y) \pr_1(x)  + \pr_1(x) \odot \pr_1(y)$.    
Here we use that projection onto tensor length one requires a single left input, 
and, on normalised group cochains, a degree-one cochain admits at most one brace insertion. 
In particular, for $x,y \in \Nh^1$, 
we have 
$x \star y = x \ot y + y \ot x + x \odot y$,  
where the first two terms belong to the length two summand and the pointwise product $x \odot y \in \Nh^1$ 
belongs to the length one summand. 
\end{notn}


\begin{notn} 
The {\em coordinate Hopf algebra} $\Fpg$ of $G$ is given by the vector space 
$\Fpg \coloneqq \Map_{\cont}(G,\F_p)$ of continuous maps $G \to \F_p$  
together with the operations 
$(\varphi \odot \varphi')(g) = \varphi(g) \varphi'(g)$, 
$\Delta(\varphi)(g_1,g_2) = \varphi(g_1 g_2)$, 
$\varepsilon(\varphi) = \varphi(1)$, 
$S(\varphi)(g) = \varphi(g^{-1})$. 
The coaugmentation $\eta$ is given by the inclusion of constant functions. 
\end{notn}


\begin{proposition}\label{prop:Fpg=H0_Hopf_isomorphism}
Let $p$ be a prime number and let $G$ be a pro-$p$ group. 
There is a natural isomorphism of Hopf algebras 
\begin{align*}
\Fpg \cong H^0(B(\Nb(G,\F_p))). 
\end{align*} 
\end{proposition}
\begin{proof}
We write $\Nb = \Nb(G,\F_p)$. 
%
For $\varphi \in \Nh^1 = \ker(\varepsilon) = \{ \varphi \in \Fpg : \varphi(1) = 0 \}$,  
we have $\Delta(\varphi) = 1_{\Fpg} \ot \varphi + \varphi \ot 1_{\Fpg} + \oD(\varphi)$ 
where $\oD$ is given by 
\begin{align}\label{eq:hopf-function-reduced-coproduct}
\oD(\varphi)(g,h) = \varphi(gh) - \varphi(g) - \varphi(h) = - \delta\varphi(g,h).
\end{align}  
%
We refer to $\oD$ as the reduced coproduct. 
We note that $\oD$ is conilpotent since every continuous function 
on $G$ factors through a finite quotient $G/U$ 
and the dual of its reduced iterated coproduct 
is iterated multiplication in the nilpotent augmentation ideal of $\F_p[G/U]$. 
For $r \ge 2$, we write $\oD^{r} \colon \Nh^1 \to (\Nh^1)^{\ot r}$ for the iterated reduced coproduct 
and let $\oD^1$ be the identity of $\Nh^1$. 
We then have $\oD^{s+t} = (\oD^s \ot \oD^t)\oD$. 
We now define a map $\Psi \colon \Fpg \to (B\Nb)^0 \cong \F_p \oplus \bigoplus_{r \ge 1} (\Nh^1)^{\ot r}$ 
by 
\begin{align*}
\Psi(\varphi) \coloneqq \varphi(1)1_B + \sum_{r \ge 1} \left( \oD^r(\varphi - \varphi(1)1_{\Fpg} )\right) 
\end{align*}
%
%
where the sum is finite for every $\varphi$ by the conilpotency of $\oD$. 
We now check that $\Psi$ has image in the cocycles in $(B\Nb)^0$.  
We identify $(\Nh^1)^{\ot r}$ with $\Nh^r$ via the isomorphism 
given by sending $\varphi_1 \ot \cdots \ot \varphi_r$ to 
$(g_1,\ldots,g_r) \mapsto \prod_i \varphi_i(g_i)$. 
Under this identification, the cup-product 
is $\varphi \ot \psi \mapsto ((g_1,g_2) \mapsto \varphi(g_1)\psi(g_2))$. 
An element $z$ in  $(B\Nb)^0$ can then be written as $z  = \lambda 1_B + \sum_{r \ge1} z_r$ 
with $z_r \in (\Nh^1)^{\ot r}$ and only finitely many $z_r$ are nonzero. 
Using \eqref{hopf:bar-differential-zero} and
\eqref{eq:hopf-function-reduced-coproduct}, 
the cocycle condition  
requires $z_2 = \oD(z_1)$ 
and $z_3 = (\oD \ot \One)(z_2) = (\One \ot \oD)(z_2)$ 
where the last two expressions agree by coassociativity. 
Continuing to use \eqref{hopf:bar-differential-zero} and
\eqref{eq:hopf-function-reduced-coproduct} 
and using $\oD^{s+t} = (\oD^s \ot \oD^t)\oD$, 
we get that $z$ is a cocycle if and only if 
$z_r = \oD^r(z_1)$ for all $r$. 
Thus, a degree zero cocycle is completely determined by its scalar component $\lambda$ 
and its length one component $z_1$. 
This implies 
$z = \lambda 1_{B} + \sum_{r \ge1} \oD^r(z_1)$, 
and, by definition of $\Psi$, $z$ is a cocycle in $(B\Nb)^0$ 
if and only if 
$z = \Psi( \lambda 1_{\Fpg} + z_1)$. 
Since $B\Nb$ has no cochains in negative degrees, 
this shows that $\Psi \colon \Fpg \to \Zh^0(B\Nb) = H^0(B\Nb)$ is an isomorphism of vector spaces. 
Deconcatenation and coassociativity show that $\Psi$ is a morphism of coalgebras. 
It remains to check multiplication. 
For $\varphi, \psi \in \Nh^1$, 
we have 
$\pr_1(\Psi(\varphi) \star \Psi(\psi)) = \varphi \odot \psi = \pr_1(\Psi(\varphi \odot \psi))$   
by Notation \ref{notn:brace_and_star}. 
Moreover, both $\Psi(\varphi \odot \psi)$ and $\Psi(\varphi) \star \Psi(\psi)$ 
are degree zero cocycles with scalar component zero and length one component equal to $\varphi \odot \psi$. 
Since these components uniquely determine a cocycle, this shows 
$\Psi(\varphi \odot \psi) = \Psi(\varphi) \star \Psi(\psi)$. 
Using the unit identities and bilinearity, 
we then get 
$\Psi(\varphi  \odot \psi) = \Psi(\varphi) \star \Psi(\psi)$ 
for all $\varphi, \psi \in \Fpg$.   
This shows that $\Psi$ is an isomorphism of Hopf algebras. 
Compatibility with pullbacks along continuous group homomorphisms 
follows from the formula defining $\Psi$. 
\end{proof}


We will now study the consequences of Proposition \ref{prop:Fpg=H0_Hopf_isomorphism}. 
%

\begin{notn}
We consider $\FpG$ with its usual Hopf structure with $\Delta (g) = g \otimes g$. 
\end{notn}


\begin{lemma}\label{lemma:dual_Hopf_group_algebras}
We have an isomorphism $(\Fpg)^\vee \cong \FpG$ 
of complete  Hopf algebras. 
\end{lemma}
\begin{proof}
For every finite quotient $G/U$, the evaluation pairing identifies
$\Map(G/U,\F_p)^\vee$ with $\F_p[G/U]$ as Hopf algebras, see \cite[Example 4.4]{AW}. 
Passing to the inverse limit gives the asserted isomorphism 
\[
(\Fpg)^\vee \cong \left(\varinjlim_{U \trianglelefteq_o G} \Map_{\cont}(G/U,\F_p) \right)^\vee 
\cong \varprojlim_{U \trianglelefteq_o G} \F_p [G/U] 
\cong \FpG. 
\]
Here the dual is equipped with the inverse-limit topology, 
and coproducts take values in completed tensor products. 
\end{proof}


We recall that a {\em group-like element} in a Hopf algebra is a nonzero element $x$ such that 
$\Delta(x) = x\ot x$. 
The group-like elements form a group with inverse given by the antipode. 
A {\em primitive element} is an element $x$ which satisfies 
$\Delta(x) = x \ot 1 + 1 \ot x$.

\begin{lemma}\label{lemma:grouplike_and_primitives}
The group of group-like elements in $\FpG$ is exactly $G$,  
and $\FpG$ has no nonzero primitive elements. 
\end{lemma}
\begin{proof}
For a finite group $P$, we write $a = \sum_{g \in P} a_g g \in \F_p[P]$. 
Then $\Delta(a)$ is a combination of diagonal tensors $g \ot g$. 
Thus, $\Delta(a) = a \ot a$ implies $a_ga_h = 0$ for $g \ne h$. 
Together with $\veps(a) = 1$ 
this means that exactly one coefficient is nonzero and it equals $1$. 
This shows that the group-like elements in $\Fp[P]$ are given by $P$. 
Now, if $\Delta(a) = a \ot 1 + 1 \ot a$ instead, 
comparing coefficients at $g \ot 1$ for $g \ne 1$ implies $a_g = 0$, 
and comparing coefficients at $1 \ot 1$ gives $a_1 = 2a_1$ 
and hence $a_1=0$. 
This shows that $\Fp[P]$ has no nonzero primitive elements. 
Writing $G = \varprojlim_{U} G/U$ as an inverse limit of finite groups, 
proves the assertions for $G$. 
\end{proof}


\begin{theorem}\label{thm:E2_equivalence_determines_groups}
Let $G_1$ and $G_2$ be pro-$p$ groups. 
Assume that  $\Nb(G_1,\F_p)$ and $\Nb(G_2,\F_p)$ are equivalent as augmented $E_2$-algebras. 
Then $G_1$ and $G_2$ are isomorphic as topological groups. 
\end{theorem}
\begin{proof}
An augmented $E_2$-equivalence between $\Nb(G_1,\F_p)$ and $\Nb(G_2,\F_p)$ 
is represented by a zigzag of quasi-isomorphisms. 
Since, filtering by tensor length, the successive quotients are tensor powers of the shifted augmentation ideal, 
it follows by induction on the filtration and passage to the filtered colimit 
that the reduced bar construction preserves quasi-isomorphisms over $\F_p$. 
Applying the bar construction 
would therefore induce a zigzag of quasi-isomorphisms of differential graded Hopf algebras, 
and therefore an isomorphism of Hopf algebras $H^0(B\Nb(G_1,\F_p)) \cong H^0(B\Nb(G_2,\F_p))$, 
see \cite[Lemmas 8 and 9]{GV95} and \cite[Theorem 1.4]{Young13}. 
By Proposition \ref{prop:Fpg=H0_Hopf_isomorphism}, 
the resulting isomorphism identifies the coordinate
Hopf algebras $\F_p(G_1)$ and $\F_p(G_2)$.  
Dualising and applying Lemma \ref{lemma:dual_Hopf_group_algebras} 
gives an isomorphism
$\FpGtw \cong \FpGo$  
of complete Hopf algebras. 
This is a homeomorphism for the inverse-limit topologies. 
By Lemma \ref{lemma:grouplike_and_primitives}, 
this isomorphism restricts to an isomorphism of the groups of group-like elements, 
namely $G_2$ and $G_1$. 
The topology induced on these subgroups agrees with their original profinite topology. 
Hence $G_1$ and $G_2$ are isomorphic as topological groups.  
\end{proof}


\begin{remark}\label{rem:Mandell}
We recall that Mandell's Theorem \cite[Main Theorem]{Mandell} 
identifies connected, nilpotent, $p$-complete
spaces of finite $p$-type with a full subcategory of the homotopy
category of $E_\infty$-algebras over $\overline{\F}_p$. 
%
For a finite $p$-group $G$, the space $BG$ satisfies these hypotheses, 
see for example the Postnikov-tower criterion immediately after the Main Theorem in \cite[page 44]{Mandell}.   
The coefficient field, however, is essential for full faithfulness. 
In characteristic $p$, \cite[Theorem A.1(ii)]{Mandell} requires
surjectivity of $1-\Phi$, where $\Phi(a)=a^p$ is the Frobenius. 
This holds over $\overline{\F}_p$ but fails over $\F_p$.  
For $\F_p$ instead, Mandell shows in \cite[Theorem A.2]{Mandell} 
$\Hom_{\operatorname{Ho}(E_\infty\text{-}\F_p
\text{-}\mathrm{Alg})}
\bigl(\Cb(X,\F_p), \Cb(Y,\F_p)\bigr)  \cong [Y,LX]$,   
for spaces $X,Y$ satisfying the same hypotheses, where
$LX=\operatorname{Map}(S^1,X)$ is the free loop space and
$[Y,LX]$ denotes unbased homotopy classes.   
Theorem \ref{thm:E2_equivalence_determines_groups}  
establishes a different reconstruction statement:
the augmented $E_2$-equivalence class of the continuous cochain algebra
$\Nb(G,\F_p)$ determines an arbitrary pro-$p$ group $G$  up to topological isomorphism. 
Indeed, degree-zero bar cohomology recovers the coordinate Hopf algebra $\F_p(G)$;   
its topological dual is $\FpG$, whose group-like elements recover $G$. 
Thus only the augmented $E_2$-structure over $\F_p$ is needed  
for this group-reconstruction problem. 
Moreover, Theorem \ref{thm:E2_equivalence_determines_groups}  
only shows recovery of objects, and does not claim full faithfulness on morphisms. 
%
Finally, for infinite pro-$p$ groups, $\Nb(G,\F_p)$ uses continuous cochains, rather than
ordinary cochains on the classifying space of the underlying discrete group. 
\end{remark}


\subsection{Obstruction to simplifying the coproduct}\label{subsec:obstruction_coproduct}

We will now show that Proposition \ref{prop:Fpg=H0_Hopf_isomorphism} 
leads to an obstruction to simplifying the coproduct on $\FpG$. 
%


\begin{notn}\label{notn:Hopf_BH}
We write $\Hb = \Hb(G,\F_p)$. 
We consider $\Hb$ as a differential graded algebra with trivial differential. 
We then form the reduced bar complex $B\Hb$ as in Notation \ref{notn:reduced_bar_complex}.
As in Example \ref{example:S2-algebra_H}, we set all positive brace operations equal to zero. 
By \cite{GV95}, 
we then obtain a multiplication $\star_H$ on $B\Hb$  making it a differential graded Hopf algebra. 
In fact, the multiplication $\star_H$ is the shuffle product, 
which we now recall. 
For homogeneous $a_i,b_j\in \Hb_+$, we set
$(z_1,\ldots,z_{r+s})=(a_1,\ldots,a_r,b_1,\ldots,b_s)$. 
The shuffle product $\star_H \colon B\Hb \ot B\Hb\to B\Hb$ is defined by 
$(a_1 \ot \cdots \ot a_r)\star_H 
(b_1 \ot \cdots \ot b_s) 
= \sum_{\sigma\in\operatorname{Sh}(r,s)} 
\varepsilon(\sigma;z) z_{\sigma^{-1}(1)}\ot \cdots \ot z_{\sigma^{-1}(r+s)}$.  
Here $\operatorname{Sh}(r,s)$ consists of the permutations satisfying
$\sigma(1)<\cdots<\sigma(r)$ and $\sigma(r+1)<\cdots<\sigma(r+s)$.  
The sign $\varepsilon(\sigma;z)$ is the Koszul sign computed using
the bar degrees $|z_i|-1$, 
i.e., each interchange of letters $a$ and $b$ contributes $(-1)^{(|a|-1)(|b|-1)}$.  
The empty tensor is the unit. 
In particular, 
$a \star_H b = a\ot b+(-1)^{(|a|-1)(|b|-1)}b\ot a$. 
%
Thus all shuffle signs are positive when the letters have
cohomological degree one. 
When $\Hb$ has vanishing positive braces, 
the brace-induced bar product reduces to this sum of interleavings;
see \cite[Section 3.2, Lemma 8]{GV95}.
\end{notn}


From now on, we consider $B\Nb$ and $B\Hb$ with the structures of  
differential graded Hopf algebras of Notations \ref{notn:brace_and_star} and \ref{notn:Hopf_BH}, respectively. 

\begin{proposition}\label{prop:coproduct_obstruction}
Let $p$ be a prime number and let $G$ be a pro-$p$ group with $G \ne \{1\}$.  
Then $H^0(B\Nb)$ and $H^0(B\Hb)$ are not isomorphic as $\F_p$-algebras. 
In particular, they are not isomorphic as Hopf algebras.  
\end{proposition}
\begin{proof}
Since we assume $G \ne \{1\}$, 
$G$ has a nontrivial finite $p$-group quotient 
and hence $H^1(G,\F_p) \ne \{0\}$. 
Let $0 \ne x \in H^1(G,\F_p)$. 
Then $x$ defines an element in $B\Hb$ of bar degree zero. 
Since the differential $\delta_H$ on $\Hb$ is trivial, 
$x$ is a cocycle in $B\Hb$ 
as $b_{1,\Hb}(x) = - \delta x = 0$.   
The class of $x$ in $H^0(B\Hb)$ is nonzero since there are no degree zero coboundaries. 
Since $x$ has bar degree zero, all shuffle signs are positive 
and shuffle multiplication $\star_H$ gives 
$x^{\star_H p} = x \star_H \cdots \star_H x = p! x^{\ot p} = 0$ 
since we work over $\F_p$. 
Hence $H^0(B\Hb)$ contains a  nonzero nilpotent element. 
On the other hand, 
by Proposition \ref{prop:Fpg=H0_Hopf_isomorphism}, 
we have an isomorphism of Hopf algebras 
$H^0(B\Nb) \cong \Map_{\cont}(G,\F_p)$ 
with pointwise multiplication on $\Map_{\cont}(G,\F_p)$. 
For every function $\varphi \colon G \to \F_p$, 
we have $\varphi^p = \varphi$. 
Thus, $\Map_{\cont}(G,\F_p)$  has no nonzero nilpotent elements. 
This shows that  
$H^0(B\Nb)$ and $H^0(B\Hb)$ are not isomorphic as $\F_p$-algebras. 
\end{proof}



We now prove a consequence of the obstruction given by Proposition \ref{prop:coproduct_obstruction} 
for the comparison of $\Nb(G,\F_p)$ and $\Hb(G,\F_p)$ as $E_2$-algebras. 

\begin{cor}\label{cor:coproduct_obstruction}
Let $p$ be a prime number and let $G$ be a pro-$p$ group with $G \ne \{1\}$.  
Then $\Nb(G,\F_p)$ is not equivalent as augmented $E_2$-algebras 
to $\Hb(G,\F_p)$ with the structure obtained from its graded commutative product 
and trivial positive brace operations. 
\end{cor}
\begin{proof}
As explained in the proof of Theorem \ref{thm:E2_equivalence_determines_groups}, 
an augmented $E_2$-equivalence between $\Nb(G,\F_p)$ and $\Hb(G,\F_p)$ 
is represented by a zigzag of quasi-isomorphisms 
which would induce a zigzag of quasi-isomorphisms of differential graded Hopf algebras, 
and therefore an isomorphism of Hopf algebras $H^0(B\Nb) \cong H^0(B\Hb)$. 
%
By Proposition \ref{prop:coproduct_obstruction}, such an isomorphism does not exist. 
\end{proof}


\begin{remark}
For nontrivial finite $2$-groups, this nonformality also follows
from the obstruction described in \cite[Remark 5.13]{Horel_E2}. 
Indeed a nonzero class $x\in H^1(BG,\F_2)$ satisfies
$\operatorname{Sq}^{|x|-1}(x)=\operatorname{Sq}^0(x)=x$, 
whereas the corresponding operation vanishes for the 
$E_2$-structure induced by the commutative operad. 
Our proof applies uniformly to all nontrivial pro-$p$ groups
and all primes $p$.
\end{remark}


\begin{example}\label{example:C2_E2_obstruction}
To illustrate the statements of Proposition \ref{prop:coproduct_obstruction} 
and  Corollary \ref{cor:coproduct_obstruction}, we consider a simple example. 
Let $C_2$ denote the group with two elements. 
The normalised cochain complex $\Nb = \Nb(C_2,\F_2)$ is then 
isomorphic, as a differential graded associative algebra, to $\F_2[t]$ with $|t|=1$ and trivial differential. 
Indeed, each $\Nh^i$ is one-dimensional, the differential vanishes in $\Nb$, and 
powers of $t$ generate $\Nb$. 
In particular,  $\Nb$ is $A_{\infty}$-formal, see also Example \ref{example:finite_Demushkin_is_A3_formal}. 
Nevertheless, 
its brace structure is nontrivial, since 
$t\{t\}(g) = t(g)^2 = t(g)$. 
Hence the star product on $B\Nb$ is $t \star_{B\Nb} t = t \ot t + t \ot t + t \{t\} = t$. 
Thus, $\Nb$ is not $E_2$-equivalent to $\F_2[t]$ with trivial positive braces 
and hence the shuffle product on $B\Hb$. 
For $H^0$ of the bar complexes, the difference is that 
$H^0(B\Nb(C_2,\F_2)) \cong \Map(C_2,\F_2)$ 
with pointwise multiplication and hence 
$H^0(B\Nb(C_2,\F_2)) \cong \F_2[u]/(u^2 - u)$ 
whereas 
$H^0(B\Hb(C_2,\F_2)) \cong \F_2[v]/(v^2)$ 
where $v = [t] \in H^0(B\Hb)$ and $v^2 = [t \star_H t]=0$. 
%
\end{example}



\section{Obstruction at finite stage and elementary type groups}\label{subsec:obstruction_coproduct_Zp_finite}

Let $G$ be a pro-$p$ group.  
Proposition \ref{prop:coproduct_obstruction} provides a global obstruction 
for the compatibility of coproducts. 
We will now see how this obstruction is already visible 
at a finite stage. 
This requires some preparation. 

\begin{remark}\label{rem:no_Hopf_ideal}
In general, a power $I_G^n$, for $n \ge 2$, need not be a Hopf ideal in $\FpG$. 
For example, for $p\ge 5$, let $G= \Z_p$.  
Let $g$ be a topological generator of $G$. 
We write $Z = g-1$, $Z_1 = Z \ot 1$ and $Z_2 = 1 \ot Z$. 
Since $g = 1+Z$ is a group-like element, 
we have $\Delta(Z) = Z_1 + Z_2 + Z_1Z_2$. 
Since $\Delta$ is an algebra map, 
we have $\Delta(Z^4) = (Z_1 + Z_2 + Z_1Z_2)^4$. 
Its terms of total degree four are exactly those of $(Z_1+Z_2)^4$, i.e., 
$Z_1^4 + 4 Z_1^3Z_2 + 6 Z^2_1Z_2^2 + 4Z_1Z_2^3 + Z_2^4$. 
%
%
However, the ordinary tensor product of quotients is 
$(\FpG/I^4) \ot (\FpG/I^4) \cong \F_p \llbracket Z_1,Z_2 \rrbracket/(Z_1^4,Z_2^4)$ 
where every monomial survives whenever each exponent is less than four. 
In particular, $4Z_1^3 Z_2 \ne 0$, where we use that $4 \ne 0$ in $\F_p$ when $p \ge 5$. 
Now let $q \colon \F_p\llbracket \Z_p \rrbracket \to \Fp\llbracket \Z_p \rrbracket/I^4$ be the quotient map. 
Then we have shown that $(q \ot q)(\Delta(Z^4)) \ne 0$, 
whereas $q(Z^4)= 0$. 
This shows that the coproduct does not descend to the quotient  $\Fp\llbracket \Z_p \rrbracket/I^4$. 
\end{remark}


We recall that a profinite bialgebra 
is a profinite augmented algebra $A$ 
equipped with a coassociative and counital coproduct 
$\Delta \colon A \to A \wot A$ 
which is a continuous map of profinite augmented algebras. 

\begin{definition}\label{def:total_augmentation_filtration}
Let $A$ be a profinite augmented $\F_p$-algebra with augmentation ideal $I_A$. 
We let $\wot$ denote the completed tensor product for the profinite topology. 
We write $I_A^r$ for the $r$-th power of the ideal, 
and we let $I_A^{[r]} = \overline{I_A^r}$ denote the closure in $A$. 
We set $I_A^{[0]} = A$. 
We write 
$F^m(A^{\wot r}) \coloneqq \overline{\sum I_A^{[i_1]}\wot \cdots  \wot I_A^{[i_r]}}$, 
where the sum is over all $r$-tuples $(i_1,\ldots, i_r)$ 
such that $i_1 + \cdots + i_r \ge m$. 
We refer to the resulting filtration as the {\em total augmentation filtration}. 
Now let $A$ be a profinite bialgebra. 
We write $\Delta_{\le n} \colon A/I_A^{[n+1]} \to (A \wot A)/F^{n+1}$ 
for the map induced by the coproduct 
and refer to $\Delta_{\le n}$ as the {\em coproduct through degree $n$}. 
%
%
We note $\Delta_{\le n} $ is well-defined since 
$\Delta(I_A)\subseteq
I_A \wot A + A \wot I_A$, 
and multiplicativity and continuity give
$\Delta(I_A^{[r]})\subseteq F^r$. 
Let $A$ and $A'$ be profinite bialgebras. 
For $n \ge 1$, we say that $A$ and $A'$ 
{\em have a coproduct-comparison through degree $n$} 
if there is a continuous morphism 
$\phi_n \colon A/I_A^{[n+1]} \to A'/I_{A'}^{[n+1]}$ 
of augmented algebras 
which is an augmented filtered isomorphism 
and which is compatible  with $\Delta_{\le n}$ and  $\Delta'_{\le n}$, 
i.e., $\Delta'_{\le n} \circ \phi_n = \phi^{(2)}_n \circ \Delta_{\le n}$ 
where $\phi^{(2)}_n \colon (A \wot A)/F^{n+1} \to (A' \wot A')/{F'}^{n+1}$ 
is the map induced by $\phi_n \wot \phi_n$. 
We note that $\phi^{(2)}_n$ is well-defined since 
changing a representative by an element of $I_A^{[n+1]}$ 
changes its tensor products only by terms killed by the total truncation. 
\end{definition}


\begin{remark}\label{rem:no_Hopf_ideal_revised}
We note that the issue of the example $A = A_{\Zp} = \Fp \llbracket \Z_p \rrbracket$ of Remark \ref{rem:no_Hopf_ideal}   
is fixed by the construction of Definition \ref{def:total_augmentation_filtration}. 
For we have $(A \wot A)/F^4 \cong \F_p[Z_1,Z_2]/(Z_1,Z_2)^4$, 
and every monomial of total degree at least four, 
including $Z_1^3Z_2$, $Z^2_1Z_2^2$, and $Z_1Z_2^3$, 
vanishes. 
Thus, $\Delta(I^4) \subseteq F^4$, and there is a well-defined map 
$\Delta_{\le 3} \colon A/I^4 \to (A \wot A)/F^4$. 
\end{remark}


For later purposes, we record the following lemma. 
Let $A$ be a profinite augmented bialgebra over $\F_p$ with augmentation ideal $I_A$. 
Let $1\le n<p$. 
We define $\exp_{\le n}$ by 
$\exp_{\le n}(x)=\sum_{j=0}^n\frac{x^j}{j!}$, 
and 
$\log_{\le n}$ by $\log_{\le n}(1+x)=\sum_{j=1}^n(-1)^{j+1}\frac{x^j}{j}$. 
%


\begin{lemma}\label{lem:log}
Let $1\le n<p$. 
Then the maps $\exp_{\le n} \colon I_A/I_A^{[n+1]}  \to 1+ I_A/I_A^{[n+1]}$ 
and  $\log_{\le n} \colon 1 + I_A/I_A^{[n+1]} \to I_A/I_A^{[n+1]}$  
are mutually inverse. 
Moreover, they send elements which are primitive modulo $F^{n+1}$
to elements which are group-like modulo $F^{n+1}$ 
and vice versa.   
\end{lemma}

\begin{proof}
All denominators occurring through degree $n$ are invertible in $\F_p$. 
The usual identities for exponential and logarithm therefore hold
after truncation, since their coefficients through degree $n$  are defined over $\Z_{(p)}$. 
If $x$ is primitive modulo $F^{n+1}$, 
the elements $x\otimes1$ and $1\otimes x$ commute, 
and hence
\[
\Delta(\exp_{\le n}(x)) \equiv \exp_{\le n}(x)\otimes\exp_{\le n}(x) \pmod{F^{n+1}}.
\]
If $u$ is group-like modulo $F^{n+1}$, then
$\Delta(u)=(u\otimes1)(1\otimes u)$ modulo $F^{n+1}$.
These two factors commute, so
\[
 \Delta(\log_{\le n}(u))
 \equiv\log_{\le n}(u)\otimes1+1\otimes\log_{\le n}(u)
 \pmod{F^{n+1}}. \qedhere 
\]
\end{proof}


\subsection{Coproduct-comparison at and above truncation level $p$}\label{subsec:comparison_above_p}  

%
For $\Hb = \Hb(G,\F_p)$, 
we write again  $R = \ker(H^1 \ot H^1 \xto{\cup} H^2)$. 
%
We write $K_0^0(\Hb) \coloneqq \F_p$, 
$K_1^1(\Hb) \coloneqq H^1$, 
and, for $r \ge 2$, 
$K^r_r(\Hb) \coloneqq \bigcap_{i=0}^{r-2} (H^1)^{\otimes i} \otimes R \otimes (H^1)^{\otimes r-i-2} \subseteq (H^1)^{\otimes r}$. 
We consider $\oplus_{r \ge 0} K_r^r(\Hb)$ as an algebra with the shuffle product. 
We write again $\Bh_G = \prod_{r\ge0}K^r_r(\Hb)^\vee$. 
We equip $\Bh_G$ with the coproduct dual to shuffle multiplication.  

\begin{lemma}\label{lemma:H0BH} 
We have an isomorphism of algebras 
$H^0(B\Hb) \cong \oplus_{r \ge 0} K_r^r(\Hb)$ 
and an isomorphism of Hopf algebras 
$H^0(B\Hb)^\vee \cong \Bh_G$. 
\end{lemma}
\begin{proof}
The degree zero cohomology $H^0(B\Hb)$ is given as follows. 
A tensor $x = x_1 \ot \cdots \ot x_r$ has bar degree $\sum_i(|x_i|-1)$. 
Since each $x_i \in \Hb_+$ has positive degree, 
the tensor $x$ has bar degree zero precisely when every $x_i$ lies in $H^1$. 
Since the (internal) differential of $\Hb$ is trivial, 
formula \ref{hopf:bar-differential-zero} shows that 
only multiplication of neighbouring elements 
contributes to the bar differential of $x$. 
%
%
For a tensor in $(H^1)^{\ot r}$, 
these multiplications land in the distinct summands 
$(H^1)^{\ot i} \ot H^2 \ot (H^1)^{\ot (r-i-2)}$. 
Thus, the tensor $x$ is a cocycle for the bar differential on $B\Hb$ 
when each neighbouring cup-product multiplication vanishes. 
In other words, for $r \ge 2$, 
$x$ must lie in $K^r_r(\Hb)$. 
Since there are no coboundaries in degree zero, 
this shows 
$H^0(B\Hb) \cong \oplus_{r \ge 0} K_r^r(\Hb)$.  
Dualising gives the isomorphism $H^0(B\Hb)^\vee \cong \Bh_G$.  
\end{proof}


\begin{lemma}\label{arb-coprod:lemma-dual-bar}
For every $m\ge1$, we have 
\begin{equation}\label{arb-coprod:eq-J-powers}
J_G^{[m]}  = \left(\bigoplus_{r<m}K^r_r(\Hb)\right)^\perp  = \prod_{r\ge m}K^r_r(\Hb)^\vee.
\end{equation} 
In particular, $J_G/J_G^{[2]}\cong H^1(G,\F_p)^\vee$.
Every $\ell\in H^1(G,\F_p)^\vee$, extended by zero on all other tensor
lengths, is primitive in $\Bh_G$. 
If $\ell\ne0$, this primitive element does not belong to $J_G^{[2]}$. 
\end{lemma}
\begin{proof}
We write $V=H^1(G,\F_p)$,  
$K_r = K_r^r(\Hb)$, 
$D_G=H^0(B\Hb)$, and 
$D_{G,+}=\bigoplus_{r\ge1}K_r^r(\Hb)$.  
For $m\ge1$, let
$\overline\Delta_D^{[m]}\colon D_G\to 
 D_{G,+}^{\otimes m}$
be the iterated deconcatenation coproduct followed by projection
onto positive length in every factor. 
For $m=1$ this is the projection onto $D_{G,+}$. 
It vanishes on all lengths less than $m$. 
On $K_r$ for $r\ge m$, its component with lengths
$(1,\ldots,1,r-m+1)$ is the injective map
$K_r \to V^{\otimes(m-1)}\otimes K_{r-m+1}$  
given by cutting the tensor after the first $m-1$ letters.
Consequently,
$\ker\overline\Delta_D^{[m]} = \bigoplus_{r<m}K_r$. 
Multiplication of $m$ elements of $J_G$ is dual to this reduced coproduct. 
Since tensor products of linear functionals separate
points of $D_{G,+}^{\otimes m}$, we obtain
$(J_G^m)^\perp=\ker\overline\Delta_D^{[m]}$.  
Taking annihilators again gives the closure of $J_G^m$ in the
profinite dual and proves \eqref{arb-coprod:eq-J-powers}.
Finally, let $u\in \Bh_G$ be supported in length one. 
Shuffle multiplication adds lengths, so $u$ vanishes on the
product of two elements of $D_{G,+}$.  
Equivalently,
$\Delta_{\Bh_G}(u)=u\otimes1+1\otimes u$.  
If its restriction to $V$ is nonzero,
\eqref{arb-coprod:eq-J-powers} shows that $u\notin J_G^{[2]}$.  
\end{proof}


\begin{notn}\label{notn:canonical_pairing}
Let $G$ be a pro-$p$ group, 
and let $A_G \coloneqq \FpG$ with augmentation ideal $I_G$ and total filtration $F$. 
We recall from Lemma \ref{lemma:canonical_identification} 
the canonical pairing $\langle -, -\rangle \colon I_G/I_G^{[2]} \times \Hom_{\cont}(G,\F_p) \to \F_p$  
defined by 
$\langle (g-1) + I_G^{[2]}, \chi \rangle = \chi(g)$. 
For $\chi \in \Hom_{\cont}(G,\F_p)$, we write $\lambda_{\chi}$ 
defined by $\lambda_{\chi}(a) = \langle a - \veps(a)1 + I_G^{[2]}, \chi \rangle$ 
for the induced functional on $A_G$. 
Let $\Delta^{[p]} \colon A_G \to A_G^{\wot p}$ denote the coproduct 
defined inductively by $\Delta^{[1]} = \id_{A_G}$, 
$\Delta^{[2]} = \Delta$, 
and $\Delta^{[r+1]} = (\Delta^{[r]} \wot \id_{A_G}) \circ \Delta$. 
In particular, since $\Delta(g) = g \ot g$, 
we have $\Delta^{[p]}(g) = g^{\ot p}$ for every $g \in G$. 
%
%
This implies $(\lambda^{\ot p}_{\chi})(\Delta^{[p]}(g)) = \chi(g)^{p} = \chi(g) = \lambda_{\chi}(g)$ 
for every $g \in G$, where we use $\chi^p = \chi$ as $\chi$ takes values in $\F_p$. 
By linearity, continuity and density of $\F_p[G]$ in $A_G$, 
we then get 
\begin{align}\label{eq:lambda_chi_a}
(\lambda^{\ot p}_{\chi})(\Delta^{[p]}(a)) =  \lambda_{\chi}(a) ~
\text{for every} a \in A_G.  
\end{align}
\end{notn}


\begin{lemma}\label{lemma:pro_p_primitive_mod_I2}
Let $a \in I_G$ such that $\Delta(a) \equiv a \ot 1 + 1 \ot a$ modulo $F^{p+1}$. 
Then $a \in I_G^{[2]}$. 
\end{lemma}
\begin{proof}
Iterating $\Delta(a) \equiv a \ot 1 + 1 \ot a$ modulo $F^{p+1}(A_G \wot A_G)$ 
gives 
\[
\Delta_G^{[p]}(a)  \equiv \sum_{j=1}^p 1^{\otimes(j-1)}\otimes a\otimes1^{\otimes(p-j)} 
\pmod{F^{p+1}(A_G^{\wot p})}. 
\]
The linear map $\lambda_\chi^{\otimes p}$ vanishes on every 
summand $1^{\otimes(j-1)}\otimes a\otimes1^{\otimes(p-j)}$ 
since $\lambda_\chi(1)=0$.  
Since $\lambda_\chi$ vanishes on $I_G^{[2]}$, 
$\lambda_\chi^{\otimes p}$ vanishes on $F^{p+1}(A_G^{\wot p})$ as well.  
For, among $p$ nonnegative  filtration indices with sum $p+1$, 
at least one is at least two. 
Continuity extends this vanishing to the closed total filtration. 
Equation \eqref{eq:lambda_chi_a} now implies
$\lambda_\chi(a)=0$ for every $\chi$. 
Since the family of linear maps $\lambda_\chi$ separates points of $I_G/I_G^{[2]}$, 
we get $a \in I_G^{[2]}$. 
\end{proof}


\begin{theorem}\label{thm:no_comparison_beyond_p}
Let $G$ be a nontrivial pro-$p$ group. 
Let $n \ge p$. 
Then the complete bialgebras $A_G$ and $\Bh_G$ have no coproduct-comparison through degree $n$  
in the sense of Definition \ref{def:total_augmentation_filtration}. 
\end{theorem}
\begin{proof}
Since the existence of a coproduct-comparison through degree $n$  
implies the existence of a coproduct-comparison through degree $n-1$, 
it suffices to consider the case $n=p$.   
Since $G\ne1$, $G$ has a nontrivial finite $p$-group quotient, 
and that quotient admits an epimorphism onto $C_p$. 
Hence $H^1(G,\F_p)$ is nonzero. 
We choose a nonzero $\ell \in H^1(G,\F_p)^\vee$, 
and extend it by zero 
to $u \in \Bh_G$. 
By Lemma \ref{arb-coprod:lemma-dual-bar}, the element $u$ is
primitive and $u \notin J_G^{[2]}$.
If a coproduct-comparison $\phi_p$ existed, 
we can lift the class $\phi_p^{-1}(u+J_G^{[p+1]})$ 
to an element $a\in I_G$. 
Since $\phi_p$ is a filtered isomorphism,
we get $a\notin I_G^{[2]}$. 
Compatibility with coproducts implies
$\Delta(a) \equiv a \ot 1 + 1 \ot a$ modulo $F^{p+1}$, 
contradicting Lemma \ref{lemma:pro_p_primitive_mod_I2}. 
\end{proof}


\begin{remark}
The nontriviality assumption is necessary 
since, for $G=1$,  both algebras $A_G$ and $\Bh_G$ are $\F_p$, 
and there is a comparison in every degree.
\end{remark}


\begin{remark}\label{rem:coproduct_obstruction_primitive}
Assume $G \ne 1$. 
We also obtain another argument for why  $H^0(B\Nb)$ and $H^0(B\Hb)$ are not isomorphic as Hopf algebras 
by considering their respective primitive elements. 
%
%
By Proposition \ref{prop:Fpg=H0_Hopf_isomorphism} 
and Lemma \ref{lemma:dual_Hopf_group_algebras}, 
we have an isomorphism of Hopf algebras $(H^0(B\Nb))^\vee \cong \FpG$. 
By Lemma \ref{lemma:grouplike_and_primitives}, 
there are no nonzero primitive elements in $\FpG$. 
However, 
when $G$ is nontrivial, 
then $(H^0(B\Hb))^\vee \cong \Bh_G$ has nonzero primitive elements 
by Lemma \ref{arb-coprod:lemma-dual-bar}. 
Hence there cannot be an isomorphism of Hopf algebras between 
$H^0(B\Nb)$ and $H^0(B\Hb)$. 
\end{remark}

%

\subsection{Coproduct-comparison below truncation level $p$}\label{subsec:comparison_below_p}  

We now show that, for $n<p$, there exists a comparison of coproducts 
for elementary type pro-$p$ groups. 
%
%
We extend the terminology of Definition \ref{def:total_augmentation_filtration} 
to pro-$p$ groups as follows. 

\begin{definition}\label{def:coproduct-comparison}
Let $n \ge 1$ be an integer, and let $G$ be a pro-$p$ group. 
We say that $G$ {\em has a coproduct-comparison through degree $n$} 
if there is a continuous isomorphism of augmented filtered algebras 
\[
A_G/I_G^{[n+1]}  \xto{\;\cong\;}  \Bh_G/J_G^{[n+1]}
 \]
which is compatible with coproducts through degree $n$, 
and which induces the canonical identification 
$c_G \colon I_G/I_G^{[2]}  \xto{\cong} H^1(G,\mathbb F_p)^\vee \cong J_G/J_G^{[2]}$. 
\end{definition}


\begin{remark}\label{rem:cup-coproduct-comparison}
Let $G$ be a pro-$p$ group 
such that $\Hb(G,\F_p)$ is quadratic. 
Let $n \ge 3$, 
and assume that $G$ has a coproduct-comparison through degree $n$. 
Forgetting compatibility with the coproduct gives a cup-comparison through degree $n$ 
as in Definition \ref{def:cup-comparison}. 
If $\Hb(G,\F_p)$ is in addition Koszul, 
then this also implies that $G$ is $A_n$-formal 
by Theorem \ref{thm:A_n-formal_graded_Koszul_general}. 
However, Theorems \ref{thm:no_comparison_beyond_p} and  \ref{thm:et-hopf-cutoff} 
show that the existence of a coproduct-comparison through degree $n$ 
is a strictly stronger property than 
the existence of a cup-comparison. 
\end{remark}


Let $G$ be a finitely generated pro-$p$ group. 
For $\Hb = \Hb(G,\F_p)$, we write $V= H^1$.  
Let $Q_G = T(V^\vee)/(R^{\perp})$. 
If $\Hb$ is quadratic, then $Q_G = \Hb(G,\F_p)^!$. 
However, we do not need to assume  that $\Hb$ is quadratic here. 
The coproduct $\Delta$ on $T(V^\vee)$ is determined by 
$\Delta(y) = y \ot 1 + 1 \ot y$ for $y \in V^\vee$ 
and extended multiplicatively. 


\begin{lemma}\label{lemma:Q_primitives}
The ideal $(R^{\perp}) \subseteq T(V^\vee)$ is a Hopf ideal. 
In particular, the coproduct $\Delta$ on $T(V^\vee)$ induces a coproduct $\Delta_{Q_G}$ on $Q_G$, 
and every nonzero element in $V^\vee$ yields a nonzero primitive element.  
\end{lemma}
\begin{proof}
Since $\Hb$ is graded commutative, $R^{\perp}$ consists of linear combinations of commutators 
when $p$ is odd, and of commutators and squares when $p=2$.   
These are primitive quadratic tensors, so the ideal $(R^{\perp})$ 
is a Hopf ideal in $T(V^\vee)$. 
\end{proof}


\begin{notn}\label{notn:B_G}
We write $\wQ_G \coloneqq \prod_{j \ge 0} (Q_G)_j$ and consider $\wQ_G$ as a complete Hopf algebra 
with the coproduct induced by $T((H^1(G,\F_p)^\vee))$ following Lemma \ref{lemma:Q_primitives}. 
\end{notn}


\begin{lemma}\label{lemma:wQ_and_H0BH} 
Let $G$ be a finitely generated pro-$p$ group. 
Then we have an isomorphism of Hopf algebras 
$\Bh_G \cong \wQ_G$. 
Under this isomorphism, we have $J_G^m = \prod_{r \ge m} (Q_G)_r$. 
\end{lemma}
\begin{proof}
By Lemma \ref{lemma:H0BH}, we have 
$H^0(B\Hb) \cong \oplus_{r \ge 0} K_r^r(\Hb)$. 
Now we dualise. 
Since $H^1$ is finite-dimensional, 
the annihilator of the intersection defining $K_r^r(\Hb)$ 
is the sum of the corresponding annihilators, 
and we get an isomorphism of complete Hopf algebras 
$\Bh_G \cong \wQ_G$, 
under which the shuffle product dualises to the coproduct $\Delta_{Q_G}$.  
The assertion on $J^m_G$ follows from the fact that 
$Q_G$ is generated by the finite-dimensional space $(Q_G)_1= (H^1)^\vee$. 
\end{proof}


Our next goal is to prove the following theorem. 

\begin{theorem}
\label{thm:et-hopf-cutoff}
Let $p$ be a prime and let $G$ be a nontrivial elementary
type pro-$p$ group, and $n \ge 1$ be an integer.  
Then $G$ has a coproduct-comparison through degree $n$  if and only if $n<p$.
\end{theorem}

\begin{remark} 
Again, the nontriviality assumption is necessary 
since, for $G=1$,  both algebras $A_G$ and $\Bh_G$ are $\F_p$, and there is
a comparison in every degree.
\end{remark}


\begin{remark}\label{rem:p=2_for_et_Hopf_cutoff}
For $p=2$, Theorem \ref{thm:et-hopf-cutoff} claims that $G$ has a coproduct-comparison through degree $n$  if and only if $n=1$. 
Since $G$ is nontrivial, 
Theorem \ref{thm:no_comparison_beyond_p} excludes a coproduct-comparison through degree $n$ 
for every $n\ge 2$.  
Hence, the only remaining case to check is $n=1$. 
The canonical pairing and Lemma \ref{arb-coprod:lemma-dual-bar} give 
\[
A_G/I_G^2 \cong \mathbb F_2\oplus H^1(G,\mathbb F_2)^\vee 
 \cong \mathcal B_G/J_G^2,
\]
where the positive summands have square zero. 
Modulo total augmentation degree two, the coproduct of every augmentation-ideal element $v$ is 
$v\otimes1+1\otimes v$.  
Hence this canonical algebra isomorphism is compatible with the coproducts.
Thus, to prove  Theorem \ref{thm:et-hopf-cutoff} 
it suffices to consider odd primes $p$. 
\end{remark}


%
We provide the proof of Theorem \ref{thm:et-hopf-cutoff}  
in Section \ref{subsec:proof_of_thm:et-hopf-cutoff}. 
We will use the following notation and results.  

\begin{notn}
Let $W$ be a finite-dimensional vector space. 
We consider $T(W)$ with the coproduct $\Delta$ 
such that $\Delta(1) = 1 \ot 1$ and $\Delta(w) = w \ot 1 + 1 \ot w$. 
Thus, every generator is primitive. 
Then $T(W)$ is a Hopf algebra with multiplication $\mu$ given by concatenation. 
We have 
\[
\Delta(w_1 \cdots w_r) = \prod_{i=1}^r (w_i \ot 1 + 1 \ot w_i) 
= \sum_{E \subseteq \{1,\ldots, r\}}  w_E \ot w_{E^c},
\] 
where $E^c$ denotes the complement 
and, for $E = \{i_1 < \cdots < i_s \}$, $w_E = w_{i_1} \cdots w_{i_s}$ and $w_{\emptyset} =1$. 
The counit $\veps$ sends $1$ to $1$ and every nonempty word to zero. 
The antipode map $S$ on $T(W)$ is the linear map determined by 
$S(1) = 1$ and $S(w_1 \cdots w_r) = (-1)^r w_r \cdots w_1$, 
i.e., it reverses the order and multiplies by $(-1)^r$. 
Let $\eta \colon \F_p \to T(W)$ be the linear map sending a scalar $\lambda$ to $\lambda 1$. 
%
%
We then  have the antipode identities  
\begin{align*}
\mu (S \ot \id) \Delta = \mu(\id \ot S) \Delta = \eta \veps.  
\end{align*}
We use Sweedler's notation
$\Delta(w) = \sum w_{(1)}\otimes w_{(2)}$, 
where the symbols $w_{(1)},w_{(2)}$ represent the factors in the
summands of the coproduct, not two fixed elements. 
The left antipode identity then becomes 
\begin{equation}\label{eq:antipode-identity}
 \sum S(w_{(1)})w_{(2)}=\varepsilon(w)\,1.
\end{equation}
We write $T_r(W) = W^{\ot r}$ for the weight-$r$ part. 
We note that the coproduct $\Delta$ preserves the total weight 
since $\Delta(T_r(W)) \subseteq \oplus_{i+j=r} T_i(W) \ot T_j(W)$. 
We write $[u,v] = uv-vu$ for the commutator. 
\end{notn}

We recall that a {\em Lie polynomial} in elements of $W$ 
is a finite linear combination of elements of $W$ and their iterated Lie brackets. 
More  precisely, Lie polynomials form the smallest $\F_p$-linear subspace $L(W) \subseteq T(W)$ 
which contains $W$ and is closed under the bracket $[-,-]$. 
This is the free Lie algebra on $W$ inside $T(W)$. 
%
%
We note that a Lie polynomial in primitive generators is again primitive. 
Indeed, if $u$ and $v$ are primitive, then $\Delta([u,v]) = [\Delta(u),\Delta(v)] = [u,v] \ot 1 + 1 \ot [u,v]$.  
We now show a partial converse of this observation. 

\begin{lemma}\label{lem:dynkin}
Let $1\le m<p$. 
Every homogeneous primitive element $t \in T_m(W)$ is a Lie polynomial in $W$. 
If $m\ge2$ and $z_1,\ldots,z_d$ is a basis of $W$, then 
$t = \sum_{j=1}^d[z_j,p_j]$ 
for homogeneous Lie polynomials $p_j$ of weight $m-1$.  
\end{lemma}

\begin{proof}
Let $\ww \colon T(W)\to T(W)$ be the linear map, 
determined by 
$\ww(1)=0$ and $\ww(z)= r\,z$ 
for $z \in T_r(W)$. 
Since weights add under multiplication, 
$\ww$ is a derivation, i.e., 
$\ww(uv) = \ww(u) v + u \ww(v)$.  
%
We define the linear map
\begin{align*}
D \coloneqq \mu(S \otimes \ww)\Delta \colon T(W) \to  T(W). 
\end{align*}
%
We first prove the formula
\begin{equation}\label{eq:dynkin-word}
D(z_1\cdots z_r) = [\cdots[[z_1,z_2],z_3],\ldots,z_r]. 
\end{equation}
Indeed $D(z)=z$ for $z\in W$. 
For a positive-length word $w$ and $z\in W$, 
we use $S(z)=-z$ and  $\ww(uv) = \ww(u) v + u \ww(v)$ to obtain 
\begin{align*}
D(wz) = -z D(w) + D(w)z +
\left(\sum S(w_{(1)})w_{(2)}\right)z  
= [D(w),z].
\end{align*}
The final sum is $\varepsilon(w)=0$ by the antipode identity \eqref{eq:antipode-identity}. 
This proves \eqref{eq:dynkin-word} by induction.
We now apply the word formula to the homogeneous primitive element $t$.  
Since $\Delta(t) = t \ot 1 + 1 \ot t$ and $\ww(t) = mt$, we get 
$D(t) = S(t) \ww(1) + S(1) \ww(t) = mt$.  
The assumption $1\le m<p$ makes $m$ invertible in $\F_p$. 
Thus, $t = m^{-1}D(t)$ is a Lie polynomial by \eqref{eq:dynkin-word}. 
%
This proves the first assertion. 
For the second assertion, assume $m\ge2$ and let 
$z_1,\ldots,z_d$ be the chosen basis of $W$. 
%
We can then write $t$ as 
$t = \sum_{j=1}^d t_jz_j$ with $t_j\in T_{m-1}(W)$. 
Since $D(t_jz_j) = [D(t_j),z_j]$, we get 
$t = \frac1m D(t) = \frac1m \sum_{j=1}^d[D(t_j),z_j]
  = \sum_{j=1}^d  \left[z_j,-\frac1mD(t_j)\right]$.  
Thus we can take $p_j=-m^{-1}D(t_j)$. 
By \eqref{eq:dynkin-word}, each $p_j$ is a homogeneous Lie polynomial of weight $m-1$.  
\end{proof}


\begin{notn}\label{notn:truncated_primitive}
We write $T_{\le n}(W) \coloneqq T(W)/T_{\ge n+1}(W)$. 
We call an element in $T_{\le n}(W)$ {\em primitive} if 
$\Delta(w) \equiv w \ot 1 + 1 \ot w \pmod{F^{n+1}}$.  
In particular, every homogeneous component of such an element, in a degree at most $n$, is primitive in $T(W)$.  
\end{notn}


\begin{lemma}\label{lem:normalise}
Assume that $W$ has the basis $X_1,Y_1,\ldots,X_g,Y_g$. 
We set $z \coloneqq \sum_{i=1}^g[X_i,Y_i]$. 
Let  $2\le n<p$. 
Assume that  
$w = z + w_3 + \cdots + w_n \in T_{\le n}(W)$,  
with $w_r\in T_r(W)$, 
is primitive in the sense of Notation \ref{notn:truncated_primitive}.  
Then there is an augmented filtered algebra automorphism $\Phi$ of $T_{\le n}(W)$ such that
$\Phi(w) = z$, $\gr_1(\Phi) = \id_W$,  
and $\Phi$ is compatible with the coproduct up to degree $n$.
\end{lemma}
\begin{proof}
Let $\ttt$ be the augmentation ideal of $T_{\le n}(W)$.  
Thus $\ttt^r$ consists of the terms of weights at least $r$, 
and $\ttt^{n+1}=0$.  
We construct, for $2\le s \le n$, 
augmented filtered algebra automorphisms $\Phi_s$ and elements
$w^{(s)}$ with the following properties:
\begin{align*}
w^{(s)} = \Phi_s(w), ~
w^{(s)} - z \in \ttt^{s+1}, ~ 
\gr_1(\Phi_s)=\id_W. 
\end{align*}
In addition, $\Phi_s$ preserves the coproduct up to degree $n$, 
so $w^{(s)}$ remains primitive up to  degree $n$.  
We set $\Phi_2 = \id$ and $w^{(2)} = w$. 
The hypotheses on $w$ give all the required properties for $s=2$. 
If $n=2$, this already proves the lemma.
For the induction step, let $3\le m\le n$ and suppose
$\Phi_{m-1}$ and $w^{(m-1)}$ have been constructed.  
We write $w^{(m-1)}  =\Phi_{m-1}(w)  = z + t_m + h_m$, 
with $t_m\in T_m(W)$ and $h_m \in \ttt^{m+1}$.  
Since $w^{(m-1)}$ is primitive through degree $n$
and the coproduct preserves total weight, 
its weight-$m$ component $t_m$ is primitive in $T(W)$. 
As $m\le n<p$, Lemma \ref{lem:dynkin} gives homogeneous  
Lie polynomials $A_{i,m},B_{i,m}$ of weight $m-1$ such that
\begin{equation*} 
t_m=\sum_{i=1}^g \bigl([X_i,A_{i,m}]+[Y_i,B_{i,m}]\bigr).
\end{equation*}
We define an endomorphism $\alpha_m$ of $T_{\le n}(W)$ by 
$\alpha_m(X_i) \coloneqq X_i+B_{i,m}$ 
and 
$\alpha_m(Y_i) \coloneqq Y_i-A_{i,m}$. 
Since the images of the generators lie in $\ttt$,  
these assignments define an augmented filtered endomorphism of $T_{\le n}(W)$.  
Since $\alpha_m$ adds a Lie polynomial of weight $m-1$ to the letter of weight one, 
we get,  for $f \in T_r(W)$ with $r\ge1$, 
\begin{equation}\label{eq:coordinate-weight-estimate}
 \alpha_m(f)-f \in \ttt^{r+m-2}.  
\end{equation}
Since $m - 2 \ge 1$, 
$\alpha_m$ induces the identity on the associated graded vector space of the finite weight filtration.  
It is therefore invertible, with a filtered inverse. 
Every generator image is primitive, since the corrections are Lie polynomials. 
Compatibility with the coproduct on generators thus extends multiplicatively, 
so $\alpha_m$   preserves the coproduct through degree $n$.
%
%
We now verify that $\alpha_m$ removes exactly the next unwanted weight.  
The effect of $\alpha_m$ on the quadratic term is 
\begin{align*}
\alpha_m(z)  = \sum_i[X_i+B_{i,m},Y_i-A_{i,m}] 
 = z - t_m - \sum_i[B_{i,m},A_{i,m}].  
\end{align*}
The last sum lies in $\ttt^{2m-2}$, and 
\eqref{eq:coordinate-weight-estimate} gives 
$\alpha_m(t_m) - t_m \in \ttt^{2m-2}$.  
Also $\alpha_m(h_m) \in \ttt^{m+1}$ since  $\alpha_m$ is filtered. 
As $2m-2\ge m+1$, we obtain
\begin{align*}
\alpha_m(w^{(m-1)}) - z  = \bigl(\alpha_m(t_m)-t_m\bigr)+\alpha_m(h_m) - \sum_i[B_{i,m},A_{i,m}]  
\in \ttt^{m+1}. 
\end{align*}
We now define 
$\Phi_m \coloneqq \alpha_m \circ \Phi_{m-1}$ and 
$w^{(m)} \coloneqq \alpha_m(w^{(m-1)})=\Phi_m(w)$.   
Our calculation proves $w^{(m)} - z \in \ttt^{m+1}$. 
%
The map $\Phi_m$ is again an augmented filtered automorphism, 
has identity degree-one map, and preserves the coproduct up to degree $n$. 
Thus $w^{(m)}$ is primitive up to degree $n$. 
This completes  the induction.  
%
%
After the last step,
$w^{(n)} - z \in \ttt^{n+1}=0$.  
Hence
$\Phi = \Phi_n = \alpha_n \circ \cdots \circ \alpha_3$  
satisfies $\Phi(w) = w^{(n)} = z$,  
and has all the required properties.
\end{proof}


\subsubsection{Demushkin groups at odd primes}

Now we can prove the first key case of Theorem \ref{thm:et-hopf-cutoff} for odd primes.  

\begin{theorem}\label{thm:demushkin}
Let $p$ be an odd prime. 
Let $G$ be a finitely generated Demushkin pro-$p$ group, and let $n\ge 1$ be an integer.  
Then $G$ has a coproduct-comparison through degree $n$  if and only if $n<p$.
\end{theorem}

\begin{proof}
Since $G$ is nontrivial, 
Theorem \ref{thm:no_comparison_beyond_p} excludes a coproduct-comparison through degree $n$ 
for every $n\ge p$. 
For the positive assertion, 
it suffices to construct the comparison for $n = p-1$, since
restriction then gives every smaller truncation. 
By \cite{Demushkin}, 
$G$ can be written as $G  = F/ \overline{(r)}$ 
where $F = \langle x_1,y_1,\ldots,x_g,y_g \rangle$ is the free 
pro-$p$ group on $2g$ generators 
and relation 
$r = x_1^q[x_1,y_1]\cdots[x_g,y_g]$, 
where $q=0$ or $q=p^f$ with $f\ge1$. 
Let $W$ have basis $X_1,Y_1,\ldots,X_g,Y_g$, dual to the
corresponding basis of $H^1(G,\F_p)$. 
Let $T \coloneqq T_{\le n}(W)$ and $Z \coloneqq \sum_i[X_i,Y_i]$. 
We write $\ttt$ for the augmentation ideal of $T$.  
By the quadratic-dual description in Section \ref{sec:surface}
and Lemma \ref{lemma:wQ_and_H0BH}, there is an identification
$\Bh_G/J_G^{n+1}\cong T/(Z)$  
compatible with coproducts through degree $n$, with the
generators of $W$ primitive. 
The Magnus isomorphism and Lemma \ref{lem:log} give an
augmented filtered isomorphism
\[
\psi\colon A_F/I_F^{n+1} \xto{\cong} T, ~
x_i \mapsto \exp_{\le n}(X_i),
~ 
y_i \mapsto \exp_{\le n}(Y_i).
\]
Its inverse sends $X_i$ to $\log_{\le n}(x_i)$ and $Y_i$
to $\log_{\le n}(y_i)$. 
By Lemma \ref{lem:log}, these maps preserve coproducts
through degree $n$.
We set $E \coloneqq \psi(r)$.  
If $q>0$, then
$x_1^q-1=(x_1-1)^q\in I_F^{n+1}$, since $q\ge p>n$, 
and for $q=0$, the power factor is already trivial. 
Consequently, Remark \ref{rem:Magnus_and_commutators} gives
\[
A_G/I_G^{n+1}\cong T/(E-1),
~ \text{and} ~
E-1\equiv Z\pmod{\mathfrak t^3}.
\]
Since $r$ is group-like and $\psi$ preserves coproducts
through degree $n$, the element $E$ is group-like up to that degree. 
Thus Lemma \ref{lem:log} implies that
$L \coloneqq  \log_{\le n}(E)$  
is primitive through degree $n$. 
Moreover, $L\equiv Z\pmod{\mathfrak t^3}$, 
$L=(E-1)u$, 
and
\[
u = \sum_{j=1}^n\frac{(-1)^{j+1}}{j}(E-1)^{j-1}  \in 1 + \ttt. 
\]
The element $u$ is invertible because $\ttt$ is nilpotent, 
so the two-sided ideals $(L)$ and $(E-1)$ agree.  
Lemma \ref{lem:normalise} now yields an augmented filtered  
automorphism $\Phi$ of $T$ such that $\Phi(L)=Z$, 
$\gr_1(\Phi) = \id_W$, 
and $\Phi$ preserves coproducts through degree $n$. 
It therefore induces the required comparison
\[
A_G/I_G^{n+1}
 \xrightarrow{\;\cong\;} T/(L)
 \xrightarrow{\;\overline{\Phi}\;} T/(Z)
 \xrightarrow{\;\cong\;} \mathcal B_G/J_G^{n+1}.
\]
Concretely, this map sends 
$x_i \mapsto \exp_{\le n}(\Phi(X_i))$ 
and  
$y_i \mapsto \exp_{\le n}(\Phi(Y_i))$.    
Its linear term is the canonical identification, and every
map in the composite preserves coproducts through degree $n$. 
Continuity is automatic for these finite quotients. 
Restricting this comparison gives a compatible family for all $1\le n<p$.
\end{proof}


\subsubsection{Free groups and free products} 

We let $p$ be an arbitrary prime. 
Let $1\le n < p$. 
In $\FpZ$,  recall that
$\log_{\le n}(1+Z)
  =\sum_{j=1}^n(-1)^{j+1}Z^j/j$.%
For $Z_1 = Z \ot 1$ and $Z_2 = 1 \ot Z$,  
we then have the identity 
\begin{align}\label{eq:log_identity}
\log_{\le n} ((1+Z_1)(1+Z_2)) \equiv \log_{\le n}(1+Z_1) + \log_{\le n}(1+Z_2) 
~ \text{mod}\,(Z_1,Z_2)^{n+1}.  
\end{align}


\begin{lemma}\label{lemma:hopf-free-abelian}
Let $d\geq1$ be finite and let $n\geq1$.
\begin{enumerate}[(i)]
\item If $G=F_d$ is the free pro-$p$ group on $g_1,\ldots,g_d$, then
$\FpG \cong \F_p \langle\!\langle Z_1,\ldots,Z_d\rangle\!\rangle$, 
and 
$\Bh_G\cong \F_p\langle\!\langle U_1,\ldots,U_d\rangle\!\rangle$.  
\item If $G=\Z_p^d$, with the usual generators $g_1,\ldots,g_d$, then
$\FpG \cong \F_p \llbracket Z_1,\ldots,Z_d\rrbracket$,  
and 
$\Bh_G \cong \F_p \llbracket U_1,\ldots,U_d\rrbracket$.  
\end{enumerate}
In both cases $Z_i=g_i-1$, and the coproducts are determined by
\[
 \Delta(Z_i)=Z_i\otimes1+1\otimes Z_i+Z_i\otimes Z_i,
~ \text{and} ~ 
 \Delta^0(U_i)=U_i\otimes1+1\otimes U_i.
\]
\end{lemma}

\begin{proof}
For $G = F_d$, the usual power-series description of $\FpG$ can be checked
at each finite stage. 
Let
$\Th_m = \F_p \langle Z_1,\ldots,Z_d\rangle/(Z_1,\ldots,Z_d)^{m+1}$, 
and let $\mf$ be its augmentation ideal. 
The finite group $1+\mf$ is a $p$-group. 
The universal property of $F_d$ therefore
gives a continuous homomorphism $g_i\mapsto1+Z_i$, and hence an
augmented algebra map $\FpG/I^{m+1} \to \Th_m$. 
Its inverse sends $Z_i$ to $g_i-1$. 
Passing to the inverse limit gives the description of $\FpG$ in (i). 
The same argument using commuting variables gives $\FpG$ in (ii).  
For $F_d$, we have $H^2(F_d, \F_p)=0$, 
so $R=V\otimes V$ and $R^\perp=0$. 
By iterating the K\"unneth formula for $\Z_p$, 
whose positive cohomology is concentrated in degree one, 
the continuous cohomology algebra of $\Z_p^d$ 
is $\Lambda_{\F_p}(H^1(G,\F_p))$. 
This is an exterior algebra also when $p=2$. 
Its quadratic dual is the polynomial algebra on $H^1(G,\F_p)^\vee$. 
The descriptions of $\Bh_G$ now follow from  
Lemma \ref{lemma:wQ_and_H0BH}. 
\end{proof}


\begin{proposition}\label{prop:hopf-free-abelian_comp}
Let $d\geq1$ be finite and let $n\geq1$. 
Let $G$ denote either $G=F_d$ or $G= \Z_p^d$. 
In both cases, $G$ has a coproduct-comparison through degree $n$  if and only if $n<p$.  
\end{proposition}
\begin{proof}
Since $G$ is nontrivial in both cases, 
Theorem \ref{thm:no_comparison_beyond_p} excludes a coproduct-comparison through degree $n$ 
for every $n\ge p$. 
Let $1\leq n < p$. 
We use the variables $U_i$ and $Z_i$ as in Lemma \ref{lemma:hopf-free-abelian}. 
We define
$\phi_n \colon  \Bh_G/J_G^{n+1} \to A_G/I_G^{n+1}$ 
by $\phi_n(U_i) \coloneqq  \log_{\le n}(1+Z_i)$.    
Its inverse sends $Z_i$ to $\sum_{r=1}^n U_i^r/r!$. 
These assignments define maps in the free associative case 
and preserve commutativity in  the commutative case. 
The one-variable truncated logarithm and
exponential identities show that the maps are inverse.
For each fixed $i$, the elements $Z_i\otimes1$ and $1\otimes Z_i$
commute, even in the free associative case. 
Thus the logarithm identity
\eqref{eq:log_identity} gives
\begin{align*}
 \Delta( \log_{\le n}(1+Z_i))\equiv \log_{\le n}(1+Z_i) \ot 1 + 1 \ot \log_{\le n}(1+Z_i)\pmod{F^{n+1}}.  
\end{align*}
Since coproducts are algebra maps, this proves compatibility on the whole quotient. 
\end{proof}


\begin{remark}
The restriction $d\geq1$ excludes the trivial group, for which there
is a comparison in every degree. 
In the two cases of Proposition \ref{prop:hopf-free-abelian_comp}, 
forgetting the coproduct gives an isomorphism of the complete augmented algebras
by $U_i\mapsto Z_i$. 
Thus the cutoff at $p$ is a coproduct obstruction.  
In particular, for free pro-$p$ groups the obstruction persists despite the 
fact that free groups are $A_\infty$-formal. 
%
\end{remark}


\begin{notn}
For complete augmented algebras $A_1,A_2$ with finite-dimensional
augmentation quotients, write $A_1 \wast A_2$ for the completion
of their algebraic free product over $\F_p$ with respect to the ideal
generated by their augmentation ideals. If the $A_i$ are complete
bialgebras, this completion has the coproduct determined by the
coproducts on the two factors. Its tensor products are filtered by
total augmentation degree, as before.  
\end{notn}


\begin{lemma}\label{lemma:hopf-free-product-permanence}
Let $G_1,G_2$ be finitely generated pro-$p$ groups and let
$G = G_1 *_pG_2$. 
There are natural isomorphisms of complete Hopf algebras
$A_G \cong A_{G_1}\wast  A_{G_2}$ 
and 
$\Bh_G\cong \Bh_{G_1} \wast \Bh_{G_2}$.   
More generally, suppose $B_i$ is an augmentation-adically complete
bialgebra with finite-dimensional augmentation quotients and, for a
fixed $n\geq1$, $A_{G_i}$  and $B_i$ have coproduct-comparisons through degree $n$, 
for $i=1,2$. 
Then $A_G$ and $B_1\widehat * B_2$ have a coproduct-comparison through degree $n$. 
\end{lemma}

\begin{proof}
We write  $C \coloneqq A_{G_1} \wast A_{G_2}$, with augmentation ideal $J$. 
The inclusions $G_i\to G$ induce a map $C \to A_G$. 
Conversely, each quotient $C/J^m$ is finite-dimensional and its augmentation ideal is nilpotent. 
Its group of augmentation-one units is therefore a finite $p$-group. 
The maps from $G_1,G_2$ into this group extend uniquely to $G$, 
giving compatible algebra maps $A_G\to C/J^m$. 
Passing to the inverse limit gives $A_G \to C$.  
The two composites are identities because they are identities on the
two factors. The resulting isomorphism respects coproducts since this
holds on each factor.    
As used in the proof of Proposition \ref{prop:free}, 
restriction induces an isomorphism  
$\Hb(G,\F_p) \cong \Hb(G_1, \F_p) \uoplus \Hb(G_2,\F_p)$. 
%
%
We write 
$V_i=H^1(G_i,\F_p)$ and let $R_i$ be the 
kernel of the cup product on $V_i\otimes V_i$. 
For $V=V_1\oplus V_2$,
the corresponding kernel is
$R=R_1\oplus R_2\oplus(V_1\otimes V_2)\oplus(V_2\otimes V_1)$.  
Thus, 
$R^\perp=R_1^\perp\oplus R_2^\perp$ inside
$(V_1^\vee\oplus V_2^\vee)^{\otimes2}$. 
The presentation in Lemma \ref{lemma:wQ_and_H0BH}   
and the definition of $Q_G$ provide the required relations. 
This gives the second isomorphism, including its primitive coproduct.
Finally, let $\phi_{i,n} \colon B_i/J_i^{n+1} \to A_{G_i}/I_{G_i}^{n+1}$ 
be the assumed comparisons. 
We compose the  factor maps with $A_{G_i}/I_{G_i}^{n+1} \to A_G/I_G^{n+1}$ and extend them
by the free-product property. 
This gives
$\phi_n \colon (B_1\widehat *B_2)/J^{n+1} \to A_G/I_G^{n+1}$, 
where $J$ now denotes the augmentation ideal of $B_1\widehat *B_2$. 
The inverse maps $\phi_{i,n}^{-1}$ extend in the same way and give an inverse to $\phi_n$. 
Compatibility with coproducts holds on each
factor by assumption, with values in the quotient by total
augmentation degree $n+1$. 
Since the coproducts are algebra maps and the factors generate the truncated free product, 
compatibility holds everywhere.
\end{proof}


\begin{proposition}\label{prop:hopf-free-products-cutoff}
Let $n \ge 1$. 
Let $G_1,\ldots,G_s$ be finitely many finitely generated pro-$p$
groups, at least one of which is nontrivial. 
Assume that, for each $i$ and every $1 \le r <p$, 
$G_i$ has a coproduct-comparison through degree $r$. 
Then, for $G=G_1*_p\cdots *_pG_s$,
$G$ has a coproduct-comparison through degree $n$ if and only if $n<p$.
\end{proposition}

\begin{proof}
Since $G$ is nontrivial, 
Theorem \ref{thm:no_comparison_beyond_p} excludes a coproduct-comparison through degree $n$ 
for every $n\ge p$. 
The positive assertion follows by iterating
Lemma \ref{lemma:hopf-free-product-permanence}. 
The linear term is canonical since
$H^1(G,\F_p) \cong \oplus_{i=1}^s H^1(G_i,\F_p)$. 
\end{proof}


\subsubsection{Cyclotomic extensions}

Now let $(G_0, \car_0)$ be a cyclotomic pair 
such that the pro-$p$ group $G_0$ is topologically finitely generated. 
%
%
We consider the algebra $B = \FpGz \wot \Fp \llbracket U_1, \ldots, U_m \rrbracket$ 
in which the variables  $U_i$ commute with each other and with $\FpGz$. 
We equip $B$ with the coproduct $\Delta_B$ 
which equals the usual coproduct on $\FpGz$ 
and $\Delta_B(U_i) = U_i \ot 1 + 1 \ot U_i$. 
For $m \ge 1$, let $G = \Z_p^m \rtimes_{\theta_0} G_0$. 

\begin{lemma}\label{lemma:coalgebra_G0_to_ZpmG0}
Let $n \ge 1$. 
The complete bialgebras $\FpGz \wot \Fp \llbracket U_1, \ldots, U_m \rrbracket$ 
and $\FpG$ have a coproduct-comparison through degree $n$ 
if and only if $n <p$. 
\end{lemma}
\begin{proof}
We write $A_0 = \FpGz$, $A = \FpG$, 
and $B = \FpGz \wot \Fp \llbracket U_1, \ldots, U_m \rrbracket$. 
Let $I$ denote the augmentation ideal in $A$, 
and let $J$ denote the augmentation ideal in $B$.  
Let $n \ge1 $. 
For $1 \le i \le  m$, let $e_i$ be the $i$-th standard basis vector of $\Z_p^m$, 
and let $g_i = (e_i,1) \in \Z_p^m\rtimes_{\car_0}G_0$. 
We write $Z_i = g_i - 1$ in $\FpG$. 
Since $\car_0(g) \equiv 1$ modulo $p$ for every $g \in G_0$, 
we have $gZ_ig^{-1} = (1 + Z_i)^{\car_0(g)} - 1 \equiv Z_i$ modulo $I^p$. 
Thus, for $n < p$, the $Z_i$ commute with 
$A_0$ modulo $I^{n+1}$. 
This implies that $\phi_n \colon B/J^{n+1} \to A/I^{n+1}$,   
determined by the canonical map on $A_0$ and 
$U_i \mapsto \log_{\le n}(1+Z_i)$,  
is a well-defined algebra homomorphism. 
We claim that the inverse of $\phi_n$ is given by the map 
determined by $g_i = Z_i +1 \mapsto \exp_{\le n}(U_i) = \sum_{r=0}^n \frac{U_i^r}{r!}$  
and $g \mapsto g$ for $g \in G_0$. 
Indeed, modulo $J^{n+1}$ each $\exp_{\le n}(U_i)$ is central and has order dividing $p$. 
Since $\car_0(g) \equiv 1$ modulo $p$, the map respects the semidirect product relations. 
Thus, we get a well-defined algebra homomorphism $A/I^{n+1} \to B/J^{n+1}$. 
The truncated identities for exponential and logarithm series show that the two maps are inverse. 
Finally, compatibility with coproducts holds on $A_0$ by construction 
and for each $U_i$ by the logarithm identity \eqref{eq:log_identity}. 
%
%
Now let $n=p$. 
Assume there is an isomorphism 
$\phi_p \colon B/J^{p+1} \to A/I^{p+1}$ 
which is compatible with coproducts. 
Then $\phi_p(U_1)$ would be primitive modulo $F^{p+1}$ 
since $U_1$ is primitive. 
However, the image of $\phi_p(U_1)$ in $I/I^2$ would be nonzero. 
This contradicts the assertion in Lemma \ref{lemma:pro_p_primitive_mod_I2}. 
Hence $\phi_p$ cannot exist. 
For $n \ge p$, a comparison isomorphism $\phi_n$ would 
give a comparison isomorphism $\phi_p$, 
which we have seen does not exist. 
\end{proof}


\begin{lemma}\label{lemma:cohom_exterior_product}
For $p$ odd, we have 
$\Hb(G,\F_p) \cong \Hb(G_0,\F_p) \otimes_{\F_p} \Lambda_{\F_p}(x_1,\ldots,x_m)$ 
as graded algebras, where $|x_i|=1$. 
\end{lemma}
\begin{proof}
We write $(z,g_0) \in G$ with $z = (z_1, \ldots, z_m)$ and $g_0\in G_0$. 
Since $\car_0 \equiv 1 \mod p$, 
the functions $x_i(z,g_0) \equiv z_i \pmod p$ 
are continuous homomorphisms. 
Their restrictions generate the exterior cohomology algebra of $\Z_p^m$. 
Thus, all fibre generators in the Hochschild--Serre spectral sequence lift to global classes, 
and the spectral sequence collapses. 
For odd $p$, graded commutativity gives $x_i^2 = 0$. 
Inflation together with these classes therefore defines the claimed 
isomorphism of algebras. 
\end{proof}


\begin{proposition}\label{prop:hopf-recursive-cyclotomic-models} 
Let $(G_0, \car_0)$ be a finitely generated cyclotomic pair, 
and, for $m \ge 1$, let $G = \Z_p^m \rtimes_{\theta_0} G_0$. 
Let $n \ge 1$. 
Assume that, for every $1 \le r < p$, 
$G_0$ has a coproduct-comparison through degree $r$.  
Then $G$ has a coproduct-comparison through degree $n$ 
if and only if $n < p$. 
\end{proposition}
\begin{proof}
Since $G$ is nontrivial, 
Theorem \ref{thm:no_comparison_beyond_p} excludes a coproduct-comparison through degree $n$ 
for every $n\ge p$. 
If $p=2$, 
the only positive case is $n=1$, 
and the canonical degree-one comparison exists by the argument of Remark \ref{rem:p=2_for_et_Hopf_cutoff}. 
Now let $p$ be an odd prime. 
Assume that, for $1 \le n < p$,  
there is a coproduct-comparison 
$\phi_n^0 \colon A_{G_0}/I_0^{n+1} \xto{\cong}\Bh_{G_0}/J^{n+1}_0$ 
for $G_0$. 
By Lemmas  \ref{lemma:wQ_and_H0BH} and \ref{lemma:cohom_exterior_product},  
we get $\Bh_G \cong \Bh_{G_0} \wot \F_p \llbracket U_1,\ldots,U_m\rrbracket$. 
%
%
Now let $C \coloneqq A_{G_0} \wot \F_p \llbracket U_1,\ldots,U_m\rrbracket$, 
and let $K$ be its augmentation ideal. 
For $1 \le n < p$, 
Lemma \ref{lemma:coalgebra_G0_to_ZpmG0} 
gives an isomorphism $\psi_n \colon C/K^{n+1} \xto{\cong} A_{G}/I^{n+1}$ 
which is compatible with coproducts.  
The map $\phi^0_n \wot \id$ then gives an 
augmented filtered isomorphism 
$\theta \colon C/K^{n+1} \xto{\cong}\Bh_{G}/J^{n+1}$ 
which is compatible with coproducts. 
The composition 
$A_{G}/I^{n+1} \xto{\psi_n^{-1}} C/K^{n+1} \xto{\theta}\Bh_{G}/J^{n+1}$ 
then provides the required augmented filtered isomorphism 
which is compatible with coproducts. 
The construction also preserves the canonical linear term 
since on $G_0$ we used the given comparison, 
while a generator $g_i$ coming from the $i$-th $\Z_p$-coordinate  
is sent to
$\exp_{\le n}(U_i)\equiv1+U_i$ mod $J_G^2$. 
Here $U_i$ is dual to the degree-one cohomology class
given by reduction modulo $p$ of the $i$-th $\Z_p$-coordinate. 
Thus the induced map in degree one is canonical.
\end{proof}


\subsubsection{Proof of Theorem \ref{thm:et-hopf-cutoff}}\label{subsec:proof_of_thm:et-hopf-cutoff}

Elementary type groups are finitely generated.
Since $G$ is nontrivial, 
Theorem \ref{thm:no_comparison_beyond_p} excludes a coproduct-comparison through degree $n$ 
for every $n\ge p$. 
It remains to prove the existence of a coproduct-comparison through degree $n$  for $n<p$. 
For $p=2$, 
we provided a proof in Remark \ref{rem:p=2_for_et_Hopf_cutoff}. 
Now we assume first that $p$ is odd. 
We choose an elementary type
construction of $G$ as in Definition \ref{def:class_ETp}. 
We will argue by induction on this construction.
The trivial group has the identity comparison in every degree. 
For $\Z_p$, and more generally for finitely generated free pro-$p$ groups, 
the required comparisons are shown to exist in Proposition \ref{prop:hopf-free-abelian_comp}. 
Their linear terms are canonical because the truncated
logarithm and exponential have linear coefficient one.  
For Demushkin groups, the assertion is Theorem \ref{thm:demushkin}.
Suppose that $G=G_1*_pG_2$ and the assertion holds for both factors. 
Proposition \ref{prop:hopf-free-products-cutoff} extends the 
coproduct-comparisons on the factors to a coproduct-comparison on $G$. 
Now suppose that 
$G = \Z_p^m\rtimes_{\theta_0}G_0$, 
where the assertion holds for the base pair $(G_0,\theta_0)$. 
Proposition \ref{prop:hopf-recursive-cyclotomic-models}
gives the required comparisons for $G$. 
This completes the induction for odd $p$. \qed
%



\end{document}